\documentclass{amsart}
\usepackage{setspace}

\usepackage{graphicx} 

\numberwithin{equation}{section}

\usepackage{amsmath,amsthm,amssymb,bbm,mathrsfs}
\usepackage[breaklinks=true]{hyperref}
\usepackage{geometry}
\usepackage{ stmaryrd }
\usepackage[english]{babel}
\usepackage[utf8]{inputenc}
\usepackage[dvipsnames]{xcolor}
\usepackage[shortlabels]{enumitem}
\usepackage{tikz-cd}
\usepackage{ esint }
\usepackage{tikz,lipsum,lmodern}
\usepackage[most]{tcolorbox}
\usepackage[T1]{fontenc}
\usepackage[utf8]{inputenc}

\usepackage[backend=biber,sorting=ynt,maxbibnames=99]{biblatex}
\newtheorem{prop}{Proposition}
\newtheorem{lem}[prop]{Lemma}

\newtheorem{thm}[prop]{Theorem}
\newtheorem{cor}[prop]{Corollary}

\numberwithin{prop}{section}

\theoremstyle{definition}
\newtheorem{defn}[prop]{Definition}
\newtheorem{ex}[prop]{Example}
\newtheorem{rmk}[prop]{Remark}

\newcommand{\ACS}{almost complex structure }

\newcommand{\cx}{complex }

\newcommand{\gen}{generalized }

\newcommand{\Ka}{K\"ahler }

\newcommand{\ttheta}{\ensuremath{\tilde\theta}}
\newcommand{{\tmu}}{\ensuremath{\tilde\mu}}
\newcommand{{\tnu}}{\ensuremath{\tilde\nu}}
\newcommand{\R}{\ensuremath{\mathbb{R}}}
\newcommand{\C}{\ensuremath{\mathbb{C}}}

\newcommand{\del}{\ensuremath{\partial}}

\renewcommand{\l}{\ensuremath{\langle}}
\renewcommand{\r}{\ensuremath{\rangle}}

\renewcommand{\i}
{\ensuremath{\sqrt{-1}}}

\renewcommand{\epsilon}{\varepsilon}
\renewcommand{\phi}{\varphi}
\newcommand{\mc}{\mathcal}

\newcommand{\mf}{\mathfrak}

\DeclareMathOperator{\tr}{tr}

\newcommand{\sgn}{\text{sgn}}
\renewcommand{\div}{\text{div}}
\newcommand{\Spin}{\text{Spin}}

\DeclareMathOperator{\End}{End}

\DeclareMathOperator{\Id}{Id}
\DeclareMathOperator{\Ric}{Rc}

\DeclareMathOperator{\G}{\mathcal{G}}

\DeclareMathOperator{\J}{\mathcal{J}}

\title{T-duality and the Canonical Symmetries of String Backgrounds}
\author{Anna Cusenza}
\address{Department of Mathematics, University of California, Irvine, Irvine, CA 92697}
\email{acusenza@uci.edu}
\date{\today}
\begin{document}
\maketitle
\begin{abstract}
    {T-duality, a topological relation between two torus bundles, provides a symmetry of the generalized Ricci soliton equation, and more general equations coming from string theory. 
    Recently it has been shown that string backgrounds come equipped with canonical symmetries.
    In this article we present a refined description of the local T-duality of generalized Ricci solitons, especially as it pertains to the canonical symmetries of string backgrounds. 
    We start with arbitrary pluriclosed solitons and show, in a sense made explicit, that the canonical symmetries of these solitons are preserved through T-duality. 
    For pluriclosed solitons with reduced holonomy, we show rigorously that the T-dual of an $S^1$ invariant strong HKT structure is still strong HKT. 
    For a BHE manifold, we present a non-spinorial proof that the T-dual is again BHE when taken with respect to a canonical symmetry,
    {using methods from both classical and generalized geometry}.
   We then extend this result to other strong torsion geometries, including strong torsion $G_2$ and strong torsion $\Spin(7)$ structures, showing a compatibility between the T-dual spinors and the independently derived geometric structures from the Buscher rules.}
\end{abstract}
\section{Introduction}
Let $(M^n, g, H_0)$ be a smooth $S^1$ bundle equipped with a closed background three-form $H_0$. For a two form $b$,  set $H=H_0+db$.
We have the
\textbf{\gen Ricci flow}, 
\begin{align*}
    &\tfrac{\del}{\del t} g=-2\Ric+\tfrac{1}{2}H^2,\ \ \tfrac{\del}{\del t} b=-d^*_g H,
\end{align*}
where $H^2(X,Y)=g^{ik}g^{jl}H(X,e_i,e_j)H(Y,e_k,e_l)$, for $\{e_i\}$ is an orthonormal basis. 
These equations arise as the corresponding Ricci flow for connections with closed torsion $H$, manifesting in mathematical physics as the renormalization group flow \cite{CallFriedMartPer,FriedanThesis}, and in complex geometry as the pluriclosed flow \cite{StreetsTian09,StreetsTian}.
For a one-parameter family of functions $f_t$ on $M$, we have the gauge fixed version of this flow:
\begin{equation}\label{gFixed}
\begin{aligned}
    &\tfrac{\del}{\del t} g=-2\Ric+\tfrac{1}{2}H^2-L_{\nabla f}g, &&\tfrac{\del}{\del t} b=-d^*_g H-i_{{\nabla f}} H,
\end{aligned}
\end{equation}
{which is equivalent to the generalized Ricci flow on Courant algebroids for a generalized Ricci tensor with certain divergence (proof  demonstrated in \cite{TDuality})}.
Steady solitons of \eqref{gFixed} satisfy the following vanishing equations for a particular smooth family of functions $f_t$:
\begin{equation}\label{SteadySolEqn01}
\begin{aligned}
        &0=\Ric-\tfrac{1}{4}H^2+\nabla^2 f, &&0=d^*_gH+i_{\nabla f} H,
\end{aligned}
\end{equation}
which are also part of the equations of motion from string theory. 
Such gradient generalized Ricci solitons (GRS) are equivalently critical points of the energy functional
\begin{align}
    \mc F(g,H,f)&=\int_M(R-\tfrac{1}{12}|H|^2+|\nabla f|^2)e^{-f}dV,
\end{align}
known as the \textbf{string effective action}.
This functional has a corresponding Perelman $\lambda$-functional  $$\lambda(g,H)=\inf\left\{\mc F(g,H,f):\int e^{-f}dV=1\right\},$$ which is monotone nondecreasing along the flow. For more see \cite{CallFriedMartPer, OliynykSuneetaWoolgar}. 

Now let $(M,H)$ and $(\tilde M, \tilde H)$ be two topologically T-dual $T^k$ bundles with their respective tangent bundles $T$ and $\tilde T$. This means that there exists a $T^{2k}$-invariant $A\in \Omega^2(M\times_B\tilde M)$ such that $A:\mf{t}^k\otimes\tilde {\mf{t}}^k\to \R$ is nondegenerate satisfying
    \begin{equation}
        p^*H-\tilde p^*\tilde H=dA.
    \end{equation}
This relation induces an isomorphism  of their differential complexes 
$\tau:
(\Omega^{\bullet}_{S^1}(M),d_H)
\to
(\Omega^{\bullet}_{S^1}(\tilde M),d_{\tilde H})$ given by
    \begin{equation}\label{TdualIsoDiffCxs}
\tau(\rho)=\int_{T^k}e^A\wedge \rho,
    \end{equation}   (\cite{BouwknegtEvslinMathai}) where the integration occurs on the torus fiber of $M\times_B \tilde M\to \tilde M$.
T-duality also induces an isomorphism 
\begin{align}\label{TheIsomorphism}
    \phi: T\oplus T^*/T^k\to \tilde T\oplus\tilde T^*/T^k
\end{align}
between the reduced Courant algebroids of the two manifolds, as introduced in \cite{GCGandTDual}. This isomorphism makes it possible to  transform an invariant strong \Ka with torsion (SKT)/generalized \Ka (GK) structure on a torus bundle $M$ to an invariant SKT/GK structure on the T-dual $\tilde M$ \cite{GCGandTDual}.{ We note here that while in \cite{MGarciaFernandez} it is shown that T-duality preserves the full Killing spinor equations, and \cite{Witt} develops a method for taking the T-dual of generalized $G_2$ and generalized $\Spin(7)$ structures, as far as the author is aware a method akin to that in \cite{GCGandTDual} for taking the T-dual of ordinary strong torsion $G_2$ or strong torsion $\Spin(7)$ structure has not been developed yet.}
Nonetheless, from the isomorphism \eqref{TheIsomorphism} and the fact that generalized Ricci flat equations are preserved by T-duality (\cite{Buscher, MGarciaFernandez, genRicFlow, TDuality, SeveraValach, CARelations}), we know that the T-dual of a pluriclosed soliton is another pluriclosed soliton.
{We remark also that the result
establishing the isomorphism \eqref{TheIsomorphism}
has been generalized to the setting of Courant algebroid relations in \cite{CARelations}, which accommodates more general notions of T-duality including non-isometric and non-abelian T-dualities.}
The authors in \cite{CARelations} also generalize the result in \cite{TDuality} to manifolds with a Courant algebroid relation between them, thus showing that the preservation of solutions to the generalized Ricci flow also holds in more general notions of T-duality. 
T-duality has been proven valuable in its use to find new solutions to the Hull-Strominger system, the Ricci flow, and the Killing-spinor equations, see \cite{MGarciaFernandez, MGarciaFernandez2}. 
{Both T-duality and generalized Ricci flow and its solitons has been the topic of much recent interest. For example, see 
\cite{StreetsUstinovskiy, NonKaCYGeoAndPCF, RigResultsNonKaCYGeoOn3Fs, IvanovPetkov, Papadopolous, StructOfCpctStrongHKT, Womack} for work on Hermitian GRS and other stringy geometries; and \cite{GCGandTDual,  TDuality, MGarciaFernandez, CARelations} for the T-duality of special structures, generalized Ricci flow, and other equations from string theory.} 

All of this raises an interest in the pure differential geometry perspective of how T-duality transforms these special structures and their canonical symmetries. 
\subsection{Almost Hermitian and generalized \Ka structures}We start with a generalization of the T-duality preservation result of SKT structures mentioned above from \cite{GCGandTDual} to \textbf{strong torsion almost Hermitian} structures, which are almost  complex structures with three-form Nijenhuis tensor and closed torsion.
A generalized almost complex structure on $M$ can be constructed from a classical almost complex structure in the standard sense described in \cite{GualThesis,PQ, SasakiShiozawa}, and taking its T-dual to yield an almost complex structure on $\tilde M$ is also straightforward.
For skew torsion almost Hermitian structures in particular, the connection $$\nabla^B=\nabla+\tfrac{1}{2}g^{-1}H,\qquad H=-d^c\omega+N,$$ is the unique connection which preserves $g$ and $J$ \cite{FriedrichIvanov}. When $dH=0$, the structure has strong torsion. For these structures we show the following generalization of the result in \cite{GCGandTDual}:
\begin{thm}(Theorem \ref{TdualOfACS3FN})
Let $(M^{2n},g,H,J)$ be a manifold with strong torsion almost Hermitian structure and $S^1$ symmetry.  Let $(\tilde M^{2n},\tilde g,\tilde H,\tilde J)$ be the T-dual almost complex manifold. Then the Nijenhuis tensor $\tilde N$ for $\tilde J$ is also a three form, and the T-dual three form flux $\tilde H$ obtained by the Buscher rules is the torsion of the unique connection  preserving $(\tilde g,\tilde J).$ In particular, $(\tilde M^{2n},\tilde g,\tilde H,\tilde J)$ is strong torsion almost Hermitian.
\end{thm}
To further supplement the refined local description of T-duality on special structures, we consider how T-duality acts on the Hitchin-Poisson tensor of a commuting GK structure in Lemmas \ref{GKCommute1} and \ref{GKCommute2}.

\subsection{Pluriclosed solitons}We continue to pluriclosed solitons and their T-duals with respect to canonical symmetries. A \textbf{pluriclosed soliton} is data $(M,g,J,f)$ satisfying \eqref{SteadySolEqn01} with $ d^c\omega$ closed, $\omega=g(J\cdot,\cdot)$. 
In such a Hermitian setting, we have the  Bismut connection $\nabla^B$  defined by
\begin{align}
    \l\nabla^B_X Y,Z\r=\l\nabla_XY,Z\r\mp\tfrac{1}{2}d^c\omega(X,Y,Z).
\end{align}
It is shown in \cite{Bismut} that $\nabla^B$ is the unique connection with skew symmetric torsion that preserves both $g$ and the complex structure $J$. Pluriclosed solitons come equipped with one canonical symmetry 
(\cite{GHAnsInGKGeo}, Proposition 4.1) given by
$$JV=\tfrac{1}{2}J(\theta^\sharp-\nabla f),$$ 
which is notably comprised of the Lee form and the soliton potential. {With the fact that the T-dual of a pluriclosed soliton is another pluriclosed soliton (\cite{Buscher, TDuality,SeveraValach,GCGandTDual,MGarciaFernandez,genRicFlow,CARelations}), it is natural to consider what happens in the case of T-duality with respect to canonical symmetries known to exist in such solitons.} We show that the symmetry of the T-dual $\tilde M$ is the same with respect to its Lee form $\tilde \theta$ and soliton potential $\tilde f$, namely we show that T-duality preserves the canonical symmetries:

\begin{thm}[Theorem \ref{Thm:GenPCSCanonicalSym}]
Fix a compact pluriclosed soliton $(M^{2n},g,H,f)$ such that the canonical symmetry $JV$ induces an $S^1$ action. 
Let $(\tilde M^{2n},\tilde g,\tilde H,\tilde f)$ be the T-dual associated to $JV$. Then the canonical symmetry $\tilde J\tilde V=\tfrac{1}{2}\tilde J(\ttheta^\sharp-\tilde\nabla\tilde f)$ is precisely a constant multiple of the dual $S^1$ action on $\tilde M$.
\end{thm}
In the special case of pluriclosed solitons obtained by putting a torus fiber over a Ricci-Yang-Mills (RYM) soliton $\Sigma^2$ (\cite{ClassifOfSolitonsForPCF,Streets22}), we can be even more explicit.
For the next theorem,
set the following data on the $T^2$ bundle $M$ over $\Sigma$: let $e_\alpha$ be the generator of the non-trivial $S^1$ fiber,  $e_\beta$ the generator of the trivial $S^1$ fiber, $f$  the invariant lift of the soliton potential on $\Sigma$,
$V=\tfrac{1}{2}(\theta^\sharp-\nabla f)$, $h$ the constant length of the fibers generated by $e_\alpha,e_\beta$, and $\lambda=Ce^f$ for some constant $C$. Here $\lambda$ is a value dependent on the curvature $\Phi$ of the nontrivial fiber, which for now we assume to be nonzero.
\begin{thm}[Theorem \ref{phi(theta)PCSfromYMS}] 
Fix a pluriclosed soliton  $(M^{4},g,J,H,f)$, which is a $T^2$ bundle over a RYM soliton $\Sigma^2$. We consider the T-dualities of $M$ with respect to the circle action generated by $e_\mu$, for $e_\mu= e_\alpha,e_\beta,$ and $JV$. For each setting we get a T-dual pluriclosed soliton $(\tilde M^4,\tilde g,\tilde J,\tilde H,\tilde f)$ for which the T-dual symmetries are the following:
\begin{enumerate}
    \item  If $e_\mu=e_\alpha$,
            $$e_\mu=-\tfrac{1}{\lambda}(2JV+J\nabla f),\ e_{\tmu}=\tfrac{1}{h \lambda}(2\tilde J\tilde V+J\nabla f),$$
    \item If $e_\mu=e_\beta$, 
       $$e_\mu=\tfrac{1}{\lambda}(2V+\nabla f),\ e_{\tmu}=\tfrac{1}{h \lambda}(2\tilde V+\nabla f).$$
        \item If $e_\mu=JV$ the canonical symmetry of $M$, 
            $$e_\mu=JV,\ -\tfrac{C'}{4}e_{\tmu}=\tilde J\tilde V.$$
           where $C'$ is the dilatino constant $\tfrac{h}{2}|\Phi|^2+\Delta f-|\nabla f|^2=C'.$ In particular, when $C'=0$, $\tilde M$ is conformally balanced.
\end{enumerate}
\end{thm}
The $\Phi=0$ case is addressed in Remark \ref{0CurvRYM}. The third item of the above theorem is especially interesting in the context of the recent classification of steady gradient RYM solitons in \cite{Womack}.

\subsection{String backgrounds} From here we move on to pluriclosed solitons with reduced holonomy, beginning our discussion of string backgrounds, which has seen rapid progress in recent years (e.g, \cite{IvanovPetkov, IvanovStanchev, KennonStreets, Papadopolous,StructOfCpctStrongHKT,FinoFowdar}, and references therein). A \textbf{string background} is a solution to equation \eqref{SteadySolEqn01} which also has reduced restricted holonomy.
That string backgrounds with reduced holonomy have a Bismut-parallel vector field is explained in many past works; see \cite{IvanovPapadopoulos,NonKaCYGeoAndPCF,IvanovUgarte} for Hermitian settings, 
\cite{IvanovStanchev} for strong torsion $G_2$ structures, and
 \cite{Ivanov,IvanovPetkov} for strong torsion $\Spin(7)$ structures. 
String backgrounds such as Bismut-Hermitian-Einstein (BHE) manifolds and strong hyperK\"ahler with torsion (strong HKT) manifolds have multiple Bismut-parallel vector fields, as they have at least one Bismut-parallel complex structure. String backgrounds satisfy the non-gradient steady GRS equation
\begin{align}\label{nonGradGRS}
    \Ric^B+\nabla^B\theta=0.
\end{align}
Compact manifolds satisfying the above equation are automatically also gradient generalized Ricci solitons, by the monotonicity of $\lambda(g,H)$ \cite{genRicFlow}. This in turn implies that for pluriclosed string backgrounds the vector fields $$V=\tfrac{1}{2}(\theta-df)^\sharp,\qquad JV=\tfrac{1}{2}J(\theta-df)^\sharp$$ are both Bismut-parallel, providing more symmetry compared to an arbitrary pluriclosed soliton. A nonvanishing $V$ itself implies that the manifold is of reduced holonomy \cite{KennonStreets,NonKaCYGeoAndPCF}.
In the Hermitian setting, the form $\theta$ in \eqref{nonGradGRS} is the Lee form $-(d^*\omega)J$. With other special holonomies like strong torsion $G_2$ or $\Spin(7)$ structures, the same equation holds with $\theta$ the Lee form corresponding to the structure, see Section \ref{SecGRSBllGeneral}. 

 A natural question to ask is whether the reduced restricted holonomy of a Bismut connection is always preserved through a T-duality transformation.
We first emphasize that in general it is not necessarily true that holonomy is preserved by T-duality.
In Example \ref{NotTdualBHE}, we find a holomorphic Killing field on the standard BHE Hopf surface for which the T-dual SKT structure is not BHE.
In the next theorem however, we see that the property of reduced holonomy is preserved when the T-dual is taken with respect to a \emph{canonical symmetry}. 
\begin{thm}[Theorem \ref{TdualBHEisBHE}]Let $(M^{2n},g,H,J,f)$ be a compact BHE manifold with $A,B$ constants such that $e_\mu=AV+BJV$ generates an $S^1$ symmetry. Then the T-dual pluriclosed soliton $(\tilde M^{2n},\tilde g,\tilde H,\tilde J, \tilde f)$ taken with respect to $e_\mu$ is also BHE, with soliton potential $\tilde f$ satisfying $d\tilde f=df$. 
\end{thm}
The proof of the above takes advantage of both the Courant algebroid perspective of T-duality as presented in \cite{GCGandTDual} and \cite{MGarciaFernandez}, and explicit computations using the Buscher rules  performed in Section \ref{SecCxBuscher}.

In contrast we show that strong HKT manifolds are preserved under T-duality by any tri-holomorphic Killing field:
\begin{thm}[Theorem \ref{TdualOfsHKTissHKT}]
    Let $(M^{4n},g,H,I,J,K)$ be a strong HKT manifold with $S^1$ symmetry generated by triholomorphic Killing field preserving the strong HKT structure. Then the T-dual $(\tilde M^{4n},\tilde g,\tilde H,\tilde I,\tilde J,\tilde K)$ is also invariant strong HKT.
\end{thm}
We conclude by proving directly a similar claim for three more classes of generalized Ricci solitons: strong torsion $SU(3)$ structures, strong torsion $G_2$ structures, and strong torsion $\Spin(7)$ structures. For the proof of the following the spinorial perspective is necessary. In particular, the geometric structure on the T-dual is captured by the image of the original spinor under the isomorphism $\tau$ \eqref{TdualIsoDiffCxs} further acted on by the lift of the dual canonical symmetry. In the statements below,  $(e_{\tmu}^+)\cdot\rho=ie_{\tmu}\rho+\tilde g(e_{\tmu})\wedge\rho$ denotes the natural action of the lift $e_{\tmu}^+\in \tilde T\oplus \tilde T^*$ on $\wedge^{\bullet} \tilde T^*$.  
{\begin{thm}[Theorems \ref{STSU3Thm},\ref{STG2Thm},\ref{STSpin7Thm}]\label{SpecialGeometryThm}
    Let $(M^n,g,H)$ be a GRS with $S^1$ symmetry and nonvanishing fiber length $g_0$, satisfying the non-gradient soliton equation
    $$\Ric^B+\nabla^B\theta=0,$$
    for $\theta$ some one-form. Then for the T-dual $(\tilde M^n,\tilde g,\tilde H)$ we have the following:
    \begin{enumerate}
        \item For $n=6$, if $(\omega,\Omega^+)$ is an invariant strong torsion $SU(3)$ structure on $M$ inducing a metric $g_\omega$ and almost complex stucture $J_\omega$, then the T-dual $(\tilde M,\tilde g_\omega,\tilde H_\omega)$ has strong torsion $SU(3)$ structure
        \begin{align*}
            \tilde\omega=(e_{\tmu}^+)\cdot\tau(\omega),\ \tilde\Omega^+=(e_{\tmu}^+)\cdot\tau(\Omega^+), 
        \end{align*}
        which is compatible with the Buscher data $(\tilde g_\omega, \tilde J_\omega)$. If $M$ is compact with $S^1$ symmetry generated by the canonical symmetry $e_\mu=\tfrac{1}{2}(\theta_{\omega}^\sharp-\nabla f)$, then $e_{\tmu}=\tfrac{1}{2g_0}(\theta_{\tilde \omega}^\sharp-\nabla f)$.
        \item For $n=7$, if $\phi$ is an invariant strong torsion $G_2$ structure on $M$ inducing a metric $g_\phi$ and torsion $H_\phi$, then the T-dual $(\tilde M,\tilde g_\phi,\tilde H_\phi)$ has strong torsion $G_2$ structure 
        \begin{align*}
            \tilde\phi=(e_{\tmu}^+)\cdot\tau(\phi),
        \end{align*}
        which is compatible with the Buscher data $(\tilde g_{\phi},\tilde H_{\phi})$. If $M$ is compact with $S^1$ symmetry generated by the canonical symmetry $e_\mu=\tfrac{1}{2}(\theta_{\phi}^\sharp-\nabla f)$, then $e_{\tmu}=\tfrac{1}{2g_0}(\theta_{\tilde \phi}^\sharp-\nabla f)$.
        \item For $n=8$, if $\Psi$ is an invariant strong torsion $\Spin(7)$ structure on $M$ inducing a metric $g_\Psi$ and torsion $H_\Psi$, then the T-dual $(\tilde M,\tilde g_{\Psi},\tilde H_\Psi)$ has strong torsion $\Spin(7)$ structure 
        \begin{align*}
            \tilde\Psi=(e_{\tmu}^+)\cdot\tau(\Psi),
        \end{align*}
        which is compatible with the Buscher data $(\tilde g_\Psi,\tilde H_\Psi).$ If $M$ is compact with $S^1$ symmetry generated by the canonical symmetry $e_\mu=\tfrac{1}{2}(\tfrac{7}{6}\theta_{\Psi}^\sharp-\nabla f)$, then $e_{\tmu}=\tfrac{1}{2g_0}(\tfrac{7}{6}\theta_{\tilde \Psi}^\sharp-\nabla f)$.
    \end{enumerate}
\end{thm}
\subsection{Outline of the paper}
{Sections \ref{SectGenGeoStructs} and \ref{SectTduality} contain relevant background on generalized geometry and T-duality, respectively. 

Section \ref{SectGenSKTStructsTduality} is dedicated to the T-duality of generalized geometric objects. We first review how the ideas of \cite{GCGandTDual} and \cite{GualThesis} are used to prove that SKT and GK  structures are retained through a T-duality transformation. We then briefly discuss how a commuting GK structure is transformed under T-duality.
Next we consider the T-duality of strong torsion almost Hermitian structures (see \cite{SasakiShiozawa} for background on generalized almost complex structures and their T-duality in general). This section concludes with a review of how the generalized Ricci tensor transforms through T-duality, and the dilaton shift (\cite{MGarciaFernandez,genRicFlow}), which will have an important use in later sections.

In Section \ref{SecCxBuscher} we record how T-duality transforms classical geometric structures, obtaining `Buscher rules' for them. This includes the $H$-fields of pluriclosed and almost complex manifolds, the Lee form of a pluriclosed manifold, and the Nijenhuis tensors of almost complex manifolds. We also state some technical identities related to the T-duality of Bismut-parallel sections.

This leads to Section
\ref{SecBHE}, which starts with a careful local inspection of the T-duality of pluriclosed solitons. Here we show that the canonical symmetries of pluriclosed solitons are preserved through a T-duality transformation, and discuss how this manifests in the special case of pluriclosed solitons constructed by placing $T^2$ fibers over two-dimensional RYM solitons. 
For pluriclosed solitons with reduced holonomy we show, using the Buscher rules and other methods in both generalized and classical geometry, that their T-duals with respect to their canonical symmetries retain the property of reduced holonomy. In Section \ref{SecGRSBllGeneral}, we  show that for other special strong torsion geometries, T-duality preserves the special structures when the symmetry preserves the defining spinors, and in the compact setting, canonical symmetries are preserved.

\textbf{Acknowledgments:} The author is grateful to her advisor Jeffrey Streets for introducing her to the topic of this paper and for many interesting and insightful conversations which have supported her progress through this project. This work was partially funded by NSF grant DMS-2342135. 

\textbf{AI use:} AI was used to find some useful references and to check, simplify, and perform some computations. {Preliminary versions of this manuscript were reviewed using AI to check for correctness and minor improvements for clarity.} 
It was also used to help refine certain arguments in Section \ref{SecGRSBllGeneral}. Otherwise AI was not used to make any of the arguments in this article, and none of the text in this article is AI-generated. The author takes full responsibility for the content of this paper.

\section{Generalized geometric structures}\label{SectGenGeoStructs}
\subsection{Basic generalized geometry}
Let $M$ be a smooth manifold, and $H\in \Lambda^3T^*$ be closed. In studying the generalized geometry of $M$, our space of interest is the \textbf{generalized tangent bundle} $(E:=T\oplus T^*,\langle \cdot,\cdot \rangle,[\cdot,\cdot]_H,\G)$, equipped with a scalar product, a bracket, and a notion of metric.
The \textbf{neutral scalar product} $\langle \cdot,\cdot \rangle$ is defined by 
\begin{equation}
    \langle X+\xi, Y+\eta\rangle=\tfrac{1}{2}(\xi(Y)+\eta(X)),
\end{equation}
for $X,Y\in T$ and $\xi, \eta\in T^*$.
    The twisted \textbf{Dorfman bracket} $[\cdot,\cdot]_H$ is defined by 
\begin{equation}
    [X+\xi,Y+\eta]_H=[X,Y]+L_X\eta-i_Yd\xi+i_Yi_XH,
\end{equation}
where the ``twisting'' is the addition of the $i_Yi_XH$ term, for a closed $3$-form $H$. The $\textbf{anchor map}$
$$\pi: E\to T$$
is defined by $X+\xi\mapsto X.$
The Dorfman bracket and scalar product together satisfy the following properties:
\begin{enumerate}
    \item $[a,[b,c]]=[[a,b],c]+[b,[a,c]]$
    \item $\pi[a,b]=[\pi a, \pi b]$
    \item $[a,fb]=f[a,b]+\pi (a)fb$
    \item $\pi(a)\langle b,c\rangle=\langle[a,b],c\rangle+\langle b,[a,c]\rangle$
    \item $[a,b]+[b,a]=2d\langle a,b\rangle$.
\end{enumerate}
Lastly, the \textbf{generalized metric} $\G\in \End(E)$ satisfies the following:
\begin{enumerate}
    \item $\G$ is orthogonal: $\langle \G a,\G b\rangle=\langle a, b\rangle$,
    \item $\G$ is self-adjoint: $\langle \G a,b\rangle=\langle a, \G b\rangle$, and
    \item $\hat\G(a,b):=\langle \G a,b\rangle$ is symmetric and positive definite.
\end{enumerate}
We have $\G^2=\Id$, and the choice of $\G$ is equivalent to a choice of orthogonal decomposition of $E=V_+\oplus V_-$, where $\G|_{V_\pm}=\pm\Id$. 
The generalized tangent bundle is an example of an \textbf{exact Courant algebroid}. In particular, we have the exact sequence
$$0\rightarrow T^*\rightarrow E\rightarrow T\rightarrow 0.$$
When the anchor map $\pi$ is surjective, we say $E$ is \textbf{transitive}. 
\subsection{Generalized complex structures} 
Consider the pair $(M^{2n},H)$ where $M$ is smooth and $H\in \Lambda^3T^*$ is closed. 
A \textbf{generalized almost complex structure} $\J$ on $M$ is an endomorphism on $E$ which determines an $\i$ eigenspace, $L$. This $L$ is a complex, maximally isotropic subbundle such that the $-\i$ eigenspace, $\bar L$, satisfies $L\cap \bar L=\{0\}$. We call $\J$ a \textbf{generalized complex structure} if $L$ is \textbf{integrable}, namely $\Gamma(L)$ is closed with repect the Courant bracket defined by  $[a,b]_{c,H}=\tfrac{1}{2}([a,b]_H-[b,a]_H)$.

\begin{ex}
Let $H=0$. The classic \ACS $J:T\to T$ induces a generalized almost complex structure 
$$\mc J_J=\begin{pmatrix}
-J&0\\
0&J^*\end{pmatrix},$$
which acts on elements of the form $(X,\xi)\in T\oplus T^*$ by $\J_J(X+\xi)=-JX+J^*\xi$, where $(J^*\xi)V=\xi(JV)$.
\end{ex}
Let $M^{2n}$ be a smooth manifold and $H\in \Lambda^3T^*$ be closed. An \textbf{strong \Ka with torsion (SKT)} structure is a triple $(g,b,J)$ so that
 $g$ is a Riemannian metric,
 $b\in \Lambda^2T^*$,
  $J$ is integrable and compatible with $g$, and
 $$-d^c\omega=\pm(H+db).$$ This is also commonly called a \textbf{pluriclosed structure}. The $\pm$ reveals the \textbf{chirality} of the triple.
On the other hand, a \textbf{\gen SKT structure} on $(M,H)$ is a pair $(\G,\J)$ consisting of a \gen metric $\G$ and an orthogonal complex structure defined on either the $+1$ or $-1$ eigenspace of $\G$
    $$\mc J: V_{\pm}\to V_{\pm},$$
    whose $\i$-eigenspace is closed under the Courant bracket defined by  $[a,b]_{c,H}$. 

    A generalized SKT structure $\J$ defined on $V_+$ is of \textbf{positive chiarality}, and is of  \textbf{negative chirality} if defined on $V_-$. Generalized SKT structures are also called \textbf{half generalized complex structures} and are of type $(1,2)$ for negative chirality or $(2,1)$ for positive chirality. For more discussion on $(p,q)$ Hermitian geometry, see \cite{PQ}. 
 Whether defined on $V_+$ or $V_-$, this data is equivalent to classical pluriclosed data consisting of $(M,g,J)$ so that $dd^c\omega=0$. We demonstrate this in detail in Propositions \ref{PropSKTtoGenSKT} and \ref{genSKTtoSKT}, following the methods of \cite{GualThesis}.
 \begin{rmk}
  {Given the equivalence of a generalized SKT structure to a classical one, the notion of a chirality gives us two ways to understand a pluriclosed metric in terms of the generalized geometry of a fixed Courant algebroid. Namely, if $(g,b,J)$ is a pluriclosed structure, it lifts to a generalized SKT structure of positive chirality on the Courant algebroid $(E,H+db:=-d^c\omega)$ and a structure of negative chirality on the Courant algebroid $(E,-H-db)$.}
\end{rmk}
We now recall a well known equivalence for integrability on a sub-bundle of the extended tangent bundle.
\begin{prop}
\label{integrabilityConditions}
    The subbundle of $T\oplus T^*$ defined by
    $$L=\{X+\sigma X:\ X\in \Gamma(S)\}$$ for some complex $2${-form} $\sigma $ and subbundle $S$ of $T\otimes \C$, is Courant integrable if and only if $S$ is Lie integrable and $\sigma$ satisfies
    $$i_Yi_Xd\sigma =0$$
    for all $X,Y\in \Gamma(S)$.
    {For the $H$-twisted Courant bracket}, replace the above condition with
    $i_Yi_X(d\sigma +H)=0.$ Finally, Courant integrability in this case is equivalent to Dorfman integrability.
\end{prop}
With this we now demonstrate in detail how a classical SKT structure is equivalent to a generalized one. The equivalence is well known, see \cite{PQ} and \cite{SasakiShiozawa}. We start by inducing a generalized SKT structure from a classical one.
\begin{prop}\label{PropSKTtoGenSKT}
    Let $M^{2n}$ be smooth, $H\in \Lambda^3T^*$ be closed, and $b\in \Lambda^2T^*$. Using the data of a pluriclosed triple $(g,b,J)$, where $J$ is of $\pm$ chirality, we have that $(\G,\J_{\pm})$ defined by
    \begin{equation}\label{GenGandJ}
       \G=e^b\begin{pmatrix}
        0&g^{-1}\\
        g&0\\
    \end{pmatrix}e^{-b},\  \J_{\pm}=\tfrac{1}{2}e^b\begin{pmatrix}
    J & \mp \omega^{-1}\\
    \pm\omega& -J^*
    \end{pmatrix}e^{-b}
    \end{equation}
    is a generalized SKT structure of $\pm$ chirality on the Courant algebroid {$(E,H)$}.
\end{prop}
\begin{proof}

   Define the endomorphism $\G$ as in \eqref{GenGandJ}. This endomorphism also determines the subbundles
    $V_{\pm}=\{X+(b\pm g)X:\ X\in TM\}$ corresponding to its $\pm 1$-eigenspaces.  
    We set $\J_{\pm}=\pi_{V_{\pm}}^{-1}J\pi_{V_{\pm}}:V_{\pm}\to V_{\pm}$
    which manifests in matrix form as 
    that listed in \eqref{GenGandJ},
where $(J^*\xi)(V)=\xi(JV)$ is the natural action induced by $J$. We now check that $(\G,\J_\pm)$ satisfies the properties of a generalized SKT structure. 
\begin{itemize}
    \item $(\J_{\pm})^2=-1$: We have
    \begin{align*}
    \tfrac{1}{2}e^b\begin{pmatrix}
    J & \mp \omega^{-1}\\
    \pm\omega& -J^*
    \end{pmatrix}e^{-b}\begin{pmatrix}X\\bX\pm gX\end{pmatrix}
    &=\begin{pmatrix}
        JX\\
        b(JX)\pm g(JX)\\
    \end{pmatrix},
    \end{align*}
    therefore,
    $$(\J_{\pm})^2(X+bX\pm gX)=-X-bX\mp gX.$$
    \item Orthogonality: We first take
    \begin{align*}
        \langle \J_\pm(X^\pm),\J_{\pm}(Y^\pm)\rangle&=\langle JX+b(JX)\pm\omega(X), JY+b(JY)\pm\omega(Y)\rangle
        =\tfrac{1}{2}(\pm\omega(X,JY)\pm\omega(Y,JX))
        =\pm g(X,Y).
        \end{align*}
        This agrees with
        \begin{align*}
        \langle (X+(b\pm  g)X,Y+(b\pm  g)Y)\rangle&=\tfrac{1}{2}(b(X,Y)\pm g(X,Y)+b(Y,X)\pm g(Y,X))=\pm g(X,Y).
    \end{align*}
    \item Involutivity: The $\i$-eigenspace, $L_{\pm}$, is defined by
    \begin{align}
        \begin{split}
            L_{\pm}
            &=\{X+(b\mp \i\omega)X:\ X\in T^{1,0}\}.
        \end{split}
    \end{align}
Involutivity follows from Proposition \ref{integrabilityConditions}. This is because, as $J$ is a complex structure, $T^{1,0}$ is Lie integrable and for $X,Y\in T^{1,0}$,
    $$i_Yi_X(d(b\mp \i\omega)+H)=0.$$
This vanishing follows from the pluriclosed condition $\pm(H + db)= -d^c\omega$ for a $\pm$-chirality $J$.
\end{itemize} 
That $\G$ satisfies the defined properties of a generalized metric is shown in \cite{GualThesis}.
\end{proof}
\begin{rmk}
Equivalently, $(e^{-b}\mc G e^{b}, e^{-b}\mc J_{\pm}e^b)$ is a generalized SKT structure on the Courant algebroid $(E,H+db)$.
\end{rmk}
We now show that any generalized SKT structure induces a classical one.
\begin{prop}\label{genSKTtoSKT}
    For a generalized SKT structure consisting of $\G$ and $\J_{\pm}:V_\pm\to V_\pm$, the endomorphism
    \begin{equation}
        J_\pm=\pi \J_{\pm} \pi^{-1}_{V_\pm}
    \end{equation}
    determines an SKT structure $(M,J,g,b)$ of $\pm$ chirality, where $b$ and $g$ are determined by the eigenspaces $V_\pm$.
\end{prop}
    \begin{proof}
   From the $\pm 1$-eigenspaces, $V_\pm$, determined by $\G$ of the form
   $V_{\pm}=\{X+(b\pm g)X:\ X\in TM\}$,
   one can derive the corresponding metric $g$ and two-form $b$. Let $J_{\pm}=\pi \J_{\pm} \pi^{-1}_{V_\pm}$. Then we have
    $$J_{\pm}^2= \pi \J_{\pm} \pi^{-1}_{V_\pm}\pi \J_{\pm} \pi^{-1}_{V_\pm}=\pi \J_{\pm}^2 \pi^{-1}_{V_\pm}=-1.$$
    Next, for $X\in TM$, using orthogonality of $\J_{\pm}$,
    \begin{align*}
        \langle \J_{\pm}(X+(b\pm g)X),\J_{\pm}(Y+(b\pm g)Y)\rangle&=\langle J_{\pm}X+b(J_\pm X)\pm g(J_{\pm}X),J_{\pm}Y+b(J_{\pm}Y)\pm  g(J_{\pm}Y)\rangle\\
        &= \langle X+(b\pm g)X,Y+(b\pm g)Y\rangle.
    \end{align*}
        By direct computation, we have the second line above evaluating to $\pm g(J_{\pm}X,J_{\pm}Y)$ while the third line evaluates to $\pm g(X,Y)$, so $J_{\pm}$ is also orthogonal.
        
        We now check for the involutivity and pluriclosed conditions. Let $X,Y\in T^{1,0}_{\pm}$, i.e., the $\i$-eigenspace of $J_{\pm}$. We have by construction that the $\i$-eigenspace of $\J_\pm$ is $$L_{\pm}=\{X+(b\pm g)X:\ X\in T^{1,0}\}=\{X+(b\mp \i\omega_{\pm})X:\ X\in T^{1,0}\}.$$
        This subbundle is closed under the twisted Courant bracket, which means that
        $$[X+(b\mp \i\omega_{\pm})X,Y+(b\mp \i\omega_{\pm})Y]_{c,H}=[X,Y]+(b\mp \i\omega_{\pm})[X,Y]$$
        {From this we conclude that $[X,Y]\in T^{1,0}_{\pm}$}, and that $i_Yi_X (d(b\mp\i\omega)+H)=0$, by Proposition \ref{integrabilityConditions}. 
        We can make similar claims for $X,Y\in T^{0,1}_\pm$. 
        I.e., $[X,Y]\in T^{0,1}_\pm$ and $i_Yi_X (d(b\pm\i\omega)+H)=0$. Thus, by making an argument of the type of $db\pm d^c\omega+H$, we must conclude that it vanishes, asserting the pluriclosed condition.
\end{proof}
From now on we refer to any generalized SKT structure or classical SKT structure by simply an `SKT structure' because of their equivalence. Unless necessary we  will also suppress the $\pm$ decoration on the SKT structures $J,\J$ to avoid cluttering. Lastly, a \textbf{\gen \Ka}(GK) structure on the Courant algebroid $(E,H)$ is a pair $(\J_1,\J_2)$ of \gen \cx structures such that $[\J_1,\J_2]=0$ and $\G=-\J_1\J_2$ is a \gen metric. For GK structures we have the following equivalence established in \cite{GualThesis}:
 \begin{thm}[\cite{GualThesis}]
     A GK structure as described above is equivalent to a quadruple $(g,I_+,I_-,b)$ for $g$ a Riemannian metric, $b$ a two-form, and $I_\pm$ integrable complex structures compatible with $g$, where
\begin{equation}\label{genKaforms}
    H+db=\mp d_{\pm}^c\omega_\pm.
\end{equation}
 \end{thm}
 Namely, a generalized \Ka  structure is equivalent to a bihermitian structure. Our proofs demonstrating the equivalence between a generalized and classical SKT structure follows the proof in \cite{GualThesis} of the above theorem.
\section{T-Duality}\label{SectTduality}
We introduce T-duality of $T^k$ bundles. In this paper, however, we will deal exclusively with T-duality of $S^1$ bundles.
For generalized Ricci solitons 
with more than one symmetry, the same theory on $S^1$ bundles can be applied to $T^k$ bundles by iterating T-dualities of circle bundles.

\begin{defn}\label{TdualDef}
     Let $M$ and $\tilde M$ be two principal $T^k$ bundles over a common base $B$, equipped with invariant closed three forms $H\in \Lambda^3T^*$ and $\tilde H\in \Lambda^3\tilde T^*$, and connection one forms $\mu$ and $\tmu$, respectively. We say that $(M,H,\mu)$ and $(\tilde M, \tilde H, \tilde \mu)$ are \textbf{topologically T-dual} if there exists a $T^{2k}$-invariant $A\in \Omega^2(M\times_B\tilde M)$ such that $A:\mf{t}^k\otimes\tilde {\mf{t}}^k\to \R$ is nondegenerate satisfying
    \begin{equation}
        p^*H-\tilde p^*\tilde H=dA.
    \end{equation}
\end{defn}
For T-dual $S^1$ bundles, we have $A=p^*\mu\wedge\tilde p^*\tmu$. From now on we suppress the pullbacks unless necessary for clarity.
T-duality induces an isomorphism of differential complexes:
\begin{thm}[\cite{BouwknegtEvslinMathai}]\label{tauMap}
Let $(M^n,H),\ (\tilde M^n, \tilde H)$ be topologically T-dual. We have an isomorphism of differential complexes
$\tau:
(\Omega^{\bullet}_{S^1}(M),d_H)
\to
(\Omega^{\bullet}_{S^1}(\tilde M),d_{\tilde H})$
    \begin{equation}
\tau(\rho)=\int_{T^k}e^A\wedge \rho,
    \end{equation}
    where the integration is happening on the torus fiber of $M\times_B \tilde M\to \tilde M$.
\end{thm}
Notation for the rest of this section is as follows. We will take ${e_\mu}$ to be the generator for the circle action through which we take the T-dual. This is tangent to the fiber and often called the fundamental vector field. We take $\mu$ to be the connection one form of the $S^1$ bundle $(M,H,\mu)$, with curvature $F=d\mu$.

\subsection{The isomorphism of Courant algebroids}

For T-dual $T^k$-bundles $(M^n, H)$ and $(\tilde M^n,\tilde H)$, consider the map of $T^k$-invariant sections of extended tangent bundles $\phi: (TM\oplus T^*M)/T^k\to (T\tilde M\oplus T^*\tilde M)/T^k$ defined by
\begin{equation}
    \phi(X+\xi)=\tilde p_*(\hat X)+p^*\xi+A(\hat X),
\end{equation}
where $\hat X$ is the unique lift of $X$ satisfying
    $p^*\xi(V)=-A(\hat X,V)$
for all $V\in \mf t^k_M$. This condition ensures that the one form $p^*\xi+A(\hat X)$ on $M\times_B \tilde M$ makes sense as a $1$-form on $\tilde M$. For circle bundles in particular, we have the following formulation for $\phi:$
\begin{align}
    \phi(X+f{e_\mu}+\xi+g\mu)=X+ge_{\tmu}+\xi+f\tmu,
\end{align}
where $X$ is horizontal, $\xi$ is \textbf{basic} (namely, $\xi(e_\mu)=0$), and $f,g$ are invariant smooth functions. 
This swap between the tangent and cotangent directions represents the exchange of the quantum numbers for winding and momentum in dual physical theories described by physicists, and is one of the defining hallmarks of T-duality \cite{Buscher}.

The map $\phi$ is in fact an isomorphism between the Courant algebroids of $M$ and $\tilde M$, which we see later will preserve essential properties of generalized geometric structures defined on the generalized tangent bundle.
\begin{thm}[\cite{GCGandTDual}]\label{courantIsomorphism}
    For $(M,H)$ and $(\tilde M,\tilde H)$ T-dual torus bundles, the map $\phi$ as defined above is an isomorphism of Courant algebroids, namely $\phi$ preserves the scalar product and twisted Dorfman bracket:
    $$\langle v_1, v_2\rangle=\langle \phi v_1, \phi v_2\rangle,\ \text{and}\ \phi([v_1,v_2]_H)=[\phi v_1,\phi v_2]_{\tilde H}.$$
\end{thm}
 \subsection{The Buscher rules}
Let $(M,\mu, H)$ and $ (\tilde M,{\tilde \mu}, \tilde H)$ be T-dual triples. For such a general connection $\mu$, we may define the metric and $b$-field on $M$ by
 \begin{align*}
    g&=g_0\mu\odot \mu +2g_1\odot \mu + g_2\\
    b&=b_1\wedge\mu+b_2.
\end{align*}
Here $\odot$ is the symmetric product defined by $\alpha \odot\beta=\tfrac{1}{2}(\alpha\otimes\beta+\beta\otimes\alpha)$.
The $g_i$ and $b_i$ are basic tensors of degree $i$. 
The connection $\mu$ induces a decomposition of the invariant elements of the tangent bundle $T/TS^1\cong TB\oplus \mf t$. We say that $X\in T$ is \textbf{horizontal} if $\mu(X)=0$. Let $\{e_i\}$ be an orthonormal basis spanning the horizontal space.
\begin{thm}[Buscher Rules, \cite{Buscher}]\label{BuscherRules}
    Let $g, b$ be an $S^1$ invariant metric and two-form on the circle bundle $(M,H)$ defined as above. Then for the T-Dual, $(\tilde M, \tilde H)$, we have 
  \begin{align}
        \tilde g&=\tfrac{1}{g_0}{\tilde \mu}\odot{\tilde \mu}-\tfrac{2}{g_0}b_1\odot{\tilde \mu} + g_2+\tfrac{b_1\odot b_1-g_1\odot g_1}{g_0},\ 
        &&\tilde b =-\tfrac{1}{g_0}g_1\wedge{\tilde \mu}+b_2+\tfrac{1}{g_0}g_1\wedge b_1.
    \end{align}
\end{thm}
For $\mu=\mu_g=\tfrac{g({e_\mu},\cdot)}{g({e_\mu},{e_\mu})}$,  we have a canonical orthogonal decomposition of $g$ given by the fundamental vector field $e_\mu$:
$$g=g_0\mu\odot\mu + g_2.$$ For the rest of this paper we use this canonical choice of connection, which is possible by the following observation:
\begin{lem}[\cite{TDuality} Lemma 5.7]\label{JeffsLemma}
    Let the triples $(M,H,\mu),\ (\tilde M, \tilde H, \tmu)$ be topologically T-dual $S^1$ bundles. Let $(g,b)$ and $(\tilde g, \tilde b)$ be the T-dual pairs induced by the generalized metrics $\G$ and $\ \tilde \G$, respectively. Then \ref{TdualDef} holds for the triples $(M,H+db,\mu_g)$ and $(\tilde M, \tilde H+d\tilde b, \tmu_{\tilde g})$.
\end{lem}

\section{T-Duality of Generalized Geometric Structures}\label{SectGenSKTStructsTduality} 
Manifolds with principal $T^k$ action equipped with a generalized complex structure enjoy a preservation of those structures via T-duality: 
\begin{thm}[\cite{GCGandTDual}]\label{StructuresUnderTduality}
    Let $(M,H),\ (\tilde M, \tilde H)$ be T-dual $T^k$ principal bundles. Then any generalized complex, generalized SKT, or generalized \Ka structure on $M$ which is invariant under the torus action is transformed via $\phi$ to a structure of the same kind on $\tilde M$.
\end{thm}

We will briefly sketch how the above is true for SKT and GK structures in the following two propositions, as it is an immediate consequence of the isomorphism $\phi$.

\subsection{SKT structures}
For SKT structures, we transport them via T-duality in the following way. If $M$ is a $T^k$ bundle over a base $B$ with a generalized SKT structure $(\G, \J)$, consider the pair
$$(\tilde \G:=\phi\G\phi^{-1},\ \tilde \J :=\phi\J\phi^{-1}).$$
\begin{prop}[\cite{GCGandTDual}]\label{TdualofSKT}For a $T^k$-invariant SKT structure $(\G,\J)$ on the $T^k$ bundle $M$, the T-dual pair
    $(\tilde \G,\tilde \J)$ is also SKT.
\end{prop}
\begin{proof} Let $\J: V_\pm\to V_\pm$ be a SKT structure of $\pm$ chirality.
The isomorphism $\phi$ between invariant elements determines the $\pm 1$-eigenspaces of $\tilde \G$, namely $\phi(V_{\pm})=\tilde V_{\pm}=\{X+(\tilde b\pm \tilde g)X\}$, which then by its definition determines the classical data of $\tilde g$ and $\tilde b$, as shown by the Buscher rules (Theorem \ref{BuscherRules}). Thus, for $\J$ defined on $V_\pm$, so is $\tilde\J$ defined on $\tilde V_\pm$ since $\phi(V_\pm)=\tilde V_\pm$. 

We now check the SKT conditions. That $\tilde \J^2=\phi\J^2\phi^{-1}=-1$ is immediate. Orthogonality follows since $\phi$ preserves the scalar product as described in Theorem \ref{courantIsomorphism}.
Lastly, involutivity follows just as easily since $\phi$ preserves the Dorfman bracket as a Courant isomorphism.
\end{proof}
\subsection{Generalized \Ka structures}Let $\J_1$ and $\J_2$ be two generalized complex structures. Let
$L_1$ be the $\i$-eigenbundle of $\J_1$, and
$\bar L_1$ be the $-\i$-eigenbundle of $\J_1$. Similarly, let
$L_2$ be the $\i$-eigenbundle of $\J_2$, and
$\bar L_2$ the $-\i$-eigenbundle of $\J_2$. {Let 
$K^{\pm}$ be the intersection of the $\i$-eigenbundle of $\J_1$ and the $\pm\i$-eigenbundle of $\J_2$, namely $K^+=L_1\cap L_2,\ K^-=L_1\cap \bar L_2$.}
We have $\G=-\J_1\J_2$ where by \cite{GualThesis}, 
\begin{align}
        &\J_1=\pi_{V_+}^{-1}I_+\pi P_++\pi_{V_-}^{-1}I_-\pi P_-,\ 
        &&\J_2=\pi_{V_+}^{-1}I_+\pi P_+-\pi_{V_-}^{-1}I_-\pi P_-.
\end{align}
In matrix form means that
\begin{align}
    &\G=e^b
\begin{pmatrix}
    0&g^{-1}\\
    g&0\\
\end{pmatrix}e^{-b},\ 
    &&\J_{1/2}=\tfrac{1}{2}e^b\begin{pmatrix}
    I_+\pm I_-&-\omega_+^{-1}\pm\omega_-^{-1}\\
    \omega_+\mp\omega_-&-(I^*_+\pm I^*_-)\\
\end{pmatrix}e^{-b},
\end{align}
where $J^*\alpha=\alpha(J)$.
\begin{rmk}\label{generalized \Ka isASumOfSKTs}
    Let $\mc I_+$ be the positive chirality SKT structure determined by $I_+$ as defined in line \ref{GenGandJ}. Similarly, let $\mc I_-$ be the negative chirality SKT structure determined by $I_-$. We can see that  $\mc J_1=\mc I_++\mc I_-$ while $\mc J_2=\mc I_+-\mc I_-$. So a \gen \Ka structure is a pair composed of both the sum and difference of two \gen SKT structures of opposite chiralities.
\end{rmk} 
We will show that
$\tilde\G=\phi\G\phi^{-1}$ is also a generalized \Ka structure. We use the following proposition.
\begin{prop}[\cite{GualThesis}]\label{genKaconditions}
    A generalized \Ka  structure on a real 2n-dimensional manifold is equivalent to the specification of two complex rank n subbundles $K^+,\ K^-$ of $(T\oplus T^*)\otimes \C$ such that
    \begin{enumerate}
        \item $K^{\pm}$ are isotropic,
        \item $K^+\perp K^-$ and $K^+\perp\overline{K^-}$, where the orthogonality is with respect to the inner product $\l\cdot,\cdot\r$,
        \item $K^{\pm}$ are $\pm$-definite, i.e.,
        $$\pm \langle x, \bar x \rangle>0\ \forall x\in K^{\pm},\ x\neq 0,$$
        \item $K^{\pm}$ and $K^+\oplus K^-$ are closed under the Dorfman bracket.
    \end{enumerate}
\end{prop}
\begin{lem}[\cite{GCGandTDual}]\label{Tdualgeneralized \Ka }
    For $\G=-\J_1\J_2$ a generalized \Ka  structure on $M$, so is the T-dual structure
    $\phi \G\phi^{-1}=\tilde\G=-\tilde\J_1\tilde\J_2$ generalized \Ka  on $\tilde M$.
\end{lem}
\begin{proof} One can check the items listed in Proposition \ref{genKaconditions}:
\begin{enumerate}
    \item We have that $\tilde K^{\pm}$ is isotropic since $K^{\pm}$ is isotropic and $\phi$ preserves the scalar product. Namely, $\langle a, b\rangle=\langle\phi(a),\phi(b)\rangle$ and $\phi(K^{\pm})=\tilde K^{\pm}$, so for $a,b\in \tilde K^{\pm}$ we have
    $\langle a,b\rangle=\langle \phi^{-1}(a),\phi^{-1}(b)\rangle=0.$
    \item Since  $\overline{\tilde K^{\pm}}=\overline{\phi(K^{\pm})}=\phi(\overline{K^{\pm}})$ and the scalar product is preserved, then for $a\in \tilde K^+$ and $b\in \tilde K^-$,
    $\langle a, b\rangle=\phi\langle \phi^{-1}(a),\phi^{-1}(b)\rangle=0.$
    Similarly for $K^+\perp \bar K^-$.
    \item This item follows similarly to the previous item.
    \item This item follows since $\phi$ preserves the Dorfman bracket.
\end{enumerate}
\end{proof}
{\begin{rmk}
In the above Lemma we discussed how the T-dual of a GK structure $(\J_{1},\J_2)$ is another GK pair $(\tilde \J_{1},\tilde \J_{2})$. 
On the other hand, if we separated this GK  pair into the SKT structures $(\G,\mc I_+)$ and $(\G,\mc I_-)$ as described in Remark \ref{generalized \Ka isASumOfSKTs}, and individually took their T-duals to get $(\tilde \G,\tilde{\mc I_+})$ and $(\tilde \G,\tilde{\mc I_-})$, putting these structures together gives the original T-dual generalized \Ka  pair $(\tilde\J_{1},\tilde\J_{2})$. Namely, 
\begin{align*}
    \tilde \J_{1/2}&=\phi \J_{1/2}\phi^{-1}=\phi(\mc I_+\pm \mc I_-)\phi^{-1}
    =\phi\mc I_+\phi^{-1}\pm\phi \mc I_-\phi^{-1}
    =\tilde{\mc I}_+ \pm \tilde {\mc I}_-.
\end{align*}
\end{rmk}}
We now comment on how a commuting GK structure is transported through T-duality. A bihermitian structure $(g,I_+,I_-)$ is transported through T-duality to $(\tilde g,\tilde I_+,\tilde I_-)$, where $\tilde g$ conforms to the Buscher rules and 
    \begin{align}\label{dualGKBuscher}
        \tilde I_\pm w&=\begin{cases}
           I_\pm w &w\in \l e_{\tmu},\tilde Je_{\tmu}\r^\perp\\
           \pm\tfrac{1}{g_0}I_\pm e_\mu &w=e_{\tmu}\\
           \mp g_0e_{\tmu} & w=I_{\pm}e_\mu
        \end{cases}
    \end{align}
    (see \cite{GCGandTDual}).

\begin{rmk}\label{psiDef}
    Let $\psi_\pm=\pi_{\tilde V_{\pm}}\phi\pi_{ V_{\pm}}^{-1}$. Since $\tilde \J=\phi\J\phi^{-1}$, and $J=\pi \J_{\pm}\pi_{V_\pm}^{-1}$ (Proposition \ref{genSKTtoSKT}),
    \begin{align}
        \tilde J&=\tilde\pi (\phi\J\phi^{-1})\tilde \pi^{-1}_{\tilde V_\pm}=\tilde\pi \phi \pi^{-1}J_{\pm}\pi\phi^{-1}\tilde\pi^{-1}=\psi_{\pm}J_{\pm}\psi_{\pm}^{-1}.
    \end{align}

\end{rmk}
\begin{lem}\label{GKCommute1}
Consider the GK manifold $(M^{2n},g,I_+,I_-)$ with an $S^1$ action generated by $e_\mu$. Let $U\subseteq M$ be the locus on which $[I_+,I_-]=0$.  
    Consider the further restriction to the locus $W\subseteq U$ where $I_+e_\mu=\pm I_- e_\mu$, namely $I_+$ and $I_-$ agree on the fiber up to a sign. Then on the T-dual GK manifold $(\tilde M^{2n},\tilde g,\tilde I_+,\tilde I_-)$, we have
    $$[\tilde I_+,\tilde I_-]=0$$ 
    on the locus $\tilde{W}$ T-dual to $W$. In particular,  $\{\tilde T^*_p:\ p\in\tilde W\}\subseteq \ker(\tilde \sigma)$ is a subset of the kernel of the dual Hitchin-Poisson tensor $\tilde \sigma =\tfrac{1}{2}[\tilde I_+,\tilde I_-]\tilde g^{-1}$.
\end{lem}
\begin{proof}
     Using  \eqref{dualGKBuscher}, we see that, for $w\in \l e_\mu,I_+e_\mu,I_-e_\mu \r^\perp$,
    \begin{align*}
        \tilde I_+\tilde I_- w&= I_+ I_- w=I_- I_+w=\tilde I_- \tilde I_+w.
    \end{align*}
     Next we see that 
    \begin{align*}
        \tilde I_+\tilde I_- e_{\tmu}&=\tilde I_+(-\tfrac{1}{g_0}I_- e_\mu)=\mp \tfrac{1}{g_0}\tilde I_+(I_+ e_\mu)=\mp \tfrac{1}{g_0}(-g_0e_{\tmu})=\pm e_{\tmu}\\
        \tilde I_-\tilde I_+e_{\tmu}&=\tilde I_-(\tfrac{1}{g_0}I_+e_\mu)=\pm\tfrac{1}{g_0}\tilde I_-(I_-e_\mu)=\pm\tfrac{1}{g_0}(g_0e_{\tmu})=\pm e_{\tmu}
    \end{align*}
    and 
    \begin{align*}
        \tilde I_+\tilde I_- (I_+ e_\mu)&=\pm \tilde I_+\tilde I_-(I_-e_\mu)=\pm \tilde I_+(g_0e_{\tmu})=\pm I_+ e_\mu\\
        \tilde I_-\tilde I_+ (I_+ e_\mu)&=\tilde I_-(- g_0 e_{\tmu})=I_- e_\mu =\pm I_+ e_\mu.
    \end{align*}
    So $[\tilde I_+,\tilde I_-]=0$ on $\tilde W$.
\end{proof}
{ For the following lemma, we take $\mc H_{\pm}=\l e_\mu,I_\pm e_{\mu}\r^\perp$}
\begin{lem}\label{GKCommute2}
    Consider the GK manifold $(M^{2n},g,I_+,I_-)$ with an $S^1$ action generated by $e_\mu$, which has T-dual $(\tilde M^{2n},\tilde g,\tilde I_+,\tilde I_-)$. Let $U\subseteq M$ be the locus on which $[I_+,I_-]=0$. Consider further the locus $X:=\{I_+ e_\mu\neq\pm I_- e_\mu\}\cap U\subseteq U$. On $T_pM$ for $p\in X$ we then may express $I_+e_\mu$ and $I_-e_\mu$ as
    \begin{align}\label{DecomposeIemu}
        I_-e_\mu=u+\rho I_+e_\mu,\ u\in \mc H_{+},\ \text{and } I_+e_\mu=v+\rho I_-e_\mu,\ v\in \mc H_{-},
    \end{align}
    where $\rho =\tfrac{1}{g_0}\l I_+e_\mu, I_-e_\mu\r$.
    We also define a function $h$ on $\mc H_+\cap\mc H_-\subset T_pX$ by 
    $$h(w):=\tfrac{\l I_+w,I_-e_\mu\r}{g_0}=\tfrac{\l I_- w, I_+e_\mu\r}{g_0}.$$ 
    Then on the locus $\tilde X$ T-dual to $X$ we have the following:
        \begin{enumerate}
        \item The commutator $[\tilde I_+,\tilde I_-]$ can be expressed as:
        \begin{align}
            [\tilde I_+,\tilde I_-]w&=\begin{cases}
                -2h(w)g_0e_{\tmu}&\ w\in \mc H_+\cap\mc H_-\\
                -\tfrac{2}{g_0}I_+u &\ w=e_{\tmu}\\
                2v &\ w= I_-e_\mu\\
                -2u&\ w= I_+e_\mu.
            \end{cases}
        \end{align}
            \item For $w\in\mc H_+\cap\mc H_-$, we may set 
            $ I_+w=\alpha+hI_-e_\mu\ \text{and }I_-w=\beta+hI_+e_\mu$
            where $\alpha\in \mc H_-$ and $\beta\in \mc H_+$. Then, for the anticommutator we have
            \begin{align}
            \{\tilde I_+,\tilde I_-\}w&=\begin{cases}
                2\rho w&\ w\in \l e_{\tmu}, I_+e_\mu, I_-e_\mu\r\\
                2 I_-\alpha=2I_+\beta&\ w\in \mc H_+\cap\mc H_-.
            \end{cases}
            \end{align}
           where $I_-\alpha\in \mc H_+\cap\mc H_-$.
            \item If $n=2$, 
            then $\{\tilde I_+,\tilde I_-\}=2\rho \Id.$
        \end{enumerate} 
\end{lem}
\begin{proof}
    We check commutativity on the following frame: 
    $\{e_{\tmu},I_+e_\mu, I_-e_\mu,\mc H_{-}\cap \mc H_{+}\}$, which is linearly independent on $X$ but not necessarily orthogonal. Notice that on $\mc H_{-}\cap \mc H_{+}$, $\tilde I_\pm$ acts on these elements as $I_\pm$ would (see \ref{dualGKBuscher}).
    
    { Let $w\in \mc H_+\cap\mc H_-$. We may express $I_+w$ and $I_-w$ in the following orthogonally decomposed form: 
    \begin{align}\label{IonW}
        I_+w=\alpha+h(w)I_-e_\mu\ \text{and }I_-w=\beta+h(w)I_+e_\mu,
    \end{align} where $\alpha\in \mc H_-$, $\beta\in \mc H_+$, and $h(w)=\tfrac{\l I_+w,I_-e_\mu\r}{g_0}=\tfrac{\l I_- w, I_+e_\mu\r}{g_0}$.
    We then have
    \begin{align*}
        \tilde I_+\tilde  I_- w&= \tilde I_+  I_-w= \tilde I_+(\beta +h(w)I_+e_\mu)=I_+\beta-h(w)g_0 e_{\tmu}\\
         \tilde I_-\tilde  I_+ w&=\tilde I_-I_+w=\tilde I_-(\alpha+h(w)I_-e_\mu)=I_-\alpha+h(w)g_0e_{\tmu}.
    \end{align*}
    Applying $I_-$ to the first equality in line \eqref{IonW}, $I_+$ to the second, and the commutativity of $I_+,I_-$ we see that $I_+\beta=I_-\alpha\in \mc H_+\cap\mc H_-$, so 
    $$[\tilde I_+,\tilde I_-]w=-2h(w)g_0e_{\tmu},\ \{ \tilde I_+,\tilde I_-\}w=2 I_-\alpha.$$ 
    When $n=2$, then $\mc H_-\cap\mc H_+=\l w\r$ is one dimensional. Then for $I_+w$ as in \eqref{IonW}, $I_-\alpha\in \l w\r.$ In particular, since 
    $|\alpha|^2=|w|^2-h(w)^2g_0$
    and 
    $\tfrac{\l I_-\alpha,w\r^2}{|w|^4}|w|^2=|I_-\alpha|^2=|\alpha|^2$,
    we have
    \begin{align*}
        I_-\alpha&= \tfrac{\l I_-\alpha, w\r}{|w|^2}w
        =\tfrac{|w|\sgn(\l I_-\alpha, w\r)\sqrt{|w|^2-h(w)^2g_0}}{|w|^2}w=\tfrac{\sgn(\l I_-\alpha, w\r)\sqrt{|w|^2-h(w)^2g_0}}{|w|}w.
    \end{align*}
    To simplify further we note that $w_0:=I_+I_-e_\mu+\rho e_\mu\in \l e_\mu, I_+e_\mu, I_-e_\mu\r^\perp,$  so any $w\in \mc H_+\cap\mc H_-$ is a multiple of $w_0$. Then 
    {\begin{align*}
       |w_0|^2&= \l I_+I_-e_\mu+\rho e_\mu, I_+I_-e_\mu+\rho e_\mu \r=g_0+2\l \rho e_\mu, I_+I_-e_\mu\r+\rho ^2g_0=g_0(1-\rho ^2)
    \end{align*}
    and 
    \begin{align*}
        h(w_0)&=\tfrac{1}{g_0}\l I_+ w_0, I_- e_\mu\r=\tfrac{1}{g_0}\l I_+(I_+I_-e_\mu+\rho e_\mu), I_-e_\mu\r=\tfrac{1}{g_0}\l -I_-e_\mu+\rho I_+e_\mu, I_-e_\mu\r=-(1-\rho ^2).
    \end{align*}
    It then follows that
 \begin{align*}
        I_-\alpha&=\tfrac{\sgn(\l I_-\alpha, w_0\r)\sqrt{|w_0|^2-h(w_0)^2g_0}}{|w_0|}w_0\\
        &=\sgn(\l I_-\alpha, w_0\r)\sqrt{\tfrac{g_0(1-\rho^2)-(1-\rho^2)^2g_0}{g_0(1-\rho^2)}}w_0=\sgn(\l I_-\alpha, w_0\r)\sqrt{{1-(1-\rho^2)}}w_0=\rho w_0,
    \end{align*}   
    }
    and so
    \begin{align*}
        \{ \tilde I_+,\tilde I_-\}w=2\rho w.
    \end{align*}
    }
    Next we observe that
    \begin{align}\label{ontmuDirection}
    \begin{split}
                \tilde I_+\tilde  I_- e_{\tmu}&=-\tfrac{1}{g_0}\tilde I_+(I_- e_\mu)=-\tfrac{1}{g_0}\tilde I_+(u+{\rho}I_+e_\mu)=-\tfrac{1}{g_0}I_+u-\tfrac{{\rho}}{g_0}\tilde I_+(I_+e_\mu)=-\tfrac{1}{g_0}I_+u+{\rho}e_{\tmu}\\
                \tilde I_-\tilde  I_+ e_{\tmu}&=\tfrac{1}{g_0}\tilde I_-(I_+ e_\mu)=\tfrac{1}{g_0}\tilde I_-(v+{\rho}I_-e_\mu)=\tfrac{1}{g_0} I_-v+\tfrac{{\rho}}{g_0}\tilde I_-(I_-e_\mu)=\tfrac{1}{g_0}I_-v+{\rho}e_{\tmu}.
        \end{split}
    \end{align}
    Taking \ref{DecomposeIemu} and applying $I_+$ to the first equation, $I_-$ to the second, and the commutativity of $I_+,I_-,$ we get that $I_+u=I_-v\in \mc H_+\cap \mc H_-$. 
    It follows that $$[\tilde I_+,\tilde I_-]e_{\tmu}=-\tfrac{2}{g_0}I_+u,\ \{\tilde I_+,\tilde I_-\}e_{\tmu}=2\rho e_{\tmu}.$$
    
    Next we have 
    \begin{align*}
        \tilde I_+\tilde  I_-(I_- e_\mu)&=\tilde I_+(g_0 e_{\tmu})=I_+e_{\mu}=v+{\rho}I_-e_\mu\\
        \tilde I_-\tilde  I_+(u+{\rho}I_+e_\mu)&=\tilde I_-(I_+u-g_0{\rho}e_{\tmu})=\tilde I_-(I_+u)+{\rho}I_-e_\mu=\tilde I_-(I_-v)+{\rho}I_-e_\mu=-v+{\rho}I_-e_\mu,
    \end{align*}
    so $[\tilde I_+,\tilde  I_-]I_-e_\mu=2v$ and $\{\tilde I_+,\tilde I_-\}I_-e_\mu=2{\rho}I_-e_\mu$.
    Finally we check 
    \begin{align*}
        \tilde I_+\tilde  I_-(I_+ e_\mu)&=\tilde I_+\tilde  I_-(v+\rho I_-e_\mu)=\tilde I_+(I_-v+{\rho}g_0e_{\tmu})=\tilde I_+(I_+u)+{\rho}I_+e_\mu=-u+{\rho}I_+e_\mu\\
        \tilde I_-\tilde  I_+(I_+ e_\mu)&=\tilde I_-(-g_0e_{\tmu})=I_-e_\mu=u+{\rho}I_+e_\mu,
    \end{align*}
    so $[\tilde I_+,\tilde  I_-]I_+e_\mu=-2u$ and $\{\tilde I_+,\tilde I_-\}I_+e_\mu=2{\rho}I_+e_\mu$.
\end{proof}
When $[I_+,I_-]$ commute, this induces a splitting of the tangent bundle $TM=T^+\oplus T^-$, where $T^{\pm}$ is the $\pm 1$ eigenspace of the product $I_+I_-$, see \cite{ApostGual}. So the condition that $I_+e_\mu=\pm I_- e_\mu$ is asking $e_\mu$ to be strictly contained in either $T^+$ or $T^-$.
{\begin{ex}
 Consider the standard diagonal BHE Hopf surface $M\simeq S^3\times S^1$ with fundamental group generated by 
    $$\gamma(z_1,z_2)=(\alpha z_1,\beta z_2),\ 0<\alpha=\beta<1.$$ 
The odd-type (i.e., commuting) \textbf{generalized \Ka Ricci soliton (GKRS)} on this Hopf surface is the unique odd-type structure (see \cite{StreetsUstinovskiy} for the classification of GKRS and \cite{ApostGual} for the classification of odd-type GK structures of compact complex surfaces), and has constant soliton potential. 

One can obtain this GKRS structure as follows: set $I$ to be the standard complex structure on $\C^2$ and let $J$ be similarly defined except for a swap of the orientation on the $z_2$ plane. On $M$, $(I,J)$ descend to a commuting GK structure for the Hopf-Boothby metric
$g_z=\tfrac{1}{|z|^2}g_{euc}$
(see \cite{genRicFlow} Example 7.76). 
The $S^1$ fibers  are the projections through the origin of the radial lines  $r\tfrac{\del}{\del r}$, and the generating vector field $V$ is not globally strictly contained in $T^+$ or $T^-$. The locus $W$ for which $V$ is either contained in $T^+$ or $T^-$ is the projections through the origin of the coordinate axes $z_1,z_2$. 

When we take the T-dual of $(M,H=-d^c\omega_I\omega_I=d^c_J\omega_J)$ with respect to the biholomorphic vector field $V$, as $H$ is basic,
     we get the T-dual GKRS $(\tilde M_V,\tilde H=H)$. The dual bihermitian pair $(\tilde I_V,\tilde J_V)$ on $\tilde M$ does not commute globally. 
    Since $M$ is a complex surface, the above Lemma shows that $[\tilde I,\tilde J]\not\equiv 0$ away from $\tilde W$, while the anticommutator satisfies $\{ \tilde I, \tilde J\}=2\rho \Id$, with $\rho$ as in Lemma \eqref{GKCommute2}.

    When the symmetry is a biholomorphic Hopf fibration ($KV$, $K=I,J$), topologically $M$ and $\tilde M$ are self dual, which is a consequence of $S^3$ being self dual with respect to a Hopf fibration. The symmetry $KV$ is also strictly contained in $T^+$ or $T^-$ on the locus $W$. 
    Associating the T-duals again with the original manifold, one obtains the following commutative diagram:

    \begin{center}
\begin{tikzcd}
 & {(M,g_{HB},H,I,J)}
 \arrow[ld, "\text{T-duality}"'] \arrow[rd, "\text{T-duality}"] 
 & \\
{(\tilde M_V,g_{HB},H,I,\tilde J_V)}
&     
&{(\tilde M_{IV},g_{HB},\tilde H,\tilde I_{IV},\tilde J_{IV})} \arrow[d, "{\rho_{IV}}"] \\
& 
&{(M,g_{HB},H,\rho_{IV}^* I, J)}
\arrow[llu,"{\rho_{V}}"]  
,           
\end{tikzcd}
\end{center}
where $\rho_V$ and $\rho_{IV}$ act as the identity except for on their respective fibers. Namely, ${\rho_{IV}}_*$ maps $\tilde I\tilde V\mapsto-IV$  which inverts the Hopf fiber direction, and $\rho_V$ inverts the action on the trivial $S^1$ factor. Since $\{ V,IV\}$ is a complex line in $I$, $\rho_V^*\rho_{IV}^*I=I$.
\end{ex}
}
\subsection{Strong torsion almost Hermitian structures} \label{ACSandNijForms}In this subsection we consider almost complex structures for which the Nijenhuis tensor, when viewed as a three-tensor, is a three form. Additionally imposing that the torsion $H$ is closed yields a \textbf{strong torsion almost Hermitian structure}.

The definition of a generalized almost complex structure for which there exists a unique connection making the data parallel is much akin to that of the generalized SKT structure. For the almost complex structure $J$ we set on the generalized tangent bundle
\begin{align}
    \mc J&:=\tfrac{1}{2}\begin{pmatrix}
    J &  -\omega^{-1}\\
    \omega& -J^*
    \end{pmatrix}:V_+\to V_+
\end{align}
(compare with  \eqref{GenGandJ}). We focus in this paper on almost complex structures of positive chirality. For those that are of negative chirality, $\mc J$ is defined on $V_-$, and all observations in this paper follow similarly for the negative chirality case. That this map squares to $-1$ and is compatible with the scalar product follows similarly to the proof of Proposition \ref{PropSKTtoGenSKT}.
It follows that the T-dual endomorphism $\tilde \J:=\phi\J\phi^{-1}$ is also a generalized almost complex structure, which  induces data $(\tilde g,\tilde J)$. In particular, we have that
\begin{align*}
    \tilde J=\psi_+J\psi_+^{-1}
\end{align*}
is an almost complex structure, where the $\psi_+$ are defined in
 Remark \ref{psiDef}.
We now introduce the following notation: if $Z$ is a vector in $TM$, denote $Z^{\pm}=Z+(b\pm g)Z$ to be its lift to $V_{\pm}$. Similarly for vectors in $T\tilde M$.
We let $N_3$ be the Nijenhuis tensor viewed as a three-tensor, where the standard Nijenhuis tensor is $N$, i.e., $N_3=(N)^\flat.$ 
By \cite{FriedrichIvanov}, this is equivalent to the existence of a unique connection which preserves the almost complex Hermitian structure $(g,J)$. 
The torsion of this unique connection is $H=-d^c\omega+N.$

Recall that on the generalized tangent bundle, integrability of a subbundle 
$$L=\{X+cX:\ X\in \Gamma(E),\ c\in \Lambda^2,\ E\subset TM\}$$
is dependent on being closed with respect to the Courant bracket.
We have the \textbf{\gen Nijenhuis tensor} \cite{PQ} $\mc N:V_+\times V_+\to T\oplus T^*$ defined by
\begin{align*}
\mc N(X^+,Y^+):&=P_{L^c}[X^+-\i\J X^+,Y^+-\i\J Y^+]_{c,H}=P_{L^c}[{(X^{1,0})^+},(Y^{1,0})^+]_{c,H},
\end{align*}
 where $L^c$ is the complement of $L$. This vanishes precisely when conditions of Proposition \ref{integrabilityConditions} are met (with $\sigma=-\i\omega$, $L$ is the lift of $T^{1,0}$ to $V_+$), since for $X,Y\in \Gamma (E)$, we have
\begin{align*}
    P_{L^c}[X-\i\omega X,Y-\i\omega Y]_{c,H}
    &=P_{L^c}([X,Y]-\i\omega [X,Y]+
    i_Yi_X(-\i d\omega+H)).
\end{align*}
We can compute further that, when $J$ has a three-form Nijenhuis tensor,
\begin{align*}
    P_{L^c}[X-\i\omega X,Y-\i\omega Y]_{c,H}
    &=P_{L^c}([X,Y]-\i\omega[X,Y]+
    i_Yi_X(-\i d\omega+H))\\
    &=P_{L^c}([X,Y]-\i\omega[X,Y]+
    i_Yi_X(-\i (d\omega)^{1,2+2,1}-\i d\omega^{0,3+3,0}+H))\\
    &=P_{L^c}([X,Y]^{1,0+0,1}-\i\omega[X,Y]^{1,0+0,1}\\
    &\ \ \ +i_Yi_X(-\i (d\omega)^{1,2+2,1}-\i d\omega^{0,3+3,0}-d^c\omega^{1,2+2,1}-d^c\omega^{0,3+3,0}+N_3))\\
    &=-\tfrac{1}{4}N(X,Y)^- +i_Yi_X(-\i d\omega^{0,3+3,0}-d^c\omega^{0,3+3,0}+N_3)\\
    &=-\tfrac{1}{4}N(X,Y)^+
\end{align*}
where the above use computations shown in \cite{FriedrichIvanov}.
We now consider what it means to take the T-dual of an almost complex structure $(g,J)$ with corresponding $H$-field as provided by  \cite{FriedrichIvanov}. 

\begin{lem}
    Let $(M^n,g,J)$ be an almost complex manifold with $S^1$ symmetry generated by $e_\mu$, for which the Nijenhuis tensor is a three-form. Let $(\tilde M^n,\tilde g,\tilde J)$ be the T-dual almost complex manifold and let $X,Y\in \tilde T^{1,0}$. Then we have
    \begin{align}
        \tilde {\mc N}(X^+,Y^+)=\phi \mc N(\phi^{-1}X^+,\phi^{-1}Y^+)
    \end{align}
\end{lem}
\begin{proof}
    We have $\phi P_{L^c}=P_{ {\tilde L}^c}\phi,$ so then
    \begin{align*}
        \phi P_{L^c}[\phi^{-1}(X-\i\tilde \omega X),\phi^{-1}(Y-\i\tilde \omega Y)]_{c,H}&= P_{{\tilde L}^c}\phi[\phi^{-1}(X-\i\tilde \omega X),\phi^{-1}(Y-\i\tilde \omega Y)]_{c,H}\\
        &=P_{{\tilde L}^c}[\phi\phi^{-1}(X-\i\tilde \omega X),\phi\phi^{-1}(Y-\i\tilde \omega Y)]_{c,\tilde H}\\
        &=\tilde {\mc N}(X^+,Y^+).
    \end{align*}
\end{proof}
\begin{lem}\label{Nij3FonDual}
    Let $(M^n,g,J,H)$ be a strong torsion almost Hermitian manifold with $S^1$ symmetry. Let $(\tilde M^n,\tilde g,\tilde J,\tilde H)$ be the T-dual almost complex manifold. Then the Nijenhuis tensor $\tilde N$ on $\tilde M$ is also a three-form, in particular, the unique torsion preserving $(\tilde g,\tilde J)$ is
    $H_{\tilde J}=-d^c\tilde \omega+\tilde N$ which is precisely the T-dual three form flux $\tilde H$.
\end{lem}
\begin{proof}
    We show that $\tilde H$ preserves $\tilde J$, which means by \cite{FriedrichIvanov} that $\tilde N$ is a three-form and $\tilde H=-d^c\tilde\omega+\tilde N$. In particular, we show that for all $X,Y,Z\in T{\tilde M}/S^1$
    \begin{align*}
        0=\l(\tilde \nabla^B_X\tilde J)Y,Z\r&=\l \tilde\nabla^B_X\tilde JY,Z\r+\l \tilde\nabla^B_X\tilde Y,\tilde JZ\r.
    \end{align*}
    which is equivalent to showing the following vanishing identity on $T\oplus T^*$ (\cite{genRicFlow} Proposition 3.14)
    \begin{align*}
       0&= \l P_{\tilde V_+}[X^-,(\tilde JY)^+]_{\tilde H},Z^+\r+ \l P_{\tilde V_+}[X^-,Y^+]_{\tilde H},(\tilde JZ)^+\r\\
        &= \l P_{\tilde V_+}[X^-,\tilde \J(Y^+)]_{\tilde H},Z^+\r+ \l P_{\tilde V_+}[X^-,Y^+]_{\tilde H},\tilde\J (Z^+)\r.
    \end{align*}
    For this we use the corresponding vanishing equation which we assume to be true on $M$, and the T-duality isomorphism $\phi$. Let $U^-,V^+,W^+$ be the preimages of $X^-,Y^+,Z^+$ under $\phi$, respectively. We have
    \begin{align*}
         0&= \l P_{ V_+}[U^-,\J(V^+)]_{ H},W^+\r+ \l P_{ V_+}[U^-,V^+]_{ H},\J(W^+)\r\\
         &=\l P_{\tilde V_+}([\phi U^-,\phi \J(V^+)]_{\tilde H}),\phi(W^+)\r+ \l P_{\tilde V_+}([\phi U^-,\phi V^+]_{\tilde H}),\phi(\J(W^+))\r\\
         &=\l P_{\tilde V_+}([X^-,\phi \J\phi^{-1}(Y^+)]_{\tilde H}),Z^+\r+ \l P_{\tilde V_+}([X^-,Y^+]_{ \tilde H}),\phi\J\phi^{-1}(Z^+))\r\\
         &=\l P_{\tilde V_+}([X^-,\tilde{\J}(Y^+)]_{\tilde H}),Z^+\r+ \l P_{\tilde V_+}([X^-,Y^+]_{\tilde H}),\tilde{\J}(Z^+))\r.
    \end{align*}
\end{proof}

With the above, we can now state the following:
\begin{thm}\label{TdualOfACS3FN}
Let $(M^{2n},g,H,J)$ be a manifold with strong torsion almost Hermitian structure and $S^1$ symmetry.  Let $(\tilde M^{2n},\tilde g,\tilde H,\tilde J)$ be the T-dual almost complex manifold. We then have that the Nijenhuis tensor $\tilde N$ for $\tilde J$ is also a three form, and the T-dual three form flux $\tilde H$ obtained by the Buscher rules is the torsion of the unique connection  preserving $(\tilde g,\tilde J).$ In particular, $(\tilde M^{2n},\tilde g,\tilde H,\tilde J)$ is skew torsion almost Hermitian.
\end{thm}

\subsection{The divergence and generalized Ricci operators}\label{SubSecDivandRic}
A \textbf{divergence operator} $\div$ on a Courant algebroid $E$ is a differential operator with a Leibniz rule,
$$\div(fa)=\pi(a)(f)+f\div(a).$$
The \textbf{Riemannian divergence} is the operator
$$\div^{\G}(a)=\frac{L_{\pi(a)}m^g}{m^g},$$
where $g$ is the Riemannian metric associated with $\mc G$, and $m^g$ is the associated Riemannian density. Every other divergence can be written in the form
$$\div=\div^{\G}-\l e,\cdot\r,$$
for some modification $e\in E$. Divergence operators have a T-duality defined in the following:
\begin{defn}(\cite{genRicFlow})
    Let $(\G, \div)$ be a divergence operator on $M$. Then $(\tilde {\G},\tilde \div)$ is the T-dual pair where 
    $$\tilde \G=\phi\G\phi^{-1},\ \tilde \div =\div \phi^{-1}.$$
\end{defn}
The generalized Ricci tensor depends only on the generalized metric and the divergence operator \cite{genRicFlow}, which is clear by the following proposition we will use to express the generalized Ricci tensors $\mc Rc^\pm$ going forward:

\begin{prop}[\cite{genRicFlow}]
\label{GenRicEqn}Let $(\G,\div)$ be a pair of generalized metric and divergence. Let $\div=\div^{\G}-\l e,\cdot\r$ and $\lambda_{\pm}=g(\pi e_{\pm},\cdot)\in T^*$. Then
    \begin{align}
        \mc Rc^\pm(\G,\div)(X^{\mp},Y^{\pm})&=\Ric-\tfrac{1}{4}H^2\mp \tfrac{1}{2}d^*H\pm\nabla^{B,\pm}\lambda_{\pm},
    \end{align}
    where $\nabla^{B,\pm}=\nabla\pm\tfrac{1}{2}g^{-1}H$ is the Bismut connection with torsion $\pm H$.
\end{prop}
We now recall two well known T-duality results regarding the divergence and the generalized Ricci tensors, both essential to understanding the T-duality of generalized Ricci flows.
\begin{prop}[Dilaton Shift, \cite{MGarciaFernandez}] 
\label{dilatonShift}
Let $(E,M,T^k)$ and $(\tilde E,\tilde M,\tilde T^k)$ be equivariant exact Courant algebroids which are T-dual over the same base $B=M/T^k=\tilde M/\tilde T^k$. Consider the T-dual pairs $(\G,\div)$ and $(\tilde \G,\tilde \div)$. Let $e$ be the modification of $\div$ and $\tilde e$ the modification of the T-dual divergence $\tilde \div$, namely
$$\div = \div^{\G}-\l e,\cdot\r\text{ 
and } \tilde \div = \div^{\tilde \G}-\l \tilde e,\cdot\r.$$
Then we have
$$\tilde e=\phi(e)+2d\log(\tfrac{m^{\tmu}}{m^\mu}).$$
Equivalently, for $e$ an invariant one-form and $g_0$
the length of the fiber, we have, 
\begin{equation}\label{dilatonShiftEq}
\tilde e=\phi(e)-2d\log(g_0).
\end{equation}
\end{prop}

\begin{prop}[\cite{MGarciaFernandez}] 
\label{TdualityOfGenRic}Consider the equivariant exact Courant algebroids $(E,M),\ (\tilde E, \tilde M)$ which are T-dual $T^k$ bundles over the same base $B$. Let $(\G,\div)$ be an invariant pair of generalized metric and divergence on $M$, with T-dual data $(\tilde \G,\tilde \div)$ on $\tilde M$, where $\tilde\G=\phi\G\phi^{-1}$ and $\tilde \div$ is described by the dilaton shift above. Then for $T^k$-invariant  sections $X,Y\in T\tilde M$,
\begin{equation}
    {\mc Rc}^\pm(\tilde \G,\tilde \div)(X^\mp,Y^\pm)=\mc Rc^\pm(\G,\div)(\phi^{-1}(X^\mp),\phi^{-1}(Y^\pm)).
\end{equation}
\end{prop}
For the rest of this article we will denote $\mc Rc^\pm(\G,\div)$ by $\mc Rc^\pm(e)$, where $e$ is the modification of the divergence, when the choice of generalized metric is clear.
\section{Buscher rules for Hermitian geometry}\label{SecCxBuscher}
In this section we compute and record the T-dual of classical objects in Hermitian geometry, obtaining their `Buscher rules', which will be useful for the rest of the paper. The following direct consequence of the Buscher rules (Theorem \ref{BuscherRules}) will be useful, which we state for convenience. 
\begin{lem}\label{phiOnEigenspaces}
    For $X\in \l e_\mu\r^\perp$ a horizontal vector field on $M$, we have
\begin{align}
    &\phi(X^{\pm})=[X+(b_1(X)\pm g_1(X)){e_{\tmu}}]^\pm,\ 
    &&\phi({e_\mu}^\pm)=[\pm g_0{e_{\tmu}}]^\pm.
\end{align}
Conversely, (with $X\in \l e_{\tmu}\r^\perp$ on $\tilde M$)
\begin{align}\label{phiInverseOnEigenspaces}
    &\phi^{-1}(X^\pm)=[X-\tfrac{g_1(X)\pm b_1(X)}{g_0}{e_\mu}]^\pm,\ 
    &&\phi^{-1}({e_{\tmu}}^\pm)= [\pm \tfrac{1}{g_0}{e_\mu}]^\pm.   
\end{align}
\end{lem}
Notation for the rest of this section is as follows.  We let $e_\mu$ be the fundamental vector field tangent to the circle fiber $S^1$ with corresponding connection $\mu$. We let $e_{\nu}=Je_\mu$, with  $\nu=-\mu(J)=-J^*\mu$.  Similarly for their T-dual counterparts, $e_{\tmu},\tmu,e_{\tnu}=\pm\tfrac{1}{g_0}e_{\nu}$, and $\tnu=-\tmu(\tilde J)=\pm g_0\nu$. {In light of Lemma \ref{JeffsLemma} we will only deal with the metric connections, and suppress the involvement of the $b$-field in the definition of $H_b$, by having $H$ absorb the $db$ and resetting $b$ to zero.}
\subsection{Classical complex geometric objects}
We first consider the tensor components of $J$ and $\tilde J$.

Consider an orthogonal Hermitian basis $\{\{e_j\}_{j=1}^{2n-2}, e_{\nu},\ e_{\mu}\}$, where $Je_1=e_2,\ Je_3=e_4,$ etc.  Let $E_j$ be the metric dual to $e_j$. 
Let $\mc V:=\l e_{\nu}, e_{\mu}\r$  and $\mc H:=\text{span}\{e_i\}_{i=1}^{2n-2}=\mc V^{\perp}$. We have by definition of $J$ and invariance of $\mc V$ and $\mc H$ under $J$ that
\begin{align}\label{SKTstructJ}
\begin{split}
    J&=J^i_je_i\otimes E^j+
    J^{\mu}_{\nu}e_{\mu}\otimes \nu+J^{\nu}_{\mu}e_{\nu} \otimes \mu =J^i_je_i\otimes E^j
    -e_{\mu}\otimes \nu+e_{\nu}\otimes \mu,\\
    \tilde J&=\tilde J^i_je_i\otimes E^j
    + \tilde J^{\tilde \mu}_{\nu} e_{\tmu}\otimes  \nu   +\tilde J^{\nu}_{\tmu}e_{\nu}\otimes {\tilde \mu}.
    \end{split}
\end{align}
More explicitly, we have under the choice of basis that 
$$J^{\mu}_{\nu}=-1,\ J^{\nu}_{\mu}=1,\ J^{\mu}_j=J^i_{\mu}=J^\mu_\mu=J^i_{\nu}=J^{\nu}_j=0.$$
\begin{lem}[Buscher Rules for SKT structures]\label{BuscherRulesJ} Let $(M^{2n},g,J,H)$ and $(\tilde  M, \tilde g, \tilde J,\tilde H)$ be T-dual SKT structures of $\pm$-chirality. For the orthogonal basis specified above, 
we have:
\begin{align*}
    &\tilde J^{\nu}_{\tmu}=\pm\tfrac{1}{g_0}J^{\nu}_\mu=\pm\tfrac{1}{g_0},
    &&\tilde J^i_j= J^i_j,
    &&&\tilde J^{\tmu}_{\nu}=\pm g_0J^\mu_{\nu}=\mp g_0,
\end{align*}
where all other components not listed vanish.
\end{lem}
\begin{proof}
From Lemma \ref{phiOnEigenspaces}, we see that
$\psi_{\pm}X=X,\ \psi_{\pm}e_{\mu}=\pm g_0e_{\tmu},\ \psi_{\pm}^{-1}X=X,$ and $ \psi_{\pm}^{-1}e_{\tmu}=\pm\tfrac{1}{g_0}e_{\mu}.$  
Using this and the definition $\tilde J=\psi_{\pm} J \psi^{-1}_{\pm}$ gives the desired identities.
\end{proof}
\begin{lem}{\label{usefulForH}}
 If
 $J$ is integrable on an $S^1$ bundle $(M,g,\mu)$, we have the following local facts:
    \begin{enumerate}
        \item \label{usefulForHItem2}$d\nu(e_\nu,Je_l)=F_{\nu l}$ 
        \item  {$F(e_i,e_j)-F(Je_i,Je_j)=-(\nu[e_i,Je_j]+\nu[Je_i,e_j]).$}
    \end{enumerate}
\end{lem}

\begin{proof}
We first have that
\begin{align*}
    0&=\l N_J(e_\nu,e_j),e_\mu\r
    =\l-[e_\nu,e_j]-J[e_\nu,Je_j],e_\mu\r=g_0(F_{\nu j}-J^*d\nu_{\mu j}),
\end{align*}
and 
\begin{align*}
    0=\l N_J(e_i,e_j),e_\mu\r&=\l[Je_i,Je_j]-[e_i,e_j]-J[e_i,Je_j]-J[Je_i,e_j],e_\mu \r\\
    &=g_0(F_{ij}-J^*F_{ij})+\l [e_i,Je_j]+[Je_i,e_j],e_\nu \r\\
    &=g_0(F_{ij}-J^*F_{ij})-g_0( d\nu(e_i,Je_j)+d\nu(Je_i,e_j)).
\end{align*}

\end{proof}
Since $\mu=\mu_g$ and $\tmu=\tmu_{\tilde g}$, the $S^1$-invariant metric $g$ with fundamental vector field $e_{\mu}$ is uniquely expressed in the form
$$g=g_0\mu\odot\mu+\hat{g}.$$
This expression is uniquely determined by $g_0=g(e_{\mu},e_{\mu})$, $\mu=\tfrac{g(e_{\mu},\cdot)}{g(e_{\mu},e_{\mu})}$, and a base metric $\hat g=g(\pi^\mu,\pi^\mu)$, where $\pi^\mu(X)=X-\mu(X)e_{\mu}.$
Similarly, for the T-dual $\tilde g$, we have
$$\tilde g=\tfrac{1}{g_0}\tmu\odot\tmu+\hat g$$
using the Buscher rules. In the same vein we can write similar expressions for $\omega$ and $\tilde\omega$:
\begin{lem}\label{omegaFormula}
    An $S^1$ invariant \Ka form $\omega$ on a complex principal $S^1$ bundle with fundamental vector field $e_{\mu}$ is uniquely determined by a compatible pair of a complex structure $J$ and $S^1$ invariant metric
    $g=g_0\mu\odot\mu+\hat g,$ where $g_0,\ \mu,$ and $\hat g$ are defined as above. 
    Namely, we can uniquely express $\omega$ as 
    \begin{align*}
        \omega=g_0\mu\wedge \nu+ \omega^T,\ \omega^T=\omega(\pi^T,\pi^T).
    \end{align*}
    Here, $\pi^T$ is the transverse projection determined by $\mu$ and $\nu$, i.e., 
    $$\pi^T(V)=V-\mu(V)e_{\mu}-\nu(V)e_{\nu}.$$
\end{lem}
\begin{cor}
    Taking the T-dual of the above data, we have 
    $$\tilde\omega=\tfrac{1}{g_0}\tmu\wedge\tnu+\omega^T.$$
\end{cor}

\subsection{The $H$-field of a pluriclosed structure}
We have generically from T-duality that
$$H=-\tilde F\wedge\mu+\hat H,$$
where $\hat H$ is the basic component, and $\tilde F=d\tmu$ is the bundle curvature of $\tilde M$.

For the computations of the following two lemmas, we will expand out brackets in the following way: for $X,Y\in TM/S^1$,
    $$[X,Y]=[X,Y]^T+[X,Y]^{\nu}-F(X,Y)e_{\mu}.$$
    Here $[X,Y]^T$ denotes the component in the transverse subspace $\l e_{\mu}, e_{\nu}\r^\perp$, $[X,Y]^{\nu}$ is the projection onto $\l e_{\nu} \r$, and  $-F(X,Y)e_{\mu}$ is the projection onto the vertical subspace $\l e_{\mu}\r$. We may extend the action $J^*$ (on one forms defined by $J^*\eta=\eta(J)$) to $p,q$-forms by 
    $$J^*\alpha^{p,q}=(\i)^{p-q} \alpha^{p,q}.$$
    Since $d\omega=d\omega^{1,2}+d\omega^{2,1}$, we have $J^*d\omega
    =-\i d\omega^{1,2}+\i d\omega^{2,1}=-\i(\bar\del-\del)\omega=-d^c\omega$.
\begin{lem}\label{HPCComputations} Let $(M^n,g,J,H)$ be an SKT structure, where $H=\mp d^c\omega$.
Let $X,Y, Z\in\l e_{\mu}, e_{\nu} \r^\perp$. Then we have
    \begin{align}\label{HPCComputationsEq}
        &H(X,Y,Z)=\mp d^c\omega^T(X,Y,Z),\ 
        &&H(e_{\mu},X,Y)=-\tilde F(X,Y)=\pm (L_{e_{\nu}}\omega^T)(X,Y)\pm g_0F(JX,JY),\\
        &H(X,Y,e_{\nu})=\mp g_0\nu([JX,JY]),\ 
        &&H(e_{\mu}, X, e_{\nu})=-\tilde F(X,e_{\nu})=\mp JX(g_0)\mp g_0F(X,e_{\nu}).\nonumber
    \end{align}
\end{lem}
\begin{proof} As $\omega$ is $J$-invariant, we have for any $U,V,W\in TM$ that
$d^c\omega(U,V,W)=
-d\omega(JU,JV,JW).$
So 
$H(X,Y,Z)
=\pm d\omega(JX,JY,JZ)$, where
    \begin{align}
    \begin{split}
        d\omega(JX,JY,JZ)
        &=JX(\omega^T(Y,Z))-JY(\omega^T(X,Z))+JZ(\omega^T(X,Y))\\
        &\ \ \ -\omega([JX,JY]^T,JZ)+\omega([JX,JZ]^T,JY)-\omega([JY,JZ]^T,JX)\\
        &=-d^c\omega^T(X,Y,Z).
    \end{split}
    \end{align}
Next we have 
$H(e_\mu, X,Y)
=\pm d\omega(e_\nu, JX, JY)$, where
\begin{align}
    \begin{split}
        d\omega(e_{\nu},JX,JY)
        &=e_{\nu}(\omega^T(X,Y)) -\omega([e_{\nu},JX]^T,JY)+\omega([e_{\nu},JY]^T,JX) +\omega(F(JX,JY)e_{\mu},e_{\nu})\\
        &=e_{\nu}(\omega^T(X,Y))-\omega^T([e_{\nu},JX],JY)+\omega^T([e_{\nu},JY],JX)+\omega(F(JX,JY)e_{\mu},e_{\nu})\\
        &=e_\nu(\omega^T(X,Y))-\omega^T(J[e_\nu,X],JY)-\omega^T(JX,J[e_\nu,Y])+g_0F(JX,JY)\\
        &=(L_{e_{\nu}}\omega^T)(X,Y)+g_0F(JX,JY)
    \end{split}
\end{align}
where the second to last line follows from the vanishing of 
$N_J(e_\mu, X)=[e_\nu,JX]-J[e_\nu,X]$.
Next we have $H(X,Y,e_\nu)
=\mp d\omega(JX, JY,e_{\mu})$, where
    \begin{equation}
        d\omega(JX, JY, e_{\mu})=-\omega([JX,JY]^\nu,e_\mu)=-\nu([JX,JY])\omega(e_\nu,e_\mu)=g_0\nu([JX,JY]).
    \end{equation}
    Finally, $H(e_\mu, X,e_\nu)
    =\mp d^c\omega(e_\mu,X,e_\nu)
    =\mp d\omega(e_\nu, JX,e_\mu)$, where
    \begin{align*}
        d\omega(e_{\nu},JX,e_{\mu})
        =JX(g_0)-\omega([e_{\nu},JX]^{\nu},e_{\mu})
        =JX(g_0)+\nu[e_\nu,JX]g_0
        =JX(g_0)+g_0F(X,e_{\nu}).
    \end{align*}
    To get from the second to the third equality we use item $\ref{usefulForHItem2}$ from Lemma \ref{usefulForH}.
\end{proof}
We now collect the components of $\tilde H=\mp d^c\tilde\omega:$
\begin{lem}\label{HPCDualComputations} Let $(\tilde M^n,\tilde g,\tilde J,\tilde H)$ be T-dual to the pluriclosed structure $(M^n,g,J,H)$. Let  $X,Y, Z\in \mc H$. We have
    \begin{align*}
        &\tilde H(X,Y,Z)=\mp d^c\omega^T(X,Y,Z),\ 
        &&\tilde H(e_{\tmu}, X,Y)=\tfrac{1}{g_0}(L_{e_\nu}\omega^T)(X,Y)\pm\tfrac{1}{g_0}\tilde F( JX, JY),\\
        &\tilde H(X,Y,e_{\nu})=\mp g_0\nu[JX,JY],\ 
        &&\tilde H(e_{\tmu},X,e_{\nu})=\mp\tfrac{1}{g_0}\tilde F(X,e_{\nu})+JX(\log g_0).
    \end{align*}
\end{lem}
\begin{proof}
The first and third identities are immediate by T-duality and Lemma \ref{HPCComputations}, as $H$ and $\tilde H$ agree on the horizontal subspace. For the second, since $\tilde H(e_{\tmu}, X,Y)=-F(X,Y)$, we use Lemma \ref{HPCComputations} to directly obtain
\begin{align}
    -F(X,Y)
    =\tfrac{1}{g_0}(L_{e_\nu}\omega^T)(X,Y)\pm\tfrac{1}{g_0}\tilde F( JX, JY).
\end{align}

The final identity is also a result of the previous Lemma:
\begin{equation}
    \tilde H(e_{\tmu},X,e_{\nu})=-F(X,e_{\nu})=\mp \tfrac{1}{g_0}\tilde F(X,e_{\nu})+\tfrac{1}{g_0}JX(g_0).
\end{equation}

\end{proof}
\subsection{The $H$-field of an almost complex structure with 3-form Nijenhuis tensor}
{We start with basic identities using that the Nijenhuis tensor is a three-form, focusing again on positive chirality structures.
\begin{lem}\label{Nij3fIdentities}
    We have the following components of the Nijenhuis three-form: 
    \begin{align}\label{NijTensor3f}
        N(X,Y,e_\nu)=g_0(-\beta(JX,Y)+\alpha(X,Y)),\quad N(X,Y,e_\mu)=g_0(-\alpha(JX,Y)-\beta(X,Y)),\quad N(e_\nu,X,e_\mu)=0.
    \end{align}
    In addition, $d\nu(e_\nu,JX)=F(e_\nu,X)$.
\end{lem}
\begin{proof}
 We first compute directly that
    \begin{align}
    \begin{split}
        N(X,Y,e_\nu)&=g_0(-J^*d\nu(X,Y)+d\nu(X,Y)+F(X,JY)+F(JX,Y))\\
        &=g_0(-\beta(JX,Y)+\alpha(X,Y)),\\
    N(X,Y,e_\mu)&=g_0(-J^*F(X,Y)+F(X,Y)-d\nu(X,JY)-d\nu(JX,Y))\\
    &=g_0(-\alpha(JX,Y)-\beta(X,Y)),\\
        N(e_\nu,X,e_\mu)&=-g_0d\nu(e_\nu,JX)+g_0F(e_\nu,X).
    \end{split}
    \end{align}
    Note lastly that
    \begin{align*}
        N(e_\nu,X,e_\mu)=-N(e_\nu,e_\mu,X)=0,
    \end{align*}
    So that $d\nu(e_\nu,JX)=F(e_\nu,X)$.
\end{proof}

\begin{lem}\label{HACSComputations} Let $(M^n,g,J,H)$ be an almost complex structure with $S^1$ symmetry generated by $e_\mu$. Suppose also that the three-form flux is $H=- d^c\omega+N$, which preserves $g,J$.
Let $X,Y, Z\in\l e_{\mu}, e_{\nu} \r^\perp$. Then
    \begin{align*}
        &H(X,Y,Z)=- d^c\omega^T(X,Y,Z)+N^T(X,Y,Z),\ 
        &&H(e_{\mu},X,Y)
        =-\tilde F(X,Y)=J^*(L_{e_{\nu}}\omega^T)(X,Y)+g_0F(X,Y)-g_0\beta(X,Y),\\
        &H(X,Y,e_{\nu})
        =g_0d\nu(X,Y)+g_0\alpha(X,Y),\ 
        &&H(e_{\mu}, X, e_{\nu})=-\tilde F(X,e_\nu)
        =-JX(g_0)+g_0F(e_\nu,X),
    \end{align*}
    where  $\beta(X,Y):=d\nu(X,JY)+d\nu(JX,Y),\ \alpha(X,Y)=F(X,JY)+F(JX,Y).$
\end{lem}
\begin{proof}
    This follows from Lemma \ref{HPCComputations} (without assuming integrability) and the generic component wise expressions for the Nijenhuis tensor in Lemma \ref{Nij3fIdentities}.
\end{proof}
We now compute the data on the T-dual, for which we use that the Nijenhuis tensor on $\tilde M$ is also a three-form (Lemma \ref{Nij3FonDual})

\begin{lem}\label{dualNijComponet}
    We have the following components for the T-dual Nijenhuis form.
    \begin{align*}
        &\tilde N(X,Y,Z)=N(X,Y,Z),\ 
      &&\tilde N(X,Y,e_{\tmu})=-\tfrac{1}{g_0} J^*\tilde F(X,Y)+\tfrac{1}{g_0}\tilde F(X,Y)-\beta(X,Y),\\
      &\tilde N(X,Y,e_{\nu})=-g_0\beta(JX,Y)+\tilde F(X,JY)+\tilde F(JX,Y),\ 
      &&\tilde N(e_{\tmu},X,e_\nu)=0.
    \end{align*}
\end{lem}
\begin{proof}
    We first have that
\begin{align}\label{TDualNijTransv}
\begin{split}
    \tilde N(X,Y,Z)&=\l[\tilde JX,\tilde JY]-[X,Y]-\tilde J[X,\tilde JY]-\tilde J[\tilde J X,Y],Z\r\\
    &=\l[ JX, JY]-[X,Y]-\tilde J[X, J Y]-\tilde J[ J X,Y],Z\r=N(X,Y,Z).
\end{split}
\end{align}
Next we have
\begin{align}\label{TDualNijHorizMu}
\begin{split}
    \tilde N(X,Y,e_{\tmu})
    &=-\tfrac{1}{g_0} J^*\tilde F(X,Y)+\tfrac{1}{g_0}\tilde F(X,Y)-d\nu(X, JY)-d\nu(JX,Y)\\
    &=-\tfrac{1}{g_0} J^*\tilde F(X,Y)+\tfrac{1}{g_0}\tilde F(X,Y)-\beta(X,Y)
\end{split}
\end{align}
and
\begin{align}\label{TDualNijTransvNu}
\begin{split}
    \tilde N(X,Y,e_\nu)
    &=-g_0 J^*d\nu(X,Y)+g_0d\nu(X,Y)+\tilde F(X,JY)+\tilde F(JX,Y)\\
    &=-g_0\beta(JX,Y)+\tilde F(X,JY)+\tilde F(JX,Y).
    \end{split}
\end{align}
Finally we have
\begin{align*}
    \tilde N(e_\nu,X,e_{\tmu})
    &=\tfrac{1}{g_0}JX(g_0)+\tfrac{1}{g_0}\tilde F(e_{\nu},X)-d\nu(e_{\nu}, JX)=0.
\end{align*}
This follows from Lemma \ref{HACSComputations} which shows that $-F(e_\nu,X)=\tfrac{1}{g_0}\tilde F(X,e_\nu)-\tfrac{1}{g_0}JX(g_0)$, and from Lemma \ref{Nij3fIdentities} which shows that $d\nu(e_\nu,JX)=F(e_\nu,X)$
\end{proof}
Using the method in the proof of Lemma \ref{Nij3FonDual} to express the Nijenhuis tensor on $\tilde M$ using the Nijenhuis tensor on $M$ and the Courant isomorphism, we obtain the following useful identity for T-dual almost complex manifolds with Nijenhuis three-form.
\begin{cor}\label{HDualACSComputations}
Let $(M^n,g,J,H)$ be an almost complex structure with $S^1$ symmetry generated by $e_\mu$ and three-form flux $H=- d^c\omega+N$ which preserves $g$ and $J$.
Let $X,Y, Z\in\l e_{\mu}, e_{\nu} \r^\perp$. We have the following components of the T-dual flux $\tilde H$:
     \begin{align*}
       &\tilde H(X,Y,Z)=- d^c\omega^T(X,Y,Z)+N^T(X,Y,Z),\ 
       &&\tilde H(e_{\tmu},X,Y)
        =- F(X,Y)=\tfrac{1}{g_0}(J^*(L_{e_{\nu}}\omega^T)(X,Y)+\tilde F(X,Y)-g_0\beta(X,Y)),\\
       &\tilde H(X,Y,e_{\nu})
        =g_0d\nu(X,Y)+g_0\alpha(X,Y),\ 
        &&\tilde H(e_{\tmu}, X, e_{\nu})=- F(X,e_\nu)
        =\tfrac{1}{g_0}(JX(g_0)+\tilde F(e_\nu,X)).\nonumber
    \end{align*}
\end{cor}

\begin{cor}\label{IdentityCurvsNij3f}
    Let $(M^n,g,J)$ be an almost complex manifold with $S^1$ symmetry generated by $e_\mu$, for which the Nijenhuis tensor is a three-form. Let $(\tilde M^n,\tilde g,\tilde J)$ be the T-dual almost complex manifold. Let $\mc H=\l e_\mu,e_\nu\r^\perp$. We have the following equality between bundle curvatures on $M$ and $\tilde M$:
    {\begin{align}\label{curvSumAnomaly}
    \begin{split}
    {\tilde F}^{2,0+0,2}|_{\mc H}&=g_0{F}^{2,0+0,2}|_{\mc H}\\
     \end{split}
\end{align}}
Equivalently, we have the following vanishing theorem for tensors of $M$:
\begin{align}
    0
    &=[-L_{e_\nu}\omega^T+2g_0 F-2g_0d\nu(J\cdot,\cdot)]^{2,0+0,2}\big|_{\mc H}
\end{align}
\end{cor}
\begin{proof}
 Using the T-duality identites arising from the computations for $H$ \eqref{HACSComputations}, we have that
\begin{align}\label{~FInTermsOfF}
\begin{split}
    \tilde F(X,JY)
    &=-J^*(L_{e_{\nu}}\omega^T)(X,JY)-g_0F(X,JY)+g_0d\nu(JX,JY)-g_0d\nu(X,Y)\\
    \tilde F(JX,Y)&=-J^*(L_{e_{\nu}}\omega^T)(JX,Y)-g_0F(JX,Y)+g_0d\nu(JX,JY)-g_0d\nu(X,Y). 
\end{split}
    \end{align}
    On the otherhand, since $\tilde H=-d^c\tilde\omega+\tilde N$, comparing Corollary \ref{HDualACSComputations} and Lemma \ref{dualNijComponet} yields
    \begin{align*}
        \tilde H(X,Y,e_\nu)&=g_0d\nu(X,Y)+g_0F(JX,Y)+g_0F(X,JY)\\
        &=g_0d\nu(JX,JY)+(-g_0d\nu(JX,JY)+g_0d\nu(X,Y)+\tilde F(X,JY)+\tilde F(JX,Y)),
    \end{align*}
   which implies  \eqref{curvSumAnomaly}. 
   Applying \eqref{~FInTermsOfF} to \eqref{curvSumAnomaly} we then have
\begin{align*}
    0=-L_{e_\nu}\omega^T(JX,Y)-L_{e_\nu}\omega^T(X,JY)+2g_0 F(X,JY)+2g_0F(JX,Y)-2g_0d\nu(JX,JY)+2g_0d\nu(X,Y).
\end{align*}
\end{proof}
\begin{rmk}
    The above also shows the well known fact that in the case of an almost complex structure with $H=g_0CS(\mu)+\hat H$ (for example, see subsections \ref{BHESubSect} and \ref{STSU3}), then $F$ and $\tilde F$ are strictly of type $1,1$.
\end{rmk}
}
\subsection{The Lee form $\theta$ of a pluriclosed structure}
For a pluriclosed structure $(M^{2n},g,J,H)$, we compute the T-dual of the Lee form $\theta=(-d^*\omega)(J),$
where $\omega=g(J\cdot,\cdot)$, and $d^*=-*d*$.
\begin{lem}[\cite{genRicFlow}  Lemma 8.6]\label{LeeFormSum}Let $(M^{2n},g,J,\pm H)$ be Hermitian where $J$ is a complex structure of $\pm$ chirality, i.e., the Bismut connection is defined by 
$$\l\nabla^B_XY,Z\r=\l\nabla_XY,Z\r\pm \tfrac{1}{2}H(X,Y,Z),$$ for which $J$ is parallel: $\nabla^B J=0$. Let $\{e_j\}$ be a Hermitian orthonormal basis. Then we have
$$\theta(X)=\mp\tfrac{1}{2}H(JX,e_i,Je_i).$$
\end{lem}
It follows by direct computation using \eqref{HPCComputationsEq} that the components of the Lee form $\theta$ are the following:
\begin{cor}\label{LeeFormComponents}
    Let $(M^n,g,J)$ be a pluriclosed structure. Then
\begin{align*}
        &\theta_j=\tfrac{1}{2}\tr_{\omega^T}d^c\omega^T(Je_j)+e_j(\log g_0)- F(Je_j,e_{\nu}),\  
        &&\theta_{\mu}=-\tfrac{g_0}{2}\tr_{\omega^T}d\nu,\  
        &&&\theta_{\nu}=\tfrac{1}{2}\tr_{\omega^T} (L_{e_\nu}\omega^T)+\tfrac{g_0}{2}\tr_{\omega^T}F. 
\end{align*}
\end{cor}
Similarly, for the T-dual Lee form $\ttheta$ we have: 
\begin{cor}\label{DualLeeFormComponents}
Let $(\tilde M^n,\tilde g,\tilde J,\tilde H)$ be T-dual to the pluriclosed structure $(M^n,g,J,H)$. Let  ${e_j}$ be an orthonormal basis for $\mc H$. For the Lee form of the T-dual we have
\begin{align*}
    &\ttheta_j=\tfrac{1}{2}\tr_{\omega^T}d^c\omega^T(Je_j)- F(Je_j,e_{\nu}),\ 
    &&\ttheta_{\tmu}=\mp\tfrac{1}{2}\tr_{\omega^T}d\nu,\ 
    &&&\ttheta_\nu =-\tfrac{g_0}{2}
    \tr_{\omega^T}F.
\end{align*}
\end{cor}
\begin{proof}
We use the orthonormal frame $\{\{e_j\},\sqrt{g_0}e_{\tmu},\sqrt{g_0} e_{\tnu}\}$. Using the properties of $\tilde J$,
\begin{align*}
    {2\ttheta_j}&
    =\mp \tilde H( Je_j,e_i, Je_i)\mp 2g_0\tilde H (Je_j, e_{\tmu}, \pm\tfrac{1}{g_0} e_{\nu})
    =\mp H( Je_j,e_i, Je_i)- 2\tilde H (Je_j, e_{\tmu}, e_{\nu}).
\end{align*}
Plugging in for $H$ and $\tilde H$ we have
\begin{align*}
     {2\ttheta_j}&= d^c\omega^T(Je_j,e_i, Je_i)- 2F(Je_j, e_{\nu})=\tr_{\omega^T}d^c\omega^T(Je_j)- 2F(Je_j, e_{\nu}).
\end{align*}
Similarly,
\begin{align*}
    2\ttheta_{\tmu}
    &=-\tilde H(\tfrac{1}{g_0}e_\nu,e_i,\tilde Je_i)
    =-\tfrac{1}{g_0}(\mp g_0\nu[e_i,Je_i])
    =\mp\tr_{\omega^T}d\nu.
\end{align*}
Finally, 
\begin{align*}
    2\ttheta_{\nu}&
    = g_0\tilde H(e_{\tmu},e_i,Je_i)
    =-g_0\tr_{\omega^T}F.
\end{align*}
\end{proof}
We then have the following relations between $\theta$ and $\ttheta:$
\begin{align}\label{LeeFormComparisons}
    &\ttheta_j=\theta_j-e_j(\log g_0),\ 
    &&\ttheta_{\tmu}=\pm\tfrac{1}{g_0}\theta_\mu,\ 
    &&&\ttheta_{\nu}=-\theta_{\nu}+\tfrac{1}{2}\tr_{\omega^T}(L_{e_\nu}\omega^T).
\end{align}
\subsection{Other identities and properties}
We now prove several technical lemmas regarding Bismut-parallel sections under T-duality, which will be useful in later sections. The setup in this subsection is as follows: Let $(M^n,g,H)$ and $(\tilde M^n,\tilde g,\tilde H)$ be T-dual $S^1$ bundles. Let $e_\mu$ be the generator of the $S^1$ symmetry on $M$, and $e_{\tmu}$ be the corresponding generator of the T-dual symmetry on $\tilde M$.
\begin{lem}\label{fundVectsBParallel}
 The generator $e_\mu$  is Bismut-parallel if and only if  $e_{\tmu}$ is Bismut-parallel. In addition, if $e_\mu$ is Bismut-parallel, $g_0$ is constant and {$\tilde F=\mp g_0 F$}.
\end{lem}
\begin{proof}
    Let $X,Z$ be invariant vector fields, and suppose that $e_\mu$ is Bismut-parallel. Using the Koszul formula we have
    \begin{align*}
        2g(\nabla_X e_\mu,Z)
        &=X(g(e_\mu,Z))-Z(g(X,e_\mu))-g(e_\mu,[X,Z])\\
        &=X(g_0)\mu(Z)-Z(g_0)\mu(X)+g_0F(X,Z).
    \end{align*}
    as $e_\mu$ commutes with every invariant vector field.
    As $e_\mu$ is Bismut-parallel, we have
    \begin{align*}
        0&=2g(\nabla_X e_\mu,Z)\pm H(X,e_\mu,Z)=X(g_0)\mu(Z)-Z(g_0)\mu(X)+g_0F(X,Z)\pm \tilde F(X,Z).
    \end{align*}
    If $X$ and $Z$ are both invariant vertical fields, the expression vanishes regardless of whether $e_\mu$ is parallel. If $X$ is invariant horizontal and $Z=e_\mu$, we get
    \begin{align}
    \label{VertFactParallel}
        0=X(g_0).
    \end{align}
    Since $X$ is an arbitrary horizontal vector field and $e_\mu(g_0)=0$ by invariance, we conclude that $g_0$ must be constant.
    For $X$ and $Z$ both horizontal, we  have
    \begin{align}
    \label{HorizFactParallel00}
    0=g_0F(X,Z)\pm \tilde F(X,Z)
    \end{align}
    (this is also trivially true when $X$ and $Z$ are not both horizontal).
    So using \eqref{VertFactParallel} and \eqref{HorizFactParallel00} it follows that
    \begin{align*}
        2\tilde g(\tilde \nabla^B_X e_{\tmu},Z)&=2\tilde g(\tilde \nabla_X e_\mu,Z)\pm \tilde H(X,e_\mu,Z)\\
        &=X(\tfrac{1}{g_0})\tmu(Z)-Z(\tfrac{1}{g_0})\tmu(X)+\tfrac{1}{g_0}\tilde F(X,Z)\pm F(X,Z)\\
        &=\tfrac{1}{g_0}\tilde F(X,Z)\pm F(X,Z)\\
        &=0
    \end{align*}
    for any choice of $X,Z$. In particular, $e_{\tmu}$ is also Bismut-parallel. The other direction follows similarly. 
\end{proof}
We remark that if $e_\mu$ and $e_{\tmu}$ are Bismut-parallel, so are $\mu$ and $\tmu$, as $g_0$ is constant.
\begin{lem}\label{TdualOfBParallelIsBParallel} Let $\nabla^B=\nabla+\tfrac{1}{2}g^{-1}H$ be the Bismut connection with torsion $H\in \wedge^3$. If $\alpha\in T\oplus T^*$ is an invariant Bismut-parallel section on $M$, such that $\alpha=X+\xi$ for $X$ horizontal and $\xi$ basic, then so is $\phi(\alpha)$ an invariant Bismut-parallel section on $\tilde T\oplus \tilde T^*$.
\end{lem}
\begin{proof}
    First notice that for any  Bismut-parallel vector field $\alpha\in \tilde T$, so then is $\alpha^\flat$ Bismut-parallel, by the compatibility of $\tilde \nabla^B$ and $\tilde g$.
     Similarly, if $\alpha\in T^*$ is Bismut-parallel, so is $\alpha^\sharp$.
    Finally for $\alpha\in T^*$ which is basic,  $\phi(\alpha^\sharp)=\phi(\alpha)^\sharp$. 
    So it is enough to check the case for $\alpha\in T$ a horizontal vector field, by the isomorphism 
    induced by $g$.
    
    Suppose $\alpha=X$ is a horizontal vector field which is Bismut-parallel. Let $Y,Z$ be horizontal invariant vector fields. We have
    \begin{align*}
        0&=2\l\nabla_YX,Z\r\pm H(Y,X,Z).
    \end{align*}
    Since $\tilde H(Y,X,Z)=H(Y,X,Z)$, and $g$ and $\tilde g$ agree on the horizontal space, we also have 
    \begin{align*}
        2\tilde g(\tilde \nabla_YX,Z)\pm \tilde H(Y,X,Z)
        &=2\tilde g((\tilde \nabla_YX)^h,Z)\pm H(Y,X,Z)
    \end{align*}
    Since $X,Y$ are horizontal lifts, $(\tilde \nabla_YX)^h=\tilde\nabla^h_YX$ where $\tilde\nabla^h$ refers to the Levi-Civita connection of the base manifold $B$. In addition, $\nabla^h=\tilde\nabla^h$ since $g$ and $\tilde g$ agree on $B.$ Thus we have
    \begin{align}
        2\tilde g(\tilde \nabla_YX,Z)\pm \tilde H(Y,X,Z)
        &=2g((\nabla_YX)^h,Z)\pm H(Y,X,Z)=0.
    \end{align}
Next, using the Koszul formula we have
    \begin{align*}
        0
        &=2\l\nabla_{e_\mu}X,Z\r\mp \tilde F(X,Z)
        =\l e_\mu, [Z,X]\r\mp \tilde F(X,Z)
        =-g_0F(Z,X)\mp \tilde F(X,Z),
    \end{align*}
    so $g_0F(X,\cdot)=\pm \tilde F(X,\cdot)$.
  Since $\phi(X)=X$,
  \begin{align}
      2\l\tilde \nabla_{e_{\tmu}}X,Z\r\pm \tilde H({e_{\tmu}},X,Z)
      &=-\tfrac{1}{g_0}\tilde F(Z,X)\mp F(X,Z)
      =0.
  \end{align}
Next, we have that
    \begin{align*}
        0
        =2\l\nabla_YX,e_{\mu}\r\pm H(Y,X,e_{\mu})
        &=-\l e_\mu,[X,Y]\r\mp \tilde F(Y,X)=g_0F(X,Y)\mp \tilde F(Y,X).
    \end{align*}
    It follows that $g_0F(X,\cdot)=\mp\tilde F(X,\cdot)$, from which it follows that
\begin{align}
    2\l\tilde \nabla_YX,e_{\tmu}\r\pm \tilde H(Y,X,e_{\tmu})&=\tfrac{1}{g_0}\tilde F(X,Y)\mp F(Y,X)=0.
\end{align}
Lastly we have
    \begin{align*}
        0=2\l\nabla_{e_\mu}X,e_{\mu}\r
        =X(g_0).
    \end{align*}
    So the derivative of $g_0$ in the direction of $X$ is zero, from which we conclude
    \begin{align*}
        2\l\tilde \nabla_{e_{\tmu}}X,e_{\tmu}\r&=X(\tfrac{1}{g_0})=0.
    \end{align*}
    So $X=\phi(X)$ is Bismut-parallel.
\end{proof}
\begin{rmk}
    The above argument also shows that for a horizontal Bismut-parallel vector field $V$, $i_V F=i_V\tilde F=0$.
\end{rmk}
\section{Steady Pluriclosed Solitons}\label{SecBHE}
We start with background on steady pluriclosed solitons (see \cite{RigResultsNonKaCYGeoOn3Fs} and \cite{genRicFlow} for more detailed discussions). A \textbf{gradient steady pluriclosed soliton} is a pluriclosed manifold $(M^{2n},g,J)$ with a smooth potential $f$ satisfying the steady soliton equations    
    \begin{equation}\label{steadyPCSOlitonEqn}
        0=\Ric-\tfrac{1}{4}H^2+\nabla^2 f,\ 0=d^*_gH+i_{\nabla f} H.
    \end{equation}
   Equivalently, we may write
    \begin{equation}\label{SteadySolitonEqnRicAndLee}
        \Ric^{B,\pm}+\nabla^{B,\pm}df=0
        \iff \mc R c^{\pm}(2df)=0.
    \end{equation}
    
    Any compact generalized Ricci soliton (GRS), of which compact pluriclosed solitons are a special case, has a unique \textbf{soliton potential} $f$, which makes it a minimizer of the functional
    \begin{align*}
        \mc F(g,H,f)&=\int_M (R-\tfrac{1}{12}|H|^2+|\nabla f|^2)e^{-f}dV_g,
    \end{align*}
   under the condition that $\int_Me^{-f}dV_g=1$ \cite{genRicFlow}.
   We have the following properties for steady pluriclosed solitons:
\begin{lem}[\cite{GHAnsInGKGeo} Proposition 4.1]\label{PCsolitonsVandJV}
    For a steady pluriclosed soliton $(M^{2n},g,H,J,f)$ with $H=-d^c\omega$, consider the vector field
    $$V=\tfrac{1}{2}(\theta^\sharp-\nabla f).$$
    Then $L_{JV}g=0$, $L_VJ=L_{JV}J=0$, and $L_V\omega=\rho_B^{1,1}$.
\end{lem}
Since pluriclosed solitons always have a symmetry, in the case of an $S^1$ symmetry we can immediately say the following of its T-dual:
\begin{cor}\label{TdualofPCSisPCS}
    The T-dual of the steady pluriclosed soliton $(M^{2n},g,J,H,f)$ is the steady pluriclosed soliton $(\tilde M^{2n},\tilde g,\tilde J, \tilde H,\tilde f)$, where
    $\tilde f=f-\log g_0$.
\end{cor}
\begin{proof} This is a direct consequence of previous results. First, by Cavalcanti-Gualtieri \cite{GCGandTDual}, and the equivalence between classical and generalized SKT structures (Propositions \ref{PropSKTtoGenSKT},\ \ref{genSKTtoSKT}) we have that the T-dual of an SKT structure $(g,H,J)$ on $M$ is an SKT structure $(\tilde g,\tilde H, \tilde J)$ SKT on $\tilde M$.

Second, note that as a generalized Ricci soliton, $(M,g,H,f)$ satisfies
$\mc Rc^{\pm}(\G,\div^{f})=\mc Rc^{\pm} (2df)=0$. Using the dilaton shift \eqref{dilatonShiftEq}, we have the modification of the dual divergence to be 
\begin{align*}
    \tilde e&=\phi(2df)-2d\log g_0=2d\tilde f.
\end{align*}
So it follows by the T-duality of generalized Ricci solitons \cite{genRicFlow}, that $\mc Rc^{\pm}(\tilde \G,\div^{\tilde f})=0$.
\end{proof}
\begin{rmk}
    That generalized Ricci flatness is preserved via T-duality has been shown using various methods in previous works (see \cite{TDuality}, \cite{MGarciaFernandez}, \cite{TransCASStructsTdual}), some of which show this result for transitive Courant algebroids. The case of Poisson-Lie T-duality also follows from \cite{SeveraValach}. 
\end{rmk}
\subsection{Compact pluriclosed solitons}
For a compact pluriclosed soliton with a T-duality, it is just $JV$ that is guaranteed to be Killing, so we restrict ourselves to the case of one symmetry, where $JV=e_\mu$, i.e., $V=-e_\nu$.
Recall the steady soliton equations
\begin{equation}
        0=\Ric-\tfrac{1}{4}H^2+\nabla^2 f,\ 0=d^*_gH+i_{\nabla f} H,
    \end{equation}
    or equivalently,
        \begin{equation}
        \Ric^B+\nabla^Bdf=0.
    \end{equation}
    Let
\begin{align}\label{dataForPCS}
    &V=-e_\nu=\tfrac{1}{2}(\theta^\sharp-\nabla f),
    &&\eta =-\nu=\tfrac{1}{2g_0}(\theta-df),
&&&\theta=df-2g_0\nu=(df)^T+((\nabla_\nu f)-2g_0)\nu.
\end{align}
That $JV$ preserves $g,J$ and $H$ follows from \cite{GHAnsInGKGeo}. We also have that $df$ is basic. We can see this by tracing the soliton equation  \eqref{steadyPCSOlitonEqn} and using that $g,H$ is $e_\mu$- invariant. This gives
\begin{equation}\label{fIs_Invariant}
    0=L_{e_\mu}(R-\tfrac{1}{4}|H|^2+\Delta f)=L_{e_\mu}\Delta f=\Delta L_{e_\mu}f.
\end{equation}
That $L_{e_\mu} f$ is a constant follows from the maximum principle. It then must vanish by compactness. 

We have the following identities:
\begin{prop}\label{PCSolitIdentities} Let $\{e_j\}$ be an orthonormal basis for $\mc H=\{e_\mu,e_\nu\}^\perp$. For pluriclosed solitons $(M,g,H,J)$ with symmetry $e_{\mu}=JV$, we have:
\begin{enumerate}
    \item $\nabla_j\tilde f=\tfrac{1}{2}\tr_{\omega^T}d^c\omega^T(Je_j)-F(Je_j,e_\nu),$
    \item $0=\tr_{\omega^T}d\nu,$
    \item $(\nabla_\nu f)-2g_0=\tfrac{1}{2}\tr_{\omega^T}(L_{e_\nu}\omega^T)+\tfrac{g_0}{2}\tr_{\omega^T}F.$
\end{enumerate}    
\end{prop}
\begin{proof}
    This follows from the above definition of $$\theta=df-2g_0\nu=(\nabla_jf)E^j+((\nabla_\nu f)-2g_0)\nu.$$
    We now use Corollary \ref{LeeFormComponents} which we recount here:
    \begin{align*}
    \begin{split}
        \theta_j&=\tfrac{1}{2}\tr_{\omega^T}d^c\omega^T(Je_j)+\nabla_j\log g_0- F(Je_j,e_{\nu})\\
        \theta_{\mu}&=\tfrac{-g_0}{2}\tr_{\omega^T}d\nu\\
        \theta_{\nu}&=\tfrac{1}{2}\tr_{\omega^T} (L_{e_\nu}\omega^T)+\tfrac{g_0}{2}\tr_{\omega^T}F. 
    \end{split}
\end{align*}
By comparing the transverse components, we see that
$$(df-(\nabla_\nu f)\nu)_j=\nabla_jf=\tfrac{1}{2}\tr_{\omega^T}d^c\omega^T(Je_j)+\nabla_j\log g_0-F(Je_j,e_\nu).$$
The lack of a $\mu$ component tells us that $\tr_{\omega^T}d\nu=0$, and by comparing the $\nu$ components, we see that
$$(\nabla_\nu f)-2g_0=\tfrac{1}{2}\tr_{\omega^T} (L_{e_\nu}\omega^T)+\tfrac{g_0}{2}\tr_{\omega^T}F.$$
\end{proof}
\begin{lem}\label{identityICantDualize}
    Consider the pluriclosed soliton $(M^{2n},g,H,f)$ with $JV=e_\mu$ the symmetry by which we perform T-duality. 
Let $(\tilde M^{2n},\tilde g,\tilde H,\tilde f)$ be the T-dual. We have that 
\begin{align}
    1=\pm (\tfrac{1}{2}\nabla_{\tilde\nu}f+\tfrac{1}{4g_0}\tr_{\omega^T}\tilde F).
\end{align}
\end{lem}
\begin{proof}
Since $i_{e_{\tmu}}\tilde H=-F$, we have from Lemma \ref{HPCDualComputations} that
$-F(e_i,Je_i)=\tfrac{1}{g_0}L_{e_\nu}\omega^T(e_i,Je_i)\mp \tfrac{1}{g_0}\tilde F(Je_i,e_i)$, and so
\begin{align*}
-\tr_{\omega^T}F&=\tfrac{1}{g_0}\tr_{\omega^T}L_{e_\nu}\omega^T\pm\tfrac{1}{g_0}\tr_{\omega^T}\tilde F=\tfrac{2}{g_0}\nabla_\nu f-4-\tr_{\omega^T}F\pm \tfrac{1}{g_0}\tr_{\omega^T}\tilde F,
\end{align*}
where the second equality follows from the third item of Lemma \ref{PCSolitIdentities}. It then follows that
\begin{align}\label{DualConstantEqn}
    0=2\nabla_\nu f-4g_0\pm \tr_{\omega^T}\tilde F \iff 1=\tfrac{1}{2g_0}\nabla_\nu f\pm \tfrac{1}{4g_0}\tr_{\omega^T}\tilde F=\pm (\tfrac{1}{2}\nabla_{\tilde\nu}f+\tfrac{1}{4g_0}\tr_{\omega^T}\tilde F).
\end{align}
Since $e_{\tnu}=\pm\tfrac{1}{g_0}e_{\nu}$. 
\end{proof}

\begin{thm}\label{Thm:GenPCSCanonicalSym}
Consider the compact pluriclosed soliton $(M^{2n},g,H,f)$ with $JV=e_\mu$ the symmetry by which we perform T-duality. 
Let $(\tilde M^{2n},\tilde g,\tilde H,\tilde f)$ be the T-dual pluriclosed soliton. We have that 
 \begin{enumerate}
     \item $ \ttheta=(\nabla_j\tilde f)E^j-\tfrac{g_0}{2}(\tr_{\omega^T}F)\nu$
     \item $ \tilde J\tilde V=\pm(\tfrac{1}{2}(\nabla_\nu\tilde f)+\tfrac{g_0}{4}\tr_{\omega^T}(F))e_{\tmu}$. In particular, $ \tfrac{1}{2}(\nabla_\nu\tilde f)+\tfrac{g_0}{4}\tr_{\omega^T}(F)$ is a constant.
 \end{enumerate}
\end{thm}
\begin{proof}

    From Corollary \ref{DualLeeFormComponents} we have the general decomposition of $\ttheta:$
    \begin{align}
\begin{split}
    \ttheta_j&=\tfrac{1}{2}\tr_{\omega^T}d^c\omega^T(Je_j)- F(Je_j,e_{\nu})\\
    \ttheta_{\tmu}&=\mp\tfrac{1}{2}\tr_{\omega^T}d\nu\\
    \ttheta_\nu &=-\tfrac{g_0}{2}
    \tr_{\omega^T}F.
\end{split}
\end{align}
    By the assumption that $V=-e_\nu$, Proposition \ref{PCSolitIdentities} and lines \ref{LeeFormComparisons} immediately assert that
\begin{align}
    \begin{split}
    \ttheta_j&=\nabla_j(f-\log g_0),\\
    \ttheta_{\tmu}&=0,\\
    \ttheta_\nu &=-\tfrac{g_0}{2}(\tr_{\omega^T}F)=\tfrac{1}{2}\tr_{\omega^T}(L_{e_\nu}\omega^T)-e_\nu(f)+2g_0.
\end{split}
\end{align}
So we have
\begin{align*}
    \ttheta&=(\nabla_j\tilde f)E^j-\tfrac{g_0}{2}(\tr_{\omega^T}F)\nu,\     \ttheta^\sharp = (\nabla_j\tilde f)e_j-\tfrac{1}{2}(\tr_{\omega^T}F)e_\nu.
\end{align*}
From this we may compute
\begin{align*}
    \tilde V&=\tfrac{1}{2}(\ttheta^\sharp-\tilde\nabla \tilde f)=\tfrac{1}{2}((\nabla_j\tilde f)e_j-\tfrac{1}{2}(\tr_{\omega^T}F)e_\nu-\tilde\nabla\tilde f)=-(\tfrac{1}{2g_0}(\nabla_\nu\tilde f)+\tfrac{1}{4}\tr_{\omega^T}F)e_\nu,
\end{align*}
from which we conclude 
{
\begin{align*}
    \tilde J\tilde V&=\pm(\tfrac{1}{2}(\nabla_\nu\tilde f)+\tfrac{g_0}{4}\tr_{\omega^T}(F))e_{\tmu}
\end{align*}
Since both $\tilde J\tilde V$ and $e_{\tmu}$ are Killing it follows that there exists some constant $C$ such that
\begin{align}\label{isAConst}
    \tfrac{1}{2}(\nabla_\nu \tilde f)+\tfrac{g_0}{4}\tr_{\omega^T}(F)&=C.
\end{align}}
\end{proof}

\subsection{Pluriclosed solitons from Ricci-Yang-Mills solitons}
Let $(\Sigma^2,g_{\Sigma},\Phi,f_\Sigma)$ be data composed of a Riemann surface $\Sigma$, a Riemannian metric $g$, a two-form $\Phi\in \wedge^2,$ and smooth functions $f_\Sigma,h$ satisfying the \textbf{Ricci-Yang-Mills (RYM) steady soliton equations}:
\begin{align}\label{RYMSEqns}
    \begin{split}
        0&=\Ric^\Sigma-h\Phi^2+\nabla^2 f_\Sigma\\
        0&=d^*(e^{-f_\Sigma}\Phi).
    \end{split}
\end{align}
   \cite{Streets22},\cite{Streets07} Given the RYM soliton $(\Sigma^2,g_{\Sigma},\Phi,f_\Sigma)$ defined by equations \eqref{RYMSEqns}, we further induce an $S^1$ bundle $N^3$ over $\Sigma^2$ with fiber of length $h$, by taking $\alpha\in \wedge^1$ such that $\Phi=d\alpha$. Here $\alpha$ is the normalized metric-dual to the generator of $S^1$ action, which we take to be $e_\alpha$.
\newline
\begin{center}
\begin{tikzcd}
S^1 \arrow[r, hook] & N^3 \arrow[d]\\
                    & \Sigma^2\\
\end{tikzcd}
\end{center}
Now let $e_\beta$ be the generator for a trivial $S^1$ action, and take $\beta\in\wedge^1$, the normalization of the metric dual, so that
$\beta(e_\beta)=1$. This gives a $4$-manifold $M^4=N^3\times S^1$ with $T^2$-invariant metric
$$g=h\alpha\odot\alpha+h\beta\odot\beta+\pi^* g_{\Sigma}.$$ 
The tangent bundle can then be split as $TM\simeq T\Sigma\oplus \l e_\alpha\r\oplus\l e_\beta\r$. We denote $\mc H\simeq T\Sigma$ to be the transverse space and $\mc V=\l e_\alpha, e_\beta\r$.
In this case notice that as $e_\beta$ induces a trivial fibration, the corresponding curvature is flat, namely $d\beta=0$. The scalar $h$ is the length of any two of the fibers at any point and is $T^2$-invariant.
Now suppose also that $\Sigma$ is a Riemann surface, with $J_\Sigma$ is any complex structure on $\Sigma$. 
Define $J$ on $M$ by
\begin{align*}
    Jw&=\begin{cases}
        J_{\Sigma}w&\ w\in T\Sigma\\
        e_\beta &\ w=e_\alpha\\
        -e_\alpha &\ w=e_{\beta}.
    \end{cases}
\end{align*}

\begin{lem}\label{newJIntegrable}
The endomorphism $J$ as defined above is integrable.
\end{lem}
\begin{proof}
 Let $X,Y\in \mc H$. First notice that since $e_\alpha$ and $e_\beta$ are both Killing, we have immediately that $N_J(X,e_\alpha)=N_J(X,e_\beta)=N_J(e_\alpha,e_\beta)=0$. We now check $N_{J}(X,Y)$, first by decomposing $N_J(X,Y)=N_J(X,Y)^h+N_J(X,Y)^\alpha+N_J(X,Y)^\beta$. Since
\begin{align*}
    N_J(X,Y)^h
    &=[J X, J Y]^h-[X,Y]^h-J[X, J Y]^h-J [J X, Y]^h\\
    &=[J_\Sigma X, J_\Sigma Y]^h-[X,Y]^h-J_\Sigma[X, J_\Sigma Y]^h-J_\Sigma [J_\Sigma X, Y]^h
\end{align*}
which vanishes by the integrability of $J_\Sigma$ on $\Sigma$. Next we see that
\begin{align}\label{FJinv1}
    \begin{split}
    N_J(X,Y)^\beta&=[J_\Sigma X, J_\Sigma Y]^\beta-[X,Y]^\beta-J([X, J_\Sigma Y]^\alpha)-J([J_\Sigma X, Y]^\alpha)\\
    &=-d\beta(J_\Sigma X, J_\Sigma Y)e_\beta+d\beta(X,Y)e_\beta+\Phi(X,J_\Sigma Y)e_\beta+ \Phi(J_\Sigma X, Y)e_\beta\\
    &=\Phi(X,J_\Sigma Y)e_\beta+ \Phi(J_\Sigma X, Y)e_\beta,
    \end{split}
\end{align}
and similarly
$
    N_J(X,Y)^\alpha=-\Phi(J_\Sigma X, J_\Sigma Y)e_\alpha+ \Phi(X,Y)e_\alpha.
$
As $\Phi$ is $J$-invariant in this setting, we conclude integrability of $J$.
\end{proof}
Given that $J$ is integrable we have the \Ka form 
$$\omega=h\alpha\wedge\beta+\pi^*\omega_{\Sigma}.$$
Now set $f$ to be the $T^2$- invariant lift of $f_\Sigma$. 
\begin{prop}\label{PCSfromRYMSProp}
    The data $(M^4,g,J,H=-d^c\omega,f)$ described above is a pluriclosed soliton if and only if the length of the fibers $h$ is constant.
\end{prop}
We will prove this proposition by checking the soliton equations. 
From now on we repress the pullbacks, and record some curvature calculations. Using normal coordinates for $g_\Sigma$ at a point on the base $p\in \Sigma$,
 over any point in the fiber over $p$ we can choose a local frame field $\{e_i\}$
spanning the horizontal distribution $\mc H\simeq T\Sigma$ such that $[e_i,e_\alpha]=[e_i,e_\beta]=0$, and $\l e_i,e_\alpha\r=\l e_i,e_\beta \r=0.$
Note that
\begin{align*}
    &\Gamma_{ij}^k=(\Gamma^{\Sigma})_{ij}^k &&\Gamma_{ij}^\alpha=\tfrac{1}{2}\Phi_{ji}
    &&&\Gamma_{i\alpha}^\alpha=\Gamma_{i\beta}^\beta=\tfrac{1}{2}(d\log h)_{i 
    }&&&&\Gamma_{ij}^\beta=\tfrac{1}{2}d\beta_{ji}=0\\
    &\Gamma_{i\alpha}^k
    =\tfrac{h}{2}g^{kl}\Phi_{il}=-\tfrac{h}{2}\Phi^k_{i}
    &&\Gamma_{i\beta}^k=0
    &&&\Gamma_{\alpha\alpha}^k=\Gamma_{\beta\beta}^k
    =-\tfrac{1}{2}\nabla^kh.
\end{align*}
and the rest vanish: $
\Gamma_{\alpha\beta}^k=
\Gamma_{i\alpha}^\beta=
\Gamma_{i\beta}^\alpha=
\Gamma_{\beta\alpha}^\beta=
\Gamma_{\beta\alpha}^\alpha=
\Gamma_{\alpha\alpha}^\beta=
\Gamma_{\alpha\alpha}^\alpha=
\Gamma_{\beta\beta}^\beta=\Gamma_{\beta\beta}^\alpha=0$. These are also all symmetric in the bottom two indices save for $\Gamma_{ij}^\alpha$.
\begin{lem}\label{YMSRicciComps}
    For the manifold $(M^4,g)$ described above, we have the following curvature components
    \begin{align*}
    &\Ric_{ij}=\Ric^\Sigma_{ij}-(\nabla^2\log h)_{ij}-\tfrac{1}{2{h}^2}(\nabla_i{h})(\nabla_j{h})-\tfrac{{h}}{2}{\Phi}^2_{ij}
    &&\Ric_{\alpha j}= \tfrac{h}{2}d^*_{g_\Sigma}\Phi_j-(i_{\nabla h}\Phi)_j\\
    &\Ric_{\alpha\alpha}=-\tfrac{1}{2}\Delta h
    +\tfrac{h^2}{4}|\Phi|^2
    &&\Ric_{\beta\beta}=
    -\tfrac{1}{2}\Delta h\\
    &\Ric_{\beta j}=\Ric_{\beta\alpha}=0,
\end{align*}
where $\Delta=\tr \nabla^2$.
\end{lem}
\begin{proof}
    We include the calculations for convenience. Using the general formula $\Ric_{a b}=e_r(\Gamma_{a b}^r)+\Gamma_{a b}^s\Gamma_{rs}^r-e_a(\Gamma_{rb}^r)-\Gamma_{rb}^s\Gamma_{a s}^r-C_{ra }^s\Gamma_{sb}^r$, we have
    \begin{align*}
        \Ric_{ij}
        &=e_k(\Gamma_{ij}^k)
        +(\Gamma_{ij}^l\Gamma_{kl}^k+\Gamma_{ij}^l\Gamma_{{\alpha} l}^{\alpha}+\Gamma_{ij}^l\Gamma_{{\beta} l}^{\beta})
        -e_i(\Gamma_{kj}^k+\Gamma_{{\alpha} j}^{\alpha}+\Gamma_{{\beta} j}^{\beta})\\
        &\ \ \ -(\Gamma_{kj}^l\Gamma_{il}^k
        +\Gamma_{kj}^{\alpha}\Gamma_{i{\alpha}}^k
        +\Gamma_{{\alpha} j}^l\Gamma_{il}^{\alpha}
        +\Gamma_{{\alpha} j}^{\alpha}\Gamma_{i{\alpha}}^{\alpha}+\Gamma_{{\beta} j}^{\beta}\Gamma_{i{\beta}}^{\beta})-(C_{ki}^l\Gamma_{lj}^k+C_{ki}^{\alpha}\Gamma_{{\alpha} j}^k)
        \end{align*}
        where $e_k,e_l\in\mc H$. Next we have
        \begin{align*}
        \Ric_{ij}&=\Ric^\Sigma_{ij}+(\Gamma_{ij}^l\Gamma_{{\alpha} l}^{\alpha}+\Gamma_{ij}^l\Gamma_{{\beta} l}^{\beta})-e_i(\Gamma_{{\alpha} j}^{\alpha}+\Gamma_{{\beta} j}^{\beta})
        -(\Gamma_{kj}^{\alpha}\Gamma_{i{\alpha}}^k
        +\Gamma_{{\alpha} j}^l\Gamma_{il}^{\alpha}
        +\Gamma_{{\alpha} j}^{\alpha}\Gamma_{i{\alpha}}^{\alpha}
        +\Gamma_{{\beta} j}^{\beta}\Gamma_{i{\beta}}^{\beta})
        -C_{ki}^{\alpha}\Gamma_{{\alpha} j}^k\\
        &=\Ric^\Sigma_{ij}+(\Gamma_{ij}^l\tfrac{1}{h}\nabla_l h)-e_i(\tfrac{1}{{h}}\nabla_j h)
        -(-\tfrac{{h}}{4}{\Phi}_{jk}{\Phi}^k_i-\tfrac{{h}}{4}{\Phi}_{j}^l {{\Phi}_{li}}
        +\tfrac{1}{2{h}^2}(\nabla_i{h})(\nabla_j{h}))
        -\tfrac{{h}}{2}{\Phi}_{ki}{\Phi}_{j}^k\\
        &=\Ric^\Sigma_{ij}-(\nabla^2\log h)_{ij}-\tfrac{1}{2{h}^2}(\nabla_i{h})(\nabla_j{h})-\tfrac{{h}}{2}{\Phi}^2_{ij}
    \end{align*}
Next we have
\begin{align*}
    \Ric_{{\alpha} j}
    &=e_k(\Gamma_{{\alpha} j}^k)+\Gamma_{{\alpha} j}^l(\Gamma_{kl}^k+\Gamma_{{\alpha} l}^{\alpha}+\Gamma_{{\beta} l}^{\beta})-(\Gamma_{kj}^l\Gamma_{{\alpha} l}^k+\Gamma_{kj}^{\alpha}\Gamma_{{\alpha}{\alpha}}^k+\Gamma_{{\alpha} j}^l\Gamma_{{\alpha} l}^{\alpha})\\
    &=e_k(-\tfrac{{h}}{2}{\Phi}_{j}^k)
    -\tfrac{{h}}{2}{\Phi}_{j}^l(\Gamma_{kl}^k
    +\tfrac{e_l({h})}{{h}})
    -(-\tfrac{{h}}{2}\Gamma_{kj}^l{\Phi}_{l}^k
    -\tfrac{1}{4}{\Phi}_{jk}(\nabla^k{h})-\tfrac{{h}}{4}{\Phi}_{j}^l\tfrac{e_l({h})}{{h}})\\
    &=-{\Phi}_{j}^k\nabla_k({h})-\tfrac{{h}}{2}(\nabla_k({\Phi}_{j}^k)
    -{\Phi}_{j}^l\Gamma_{kk}^l
    -{\Phi}_{l}^k\Gamma_{kj}^l)\\
    &=\tfrac{{h}}{2}d^*_{g_\Sigma}{\Phi}_j-(i_{\nabla {h}}\Phi)_j,
\end{align*}
 \begin{align*}
        \Ric_{\alpha\alpha}
        &=e_k(\Gamma_{\alpha\alpha}^k)+\Gamma_{\alpha\alpha}^l(\Gamma_{kl}^k+\Gamma_{\alpha l}^\alpha+\Gamma_{\beta l}^\beta)-(\Gamma_{k\alpha}^l\Gamma_{\alpha l}^k+\Gamma_{k\alpha}^\alpha\Gamma_{\alpha\alpha}^k+\Gamma_{\alpha\alpha}^l\Gamma_{\alpha l}^\alpha)\\
        &=e_k(-\tfrac{1}{2}\nabla^kh)
        -\tfrac{1}{2}(\nabla^lh)(\Gamma_{kl}^k+\tfrac{1}{h}(\nabla_lh))-(\tfrac{h^2}{4}{\Phi}_k^l{\Phi}_l^k-\tfrac{1}{2h}(\nabla_kh)\nabla^kh)\\
        &=-\tfrac{1}{2}\Delta h+\tfrac{h^2}{4}|\Phi|^2,
    \end{align*}
    and similarly, 
{  \begin{align*}
        \Ric_{\beta\beta}
        &=-\tfrac{1}{2}\Delta h.
    \end{align*}}
    Lastly, the following two vanish: $\Ric_{\beta j}=\Ric_{\beta\alpha}=0$.
\end{proof}
\begin{lem}\label{YMSHComps}
    For the $H$-field we have the following components of $H^2$:
    \begin{align*}
            &H^2_{ij}= 2h {\Phi}^2_{ij}+\tfrac{2}{h^2}(\nabla_{Je_i}h)(\nabla_{Je_j}h)
            &&H^2_{i\alpha}=0
            &&&H^2_{\alpha\alpha}=h^2|\Phi|^2+\tfrac{2}{h}|\nabla h|^2\\
            &H^2_{i\beta}=-2\sum_k {\Phi}_{ki}\nabla_{Je_k}h
            &&H^2_{\beta\alpha}=0
            &&&H^2_{\beta\beta}=\tfrac{2}{h}|\nabla h|^2,
    \end{align*}

    and the following components of $d^*_g H:$
    \begin{align*}
        &d^*_g H_{ij}=0
        &&d^*_g H_{i\alpha}=-(i_{\nabla h}\Phi)_{i}+h d^*_\Sigma\Phi_i
        &&&d^*_g H_{i\beta}=0
        &&&&d^*_g H_{\alpha\beta}=-d^*J^*dh.
    \end{align*}
\end{lem}
\begin{proof}
        Let $\mc H=\l e_1,e_2\r=\l e_\alpha,e_\beta\r^\perp$ where $Je_1=e_2$. Since $H=h\Phi\wedge\alpha-J^*d(h)\wedge\beta\wedge\alpha$, we have the following components of $H$
    \begin{align}\label{PCSHcomponents}
        &H_{l\alpha i}=-{h{\Phi}_{li}}
        &&H_{\alpha\beta i}=\nabla_{Je_i}h
        &&&H_{lki}=
        H_{l\beta i}=0
    \end{align}
    (see the positive chirality computations of Lemma \ref{HPCComputations}). For $H^2$ we then get
    \begin{align*}
    H^2_{ij}&=\sum_{k}\tfrac{2}{h}H_{k\alpha i}H_{k\alpha j}+\tfrac{2}{h^2}H_{\alpha\beta i}H_{\alpha\beta j}=\sum_k 2h{\Phi}_{ik}{\Phi}_{jk}+\tfrac{2}{h^2}(\nabla_{Je_i}h)(\nabla_{Je_j}h)=2h {\Phi}^2_{ij}+\tfrac{2}{h^2}(\nabla_{Je_i}h)(\nabla_{Je_j}h),\\
    H^2_{\alpha\alpha}&=\sum_{k,l}(H_{lk\alpha})^2+\tfrac{1}{h}(H_{l\beta\alpha})^2+\tfrac{1}{h}(H_{\beta k\alpha})^2
    =\sum_{k,l}(h{\Phi}_{kl})^2+\tfrac{2}{h}(\nabla_{Je_l}h)^2
    =h^2|\Phi|^2+\tfrac{2}{h}|\nabla h|^2,\\
    H^2_{i\beta}&=\sum_k\tfrac{1}{h}H_{l\alpha i}H_{l\alpha\beta}+\tfrac{1}{h}H_{\alpha k i}H_{\alpha k \beta}
    =-2\sum_k {\Phi}_{ki}\nabla_{Je_k}h,\\
    H^2_{\beta\beta}&=\sum_k \tfrac{1}{h}(H_{l\alpha\beta})^2+\tfrac{1}{h}(H_{\alpha k\beta})^2=\tfrac{1}{h}\sum_{k,l}(\nabla_{Je_k}h)^2+(\nabla_{Je_l}h)^2=\tfrac{2}{h}|\nabla h|^2,
    \end{align*}
    and lastly $H^2_{i\alpha}=H^2_{\alpha\beta}=0.$

    Next we compute 
    \begin{align*}
        -d^*H_{ij}
        &=(-\Gamma_{ki}^\alpha H_{k\alpha j}-\Gamma_{kj}^\alpha H_{ki\alpha }) +\tfrac{1}{h}(-\Gamma_{\alpha i}^kH_{\alpha kj}-\Gamma_{\alpha j}^kH_{\alpha ik})\\
        &=\tfrac{h}{2}\Phi_{ik}\Phi_{jk}-\tfrac{h}{2}\Phi_{jk}\Phi_{ik}-\tfrac{h}{2}\Phi_i^k\Phi_{kj}+\tfrac{h}{2}\Phi_{j}^k\Phi_{ki}= 0,
        \end{align*}
        \begin{align*}
        -d^*H_{i\alpha}
        &=\nabla_jH_{ji\alpha}-\Gamma_{jj}^kH_{ki\alpha}-\Gamma_{ji}^kH_{jk\alpha}-\Gamma_{j\alpha}^\alpha H_{ji\alpha}-\tfrac{1}{h}(\Gamma_{\alpha \alpha}^kH_{ki\alpha}+\Gamma_{\alpha\alpha}^k H_{\alpha ik}+\Gamma_{\beta \beta}^kH_{ki\alpha})\\
        &=(\nabla_jh)\Phi_{ji}+h\nabla_j \Phi_{ji}-h\Gamma_{jj}^k\Phi_{ki}-h\Gamma_{ji}^k\Phi_{jk}-\tfrac{1}{2}(\nabla_j h)\Phi_{ji}+\tfrac{1}{2}(\nabla^k h)(\Phi_{ki})\\
        &=(i_{\nabla h}\Phi)_{i}-h d^*_\Sigma\Phi_i,
        \end{align*}
        \begin{align*}
        -d^*H_{\alpha\beta}
        &=\nabla_k H_{k\alpha\beta}-\Gamma_{kk}^lH_{l\alpha\beta}-\Gamma_{k\alpha}^\alpha H_{k\alpha\beta}-\Gamma_{k\beta}^\beta H_{k\alpha\beta}\\
        &=\nabla_k\nabla_{Jk}h-\Gamma_{kk}^l(\nabla_{Jl}h)-(\nabla_k\log h)(\nabla_{Jk}h)\\
        &=d^*J^*dh-\tfrac{1}{h}\langle dh, J^*dh\rangle\\
        &=d^*J^*dh,
        \end{align*}
        and
        \begin{align*}
        -d^*H_{i\beta}
        &=(-\Gamma_{kk}^bH_{bi\beta }-\Gamma_{ki}^bH_{kb\beta }-\Gamma_{k\beta }^bH_{kib}) -\tfrac{1}{h}(\Gamma_{\alpha \alpha }^bH_{bi\beta }+\Gamma_{\alpha i}^bH_{\alpha b\beta}+\Gamma_{\alpha\beta}^bH_{\alpha ib}+\Gamma_{\beta\beta}^bH_{bi\beta}+\Gamma_{\beta \beta}^bH_{\beta ib})\\
        &=-\Gamma_{kk}^\alpha H_{\alpha i \beta}-\Gamma_{ki}^\alpha H_{k\alpha\beta}-\tfrac{1}{h}\Gamma_{\alpha i}^kH_{\alpha k \beta}\\
        &=-\tfrac{1}{2}\Phi_{ik}\nabla_{Jk}h-\tfrac{1}{2}\Phi_i^k\nabla_{Jk}h=0.
    \end{align*}
\end{proof}
\begin{proof}[Proof of Proposition \ref{PCSfromRYMSProp}]
We first check the pluriclosed condition. 
We showed that $J$ is  integrable as $\Phi$ is $J$-invariant (Lemma \ref{newJIntegrable}), and note that $\Sigma$ is trivially pluriclosed for dimensional reasons as $d\omega_{\Sigma}=0$. So then we have
    \begin{align*}
       d^c(h\alpha\wedge\beta)
        &=-J^*(d(h\alpha\wedge\beta))=-J^*((dh)\wedge\alpha\wedge\beta+h{\Phi}\wedge\beta)
        =(J^*dh)\wedge\beta\wedge\alpha-h{\Phi}\wedge\alpha.
    \end{align*}
    Thus,
    \begin{align*}
        dd^c(h\alpha\wedge\beta)&=d((J^*dh)\wedge\beta\wedge\alpha-h{\Phi}\wedge\alpha)
        =((dJ^*dh)\wedge\beta-(dh)\wedge{\Phi})\wedge\alpha+(J^*dh)\wedge\beta\wedge{\Phi}-h{\Phi}\wedge{\Phi}.
    \end{align*}
     Assuming $\Phi$ is nonzero, for dimensional reasons and since it is transverse, ${\Phi}\wedge{\Phi}=0$. 
    {Similarly, since $dh$ is also transverse, we have 
    $(J^*dh)\wedge{\Phi} =(dh)\wedge{\Phi}=0$.} This leaves us with
        \begin{align}
        -dH
        &=(dJ^*dh)\wedge\beta\wedge\alpha
        =(\Delta_d h) E^1\wedge E^2\wedge\beta\wedge\alpha,
    \end{align}
    so $(g_M,J)$ is a pluriclosed structure on $M$ if and only if $h$ is harmonic on $\Sigma$. 
    
    Next we check the steady soliton conditions 
\begin{equation*}
        0=\Ric-\tfrac{1}{4}H^2+\nabla^2 f,\ 0=d^*_gH+i_{\nabla f} H.
\end{equation*}
Since $\Sigma$ is a RYM soliton, we already have
       $ 0=\Ric^\Sigma-h{\Phi}^2+\nabla^2 f_\Sigma$ and $ 0=d^*_{g_\Sigma}(e^{-f_\Sigma}{\Phi})$.
With these and Lemmas \ref{YMSRicciComps} and \ref{YMSHComps}, we check the conditions of a generalized Ricci soliton. We now denote $f_\Sigma$ by $f$ because of the invariance.
That
$\Ric_{\alpha\beta}-\tfrac{1}{4}H^2_{\alpha\beta}+\nabla^2f_{\alpha\beta}=\nabla^2f_{\alpha\beta}=0$ is immediate. Now consider 
\begin{align*}
     \Ric_{j\beta}-\tfrac{1}{4}H^2_{j\beta}+\nabla^2f_{j\beta}&=\tfrac{1}{2}\sum_k \Phi_{kj}\nabla_{Je_k}h-\Gamma_{j\beta}^a\nabla_a f
     =\tfrac{1}{2}\sum_k \Phi_{kj}\nabla_{Je_k}h.
\end{align*}
For $\Phi$ non-vanishing, $h$ must be constant for this expression to vanish, as we need $(\tr_{\omega_\Sigma}{\Phi})\nabla_1h=(\tr_{\omega_\Sigma}{\Phi})\nabla_2 h=0.$ 

Next, using that $\Sigma$ is a RYM soliton,
\begin{align*}
    \Ric_{ij}-\tfrac{1}{4}H^2_{ij}+\nabla^2f_{ij}&=\Ric^\Sigma_{ij}-(\nabla^2\log h)_{ij}-\tfrac{1}{2h^2}(\nabla_ih)(\nabla_jh)-\tfrac{h}{2}\Phi^2_{ij}-\tfrac{1}{4}[2h{\Phi}^2_{ij}+\tfrac{2}{h^2}(\nabla_{Je_i}h)(\nabla_{Je_j}h)]+(\nabla^2f)_{ij}\\
    &=-(\nabla^2\log h)_{ij}-\tfrac{1}{2h^2}(\nabla_ih)(\nabla_jh)-\tfrac{1}{2h^2}(\nabla_{Je_i}h)(\nabla_{Je_j}h).
\end{align*}
Next we have
\begin{align*}
    \Ric_{i\alpha}-\tfrac{1}{4}H^2_{i\alpha}+\nabla^2f_{i\alpha}&=\tfrac{h}{2}d^*_{g_\Sigma}{\Phi}_i-(i_{\nabla h}{\Phi})_i+\tfrac{h}{2}{\Phi}_i^k\nabla_k f
    =-(i_{\nabla h}{\Phi})_i,
\end{align*}
since $d^*_{g_\Sigma}(e^{-f} \Phi)=0$
 (in particular, $-(d^*_{g_\Sigma}{\Phi})_i=(i_{\nabla f}{\Phi})_i$).
Lastly we have
\begin{align*}
    \Ric_{\alpha\alpha}-\tfrac{1}{4}H^2_{\alpha\alpha}+(\nabla^2f)_{\alpha\alpha}&=-\tfrac{1}{2}\Delta h+\tfrac{h^2}{4}|\Phi|^2-\tfrac{1}{4}[h^2|\Phi|^2+\tfrac{2}{h}|\nabla h|^2]-\Gamma_{\alpha\alpha}^k\nabla_k f\\
    &=-\tfrac{1}{2}\Delta h-\tfrac{1}{2h}|\nabla h|^2+\tfrac{1}{2}\l\nabla h, \nabla f\r,
\end{align*}
and
{\begin{align*}
    \Ric_{\beta\beta}-\tfrac{1}{4}H^2_{\beta\beta}+\nabla^2f_{\beta\beta}&=-\tfrac{1}{2}\Delta h-\tfrac{1}{2h}|\nabla h|^2-\Gamma_{\beta\beta}^k\nabla_k f
    =-\tfrac{1}{2}\Delta h-\tfrac{1}{2h}|\nabla h|^2+\tfrac{1}{2}\l \nabla h,\nabla f\r.
\end{align*}}
So all of the components of $\Ric-\tfrac{1}{4}H^2+\nabla^2 f$ vanish if and only if $h$ is constant.

For the antisymmetric equations we have: 
\begin{align*}
    d^*_gH_{ij}+i_{\nabla f} H_{ij}&=d^*_gH_{ij}=0,
\end{align*}
\begin{align*}
    d^*_gH_{i\alpha}+(i_{\nabla f} H)_{i\alpha}&=-(i_{\nabla h}\Phi)_i+h d^*\Phi_i+h(i_{\nabla f}\Phi)_{i}
    =-(i_{\nabla h}\Phi)_i,
\end{align*}
\begin{align*}
    d^*_gH_{i\beta}+i_{\nabla f} H_{i\beta}&=d^*_gH_{i\beta}=0,
\end{align*}
and
\begin{align*}
    d^*_gH_{\alpha\beta}+i_{\nabla f} H_{\alpha\beta}&=-d^*J^*dh+\nabla_{J\nabla f}h,
\end{align*}
which all vanish if and only if $h$ is constant.
\end{proof}

\begin{lem}\label{dilatinoForRYMS}
 Let $(\Sigma,g,\Phi, f)$ be a RYM soliton such that $h$ constant. We have the following identities: 
    \begin{enumerate}
     \item $R-h|\Phi|^2+\Delta f=0$,
     \item $\nabla(R-\tfrac{3h}{2}|\Phi|^2+|\nabla f|^2)=0$, and
     \item $\nabla(\tfrac{h}{2}|\Phi|^2+\Delta f-|\nabla f|^2)=0$.
    \end{enumerate}
\end{lem}
\begin{proof}
 The first item follows by taking the metric trace of the first of the RYM soliton equations \eqref{RYMSEqns}. Using normal coordinates we evaluate
        \begin{align*}
            \nabla_i(R-2h|\Phi|^2+|\nabla f|^2)&=\nabla_iR-2h\nabla_i|\Phi|^2+\nabla_i(\nabla_jf)(\nabla_j f)\\
            &=\nabla_iR-2h\nabla_i|\Phi|^2+2(\nabla_i\nabla_jf)(\nabla_j f)\\
            &=\nabla_iR-2h\nabla_i|\Phi|^2+2(h\Phi^2_{ij}-\Ric_{ij})(\nabla_j f).
        \end{align*}
        From the first item we also have
        \begin{align*}
            \nabla_i R&=h\nabla_i|\Phi|^2-\nabla_i(\nabla_j\nabla_j f)\\
            &=h\nabla_i|\Phi|^2-\nabla_j(\nabla^2_{ij} f)+\Ric_{ij}(\nabla_jf)\\
            &=h\nabla_i|\Phi|^2-\nabla_j(h\Phi^2_{ij} -\Ric_{ij})+\Ric_{ij}(\nabla_jf)\\
            &=h\nabla_i|\Phi|^2-h(\div \Phi^2)_i+\tfrac{1}{2}\nabla_i R+\Ric_{ij}(\nabla_jf)\\
            &=h\nabla_i|\Phi|^2-h((\nabla_j f)\Phi^2_{ij}+\tfrac{1}{4}\nabla_i|\Phi|^2)+\tfrac{1}{2}\nabla_i R+\Ric_{ij}(\nabla_jf)
        \end{align*}
        where the penultimate line follows by the contracted Bianchi identity, and the last line follows from the fact that 
        $(\div \Phi^2)_i=-\Phi_{ij}(d^*\Phi)_j+\tfrac{1}{4}\nabla_i|\Phi|^2$ and $(d^*\Phi)_j=-(i_{\nabla f}\Phi)_{j}=-(\nabla_kf)\Phi_{kj}$.
        This leaves us with
        \begin{align*}
            \nabla_i R&=2h\nabla_i|\Phi|^2-2h\Phi^2_{ij}\nabla_j f-\tfrac{h}{2}\nabla_i|\Phi|^2+2\Ric_{ij}\nabla_j f,
        \end{align*}
        which implies
        \begin{align*}
            \nabla_i(R-2h|\Phi|^2+|\nabla f|^2)
            &=-\tfrac{h}{2}\nabla_i|\Phi|^2,
        \end{align*}
        from which the second item follows. The final item follows from subtracting the second item from the gradient of the first.
\end{proof}

We now remark that since $e^{-f}*\Phi=e^{-f}\tr_{\omega_\Sigma}\Phi$, we have $\tr_{\omega_\Sigma}\Phi=Ce^{f}$ for some constant $C.$ {For convenience we now set $\lambda:=\tfrac{1}{2}(\tr_{\omega_\Sigma}\Phi)=Ce^{f}$.} Using the components of $H$ in \eqref{PCSHcomponents} or Corollary \ref{LeeFormComponents}, we can  check that
\begin{equation}\label{ThetaForPCSFromRYMS}
    \theta
    ={\lambda} h\beta,
\end{equation}
for $h$ constant. We then have the canonical vector fields
\begin{equation}\label{VandJV}
    V=\tfrac{1}{2}(\theta^\sharp-\nabla f)=\tfrac{1}{2}(\lambda e_\beta-\nabla f),\ JV=-\tfrac{1}{2}(\lambda e_\alpha+J\nabla f),
\end{equation}
There are now three options through which we can perform $S^1$ T-duality: via $e_\alpha,\ e_\beta,$ or $JV$. To keep track of factors of 2 in our conventions we also reiterate that
 $\lambda^2=\tfrac{1}{2}|\Phi|^2$, and
$\tr_{\omega_\Sigma}dJ^*df=-2\Delta_\Sigma f$.

\begin{thm}\label{phi(theta)PCSfromYMS} 
Fix a pluriclosed soliton  $(M^{4},g,J,H,f)$, which is a $T^2$ bundle over a RYM soliton $(\Sigma^2,g_\Sigma,\Phi,f)$, as constructed in the beginning of this section. Suppose that $\Phi\neq 0$. Recall that $H=-d^c\omega=h \Phi\wedge\alpha$. We consider the T-dualities of $M$ with respect to the circle action generated by $e_\mu$, for $e_\mu= e_\alpha,e_\beta,$ and $JV$. 
In each respective case, we set $F:= d\mu$ for $\mu=\alpha,\ \beta,$ or $\tfrac{(JV)^\flat}{|JV|^2}$, and similarly for the T-dual $\tilde F$, so that $H=-\tilde F\wedge\mu+ \hat H$ and $\tilde H=- F\wedge\tilde \mu+\hat H$. In each case we have a T-dual pluriclosed soliton $(\tilde M,\tilde g,\tilde J, \tilde H,\tilde f)$ such that
\begin{enumerate}
    \item  for $e_\mu=e_\alpha$, 
        \begin{enumerate}
            \item $\tilde H=-F\wedge\tmu$, and $\hat H=0$,
            \item $\phi(\theta)=\theta=-\ttheta$, since $\theta$ is basic,
            \item the T-dual symmetries for $M$ and $\tilde M$ are 
            $$e_\mu=-\tfrac{1}{\lambda}(2JV+J\nabla f),\ e_{\tmu}=\tfrac{1}{h \lambda}(2\tilde J\tilde V+J\nabla f),$$
            \item $\tilde f=f-\log h$
        \end{enumerate}
    \item for $e_\mu=e_\beta$,
        \begin{enumerate}
            \item $\tilde H=h\Phi\wedge\alpha=\hat H$,
            \item $\phi(\theta)=h\lambda e_{\tmu}=\ttheta^\sharp$,
            \item the T-dual symmetries for $M$ and $\tilde M$ are $$e_\mu=\tfrac{1}{\lambda}(2V+\nabla f),\ e_{\tmu}=\tfrac{1}{h \lambda}(2\tilde V+\nabla f).$$
            \item $\tilde f=f-\log h$.
            
        \end{enumerate}
        \item for $e_\mu=JV$ and $g_0=|e_\mu|^2=|V|^2,$ then 
        \begin{enumerate}
            \item $F=-\tfrac{h}{2}d(\tfrac{\lambda}{g_0})\wedge\alpha-\tfrac{h\lambda}{2g_0}\Phi-\tfrac{1}{2g_0^2}d(g_0)\wedge J^*df+\tfrac{1}{2g_0}dJ^*df$,
            \item $\tilde H=-F\wedge\tmu-\tfrac{2g_0}{h\lambda^2}F\wedge (J^*df)^T,$ 
            \item $\phi(\theta)=\theta$, since $\theta$ is basic,
            \item The T-dual symmetries for $M$ and $\tilde M$ are
            $$e_\mu=JV,\ \tfrac{-C'}{4}e_{\tmu}=\tilde J\tilde V.$$
           where $C'$ is the constant arising from the dilatino equation derived in Lemma \ref{dilatinoForRYMS}: $$\tfrac{h}{2}|\Phi|^2+\Delta f-|\nabla f|^2=C'.$$
           Note that in the case of $C'=0$, $\tilde M$ is conformally balanced: $\ttheta=d\tilde f$.
            \item $\tilde f=f-\log (|V|^2)$
        \end{enumerate}
\end{enumerate}

\end{thm}
\begin{proof}
As $h$ is constant, we have $H=-d^c\omega=h\Phi\wedge\alpha$. 
\begin{enumerate}
    \item Here $\mu=\alpha$, so $F=\Phi$. Since $H=h\Phi\wedge\alpha=hF\wedge\mu$, $\tilde F=-h F$, and $\tilde H=-F\wedge\tmu.$
    We have from above that $\theta=\lambda h\beta=\lambda h\nu$. For $\ttheta$ we refer to the identities of \eqref{LeeFormComparisons} with the appropriate restrictions to get
    $$\ttheta=-\lambda h\nu=-\theta,$$
    with $\ttheta^\sharp=-\lambda e_\nu.$
    Therefore  $\tilde V=\tfrac{1}{2}(\ttheta^\sharp-\tilde\nabla\tilde f)
    =-\tfrac{1}{2}(\lambda e_\nu+ \nabla f)$, since $h$ is constant and $f$ is a horizontal lift. 
    It then follows that $\tilde J\tilde V=-\tfrac{1}{2}(J\nabla f-h\lambda e_{\tmu})$. Using this with  \eqref{VandJV} we have
    $$e_\mu=-\tfrac{1}{\lambda}(2JV+J\nabla f),\ e_{\tmu}=\tfrac{1}{h \lambda}(2\tilde J\tilde V+J\nabla f).$$
\item Here we have 
\begin{align*}
    &e_\mu=e_\beta &&e_\nu=-e_\alpha\\
    &\mu=\beta &&\nu=-J^*\beta=-\alpha\\
    &F=0 &&H=h\Phi\wedge\alpha=-h\Phi\wedge\nu.
\end{align*} Since $H$ is horizontal in this setting, $\tilde F=0$. So it follows that $\tilde H=H=-h\Phi\wedge\nu$. Referring to Corollary \ref{DualLeeFormComponents}, we have that 
$$\ttheta_j=0,\ \ttheta_{\nu}=0,\ \ttheta_{\tmu}
=\tfrac{1}{2}\tr_{\omega^T}\Phi
=\lambda.$$
It follows that $\ttheta=\lambda\tmu,$ while $\phi(\theta)=\phi(\lambda h\mu)=\lambda h e_{\tmu}=\ttheta^\sharp.$ Lastly we have
\begin{align*}
    \tilde V&=\tfrac{1}{2}(\ttheta^\sharp-\nabla f)=\tfrac{1}{2}(\lambda h e_{\tmu}-\nabla f).
\end{align*}
\item We have 
\begin{align*}
    &e_\mu=-\tfrac{1}{2}(\lambda e_\alpha+J\nabla f) &&e_\nu=-\tfrac{1}{2}(\lambda e_\beta-\nabla f)\\
    &\mu=\tfrac{(JV)^\flat}{|JV|^2}=-\tfrac{1}{2g_0}(\lambda h\alpha-J^*df) &&\nu=-\tfrac{1}{2g_0}(\lambda h \beta-df)\\
    &g_0:=|V|^2=\tfrac{1}{4}(\lambda^2h+|\nabla f|^2),
\end{align*}
 where $g_0$ is the length of the fiber. 

We first find $\tilde H=-F\wedge\tmu+\hat H$, where here 
\begin{align}\label{curvFDecomp}
F=d\mu&=-\tfrac{h}{2}d(\tfrac{\lambda}{g_0})\wedge\alpha-\tfrac{h\lambda}{2g_0}\Phi-\tfrac{1}{2g_0^2}d(g_0)\wedge J^*df+\tfrac{1}{2g_0}dJ^*df.
\end{align}

To find $\hat H$ we compute $H=h\Phi\wedge\alpha$ and rearrange into the form $-\tilde F\wedge\mu+\hat H$:
\begin{align*}
    H=hd\alpha\wedge\alpha
    &=h d[\tfrac{-2g_0}{\lambda h}\mu+\tfrac{1}{\lambda h}J^*df]\wedge[\tfrac{-2g_0}{\lambda h}\mu+\tfrac{1}{\lambda h}J^*df]\\
    &=\tfrac{1}{\lambda h}[-2d(\tfrac{g_0}{\lambda })\wedge\mu-\tfrac{2g_0}{\lambda }F+d(\tfrac{1}{\lambda })\wedge J^*df+\tfrac{1}{\lambda }dJ^*df]\wedge[{-2g_0}\mu+J^*df]\\
    &=\tfrac{1}{\lambda h}[-2d(\tfrac{g_0}{\lambda })\wedge\mu\wedge J^*df-\tfrac{2g_0}{\lambda }F\wedge(-2g_0\mu)-\tfrac{2g_0}{\lambda}F\wedge J^*df+d(\tfrac{1}{\lambda })\wedge J^*df\wedge(-2g_0\mu)+\tfrac{1}{\lambda }dJ^*df\wedge(-2g_0\mu)]
    \end{align*}
    as $dJ^*df\wedge J^*df=0$ for dimensional reasons. Further we have
    \begin{align*}
    H&=\tfrac{1}{\lambda h}[2d(\tfrac{g_0}{\lambda })\wedge J^*df\wedge\mu+\tfrac{4g_0^2}{\lambda }F\wedge\mu-\tfrac{2g_0}{\lambda}F\wedge J^*df-2g_0d(\tfrac{1}{\lambda })\wedge J^*df\wedge\mu-\tfrac{2g_0}{\lambda }dJ^*df\wedge\mu]
    \\
    &=\tfrac{1}{\lambda^2 h}[2dg_0\wedge J^*df\wedge\mu+4g_0^2F\wedge\mu-2g_0F\wedge J^*df-2g_0dJ^*df\wedge\mu]\\
    &=\tfrac{1}{\lambda^2h}[2dg_0\wedge (J^*df)^T+4g_0^2 F
    -g_0|\nabla f|^2 F -2g_0 dJ^*df]\wedge\mu
    -\tfrac{2g_0}{\lambda^2 h}F\wedge (J^*df)^T
    \end{align*}
which follows since $J^*df=(J^*df)^T+(\nabla_\nu f)\mu$, where $\nabla_\nu f=\tfrac{1}{2}|\nabla f|^2$. In particular, 
\begin{align*}
\begin{split}
    \hat H&=-\tfrac{2g_0}{\lambda^2 h}F\wedge (J^*df)^T.
    \end{split}
\end{align*}
From here we can write the T-dual flux field in terms of the canonical symmetry $\tmu$ on $\tilde M$:
\begin{align}
    \tilde H&=-F\wedge\tmu+\hat H=(\tfrac{h}{2}d(\tfrac{\lambda}{g_0})\wedge\alpha+\tfrac{h\lambda}{2g_0}\Phi+\tfrac{1}{2g_0^2}d(g_0)\wedge J^*df-\tfrac{1}{2g_0}dJ^*df)\wedge\tmu- \tfrac{2g_0}{\lambda^2 h}F\wedge (J^*df)^T.
\end{align}

Now we find the Lee form $\ttheta$ in terms of the chosen basis. We have the following decomposition of $\theta$: 
\begin{align}\label{thetaDecompMuNu}
    \theta=h\lambda \beta=df-2g_0\nu=(df)^T+(\tfrac{1}{2}|\nabla f|^2-2g_0)\nu.
\end{align} So by \eqref{LeeFormComparisons},
\begin{align}
    \ttheta_j&=\theta_j-\nabla_j\log g_0=\nabla_j (f-\log g_0).
\end{align}
Since $\theta_{\mu}=0$, we also have by \eqref{LeeFormComparisons} that
$\ttheta_{\tmu}=0$. Now we compute the $\nu$ component using Corollary \ref{DualLeeFormComponents}:
\begin{align}\label{trOmegaTF}
\begin{split}
    \ttheta_\nu=-\tfrac{g_0}{2}\tr_{\omega^T}F
    &=-\tfrac{g_0}{2}\tr_{\omega^T}[-\tfrac{h}{2}d(\tfrac{\lambda}{g_0})\wedge\alpha-\tfrac{h\lambda}{2g_0}\Phi-\tfrac{1}{2g_0^2}d(g_0)\wedge J^*df+\tfrac{1}{2g_0}dJ^*df]\\
    &=-\tfrac{g_0}{2}\tr_{\omega^T}[-\tfrac{1}{2\lambda}d(\tfrac{\lambda}{g_0})\wedge J^*df-\tfrac{h\lambda}{2g_0}\Phi-\tfrac{1}{2g_0^2}d(g_0)\wedge J^*df+\tfrac{1}{2g_0}dJ^*df]\\
    &=-\tfrac{g_0}{2}\tr_{\omega^T}[-\tfrac{1}{2g_0}df\wedge J^*df-\tfrac{h\lambda}{2g_0}\Phi+\tfrac{1}{2g_0}dJ^*df]\\
    &=-\tfrac{1}{2}|(\nabla f)^T|^2+\tfrac{\lambda h}{4}\tr_{\omega ^T}\Phi-\tfrac{1}{4}\tr_{\omega^T}dJ^*df,
    \end{split}
    \end{align}
   where
    \begin{align}
    \begin{split}
        \tfrac{\lambda h}{4}\tr_{\omega^T}\Phi
        &=\tfrac{\lambda h}{4}(\tr_{\omega_\Sigma}\Phi-\tfrac{2}{g_0}\Phi(e_\mu,e_\nu))\\
        &=\tfrac{h\lambda^2}{2}-\tfrac{h\lambda}{2g_0}(e_\mu(\alpha(e_\nu))-e_\nu(\alpha(e_\mu))-\alpha[e_\mu,e_\nu])\\
        &=\tfrac{h\lambda^2}{2}-\tfrac{h\lambda}{2g_0}(\tfrac{2}{h}e_\nu(\tfrac{g_0}{\lambda}))+\tfrac{h\lambda}{2g_0}(\tfrac{1}{2h}e_\nu(\tfrac{1}{\lambda}|\nabla f|^2))\\
        &=\tfrac{h\lambda^2}{2}
        -\nabla_\nu (\log g_0)+\tfrac{1}{\lambda}\nabla_\nu\lambda-\tfrac{h\lambda}{4hg_0\lambda^2}(\nabla_\nu\lambda)|\nabla f|^2+\tfrac{1}{4g_0}\nabla_\nu|\nabla f|^2\\
        &=\tfrac{h\lambda^2}{2}
        -\nabla_\nu (\log g_0)+\tfrac{1}{2}|\nabla f|^2-\tfrac{1}{8g_0}|\nabla f|^4+\tfrac{1}{4g_0}\nabla_\nu|\nabla f|^2
        \end{split}
    \end{align}
   and 
    \begin{align*}
        \tfrac{1}{4}\tr_{\omega^T}dJ^*df
        =\tfrac{1}{4}(\tr_{\omega_\Sigma}dJ^*df+\tfrac{2}{g_0}e_\nu(J^*df(e_\mu)))=\tfrac{1}{4}(-2\Delta_\Sigma f+\tfrac{2}{g_0}\nabla_\nu\nabla_\nu f)
        =-\tfrac{1}{2}\Delta_\Sigma f+\tfrac{1}{4g_0}\nabla_\nu|\nabla f|^2.
    \end{align*}
    So then $\ttheta_\nu$ becomes
\begin{align}\label{tthetaNu}
    \begin{split}
        \ttheta_\nu &=-\tfrac{1}{2}|(\nabla f)^T|^2+\tfrac{\lambda h}{4}\tr_{\omega ^T}\Phi-\tfrac{1}{4}\tr_{\omega^T}dJ^*df\\
        &=-\tfrac{1}{2}|(\nabla f)^T|^2+\tfrac{h\lambda^2}{2}
        -\nabla_\nu (\log g_0)+\tfrac{1}{2}|\nabla f|^2-\tfrac{1}{8g_0}|\nabla f|^4+\tfrac{1}{2}\Delta_\Sigma f\\
        &=\tfrac{1}{8g_0}|\nabla f|^4 +\tfrac{h}{4}|\Phi|^2
        -\nabla_\nu (\log g_0)-\tfrac{1}{8g_0}|\nabla f|^4+\tfrac{1}{2}\Delta_\Sigma f\\
        &=\tfrac{h}{4}|\Phi|^2
        -\nabla_\nu (\log g_0)+\tfrac{1}{2}\Delta_\Sigma f.
        \end{split}
    \end{align}
    {That $\lambda^2=\tfrac{1}{2}|\Phi|^2$ follows for dimensional reasons, and does not necessarily hold in higher dimensions.} 
From the dilatino equation  $\nabla(\tfrac{h}{2}|\Phi|^2+\Delta_\Sigma f-|\nabla f|^2)\equiv 0$ (Lemma \ref{dilatinoForRYMS}), we have a constant $C'$ such that
\begin{align}\label{TthetaNuwithDilatino}
    \ttheta_\nu&= C'+\tfrac{1}{2}|\nabla f|^2-\nabla_\nu\log g_0=C'+\nabla_\nu\tilde f.
\end{align}
Since $\theta$ is basic,  $\phi(\theta)=\theta$. We now find the canonical vector fields $\tilde V$ and $\tilde J\tilde V$ on $\tilde M$:
\begin{align*}
    \tilde V&=\tfrac{1}{2}(\ttheta^\sharp-\tilde \nabla\tilde f)\\
    &=\tfrac{1}{2}((\nabla_j\tilde f) e_j+\tfrac{1}{g_0}(C'+\nabla_\nu\tilde f) e_\nu-(\nabla_j \tilde f)e_j-(\tfrac{1}{g_0}\nabla_\nu \tilde f)e_\nu\\
    &=\tfrac{C'}{2g_0}e_\nu,
\end{align*}
and so
\begin{align*}
    \tilde J\tilde V&=\tfrac{C'}{2g_0}\tilde Je_\nu=-\tfrac{C'}{2}e_{\tmu}.
\end{align*}
Readjusting by a factor of two finishes the claim for part 3.
\end{enumerate}
\end{proof}
\begin{rmk}\label{0CurvRYM}
    We remark on the case that $\Phi=0$, which also means that $\lambda=0$, $\theta=0$, $H=h\Phi\wedge\alpha=0$, and $V=-\tfrac{1}{2}\nabla f$.  This is because $J\nabla f$ is Killing on $\Sigma$, and thus with a trivial fiber its horizontal lift is Killing on the total space $M$. So when $e_\mu=e_\alpha$, $e_\mu$ is orthogonal to this canonical symmetry. This gives that $JV=-\tfrac{1}{2}J\nabla f$ and $\tilde J\tilde V=-\tfrac{1}{2} J\nabla f$, as the Lee forms on both sides vanish. Similarly  for $e_\mu=e_\beta$.
    
    For $e_\mu=-\tfrac{1}{2}J\nabla f$, we can take the T-dual away from the locus $\{\nabla f=0\}$. Notice that $\nabla f, J\nabla f$ and $e_\alpha,e_\beta$  each span $J$-invariant subspaces with $e_\alpha,e_\beta$ spanning the transverse horizontal distribution. We have $\tilde V=\tfrac{1}{2}(\ttheta^\sharp-\tilde\nabla\tilde f)$, where $\ttheta$ is as in \ref{LeeFormComparisons}. Since $f$ is $e_\alpha$ and $e_\beta$-invariant, it follows that $\ttheta_j=0$ for any $e_j\in \l e_\alpha,e_\beta\r$ and so $\ttheta=\tfrac{1}{2}(L_{\nabla f}\omega^T)(e_\alpha,e_\beta)\nu=\tfrac{1}{2}(L_{\nabla f}(h\alpha\wedge\beta))(e_\alpha,e_\beta)\nu=0$.
    It then follows that $\tilde V=-\tfrac{1}{2}\tilde\nabla\tilde f=-\tfrac{1}{2}\nabla\tilde f=-\tfrac{1}{4g_0}(\nabla_{\nabla f}(f-\log(|\nabla f|^2))e_\nu$, where
    \begin{align*}
        \nabla_{\nabla f}(f-\log(|\nabla f|^2)&=|\nabla f|^2-\tfrac{2}{|\nabla f|^2}\l \nabla_{\nabla f}(\nabla f),\nabla f\r\\
        &=|\nabla f|^2-\Delta_\Sigma f=-C
    \end{align*}
     where again $C$ is the dilatino constant from Lemma \ref{dilatinoForRYMS}. It then follows that $\tilde V=\tfrac{C}{4g_0}e_\nu$ and so $\tilde J\tilde V=-\tfrac{C}{4}e_{\tmu}$
\end{rmk}

\subsection{Bismut-Hermitian-Einstein manifolds}\label{BHESubSect} For this section we suppress the reference to the chirality of the Bismut connection as seen in $\nabla^{B,\pm},\ \Ric^{B,\pm},\ R^{B,\pm}$, and simply denote these objects by $\nabla^{B},\ \Ric^{B},\ R^{B}$, etc. 
The \textbf{Bismut Ricci form} $\rho_B$ is defined by
$$\rho_B(X,Y)=\tfrac{1}{2}\l R^B(X,Y)Je_i,e_i\r,$$
where $R^B$ is the $(3,1)$  curvature tensor defined by the Bismut connection. A pluriclosed manifold $(M^{2n},g,J)$ is \textbf{Bismut-Hermitian-Einstein (BHE)} if $\rho_B=0.$
 BHE manifolds are a special case of steady pluriclosed solitons, with additional symmetries:
\begin{prop}[\cite{RigResultsNonKaCYGeoOn3Fs}Proposition 2.6]\label{BHEKillingFields}The following hold for a compact BHE manifold $(M^{2n}, g, J)$:
\begin{enumerate}
    \item $(g,J)$ is a steady pluriclosed soliton with unique normalized potential $f$
    \item $\nabla^B V=\nabla^B JV=0$
    \item $|V|^2=|JV|^2$ is constant
    \item $L_V g=0$
    \item $V$ vanishes if and only if $g$ is K\"ahler.
\end{enumerate}
\end{prop}
In light of the above Proposition, we concern ourselves with the case when $V$ is nonvanishing. Let $\eta$ and $J\eta$ be normalized metric duals to $V$ and $JV$, respectively: 
\begin{align}\label{etaDefn}
    \eta:=\tfrac{1}{2|V|^2}(\theta-df),\ J\eta:=-\tfrac{1}{2|V|^2}(\theta-df)(J).
\end{align}\
We will denote $\mc H=\l V, JV\r^\perp$ to be the transverse distribution, and set $F_V:=d\eta$ and $F_{JV}:=d(J\eta)$. 
 
\begin{prop}[\cite{KuanHui} Proposition 2.17]\label{NablaTheta} For a steady pluriclosed soliton $(M^{2n},g,H,J,f)$, we have
$$\nabla ^B(\theta-df)=\rho_B(\cdot,J\cdot).$$ 
\end{prop}
By the above it is then clear that for BHE manifolds, $\eta, J\eta, V,$ and $JV$ are all Bismut-parallel. From either of the above two propositions, we can also see that BHE manifolds satisfy a \textbf{non-gradient steady soliton equation}, namely
\begin{align}\label{nonGraSSEqnBHE}
    \Ric^B+\nabla^B\theta=0.
\end{align}
\begin{prop}[\cite{RigResultsNonKaCYGeoOn3Fs}Proposition 2.10] \label{BHEtraces}Let $(M^{2n},g,H,J,f)$ be a compact BHE manifold, then 
\begin{enumerate}
    \item $\theta^T=df$, 
    \item $\tr_{\omega^T}F_V=0,\ \tr_{\omega^T}F_{JV}=-4$,
    \item $|V|^2F_V\wedge F_V+|V|^2 F_{JV}\wedge F_{JV}-dd^c\omega^T=0$.
\end{enumerate}
\end{prop}
In the next proposition we state some technical aspects of the T-duality of BHE manifolds. We will use that
    \begin{align*}
        \theta(X)
        &=\mp\tfrac{1}{2}\sum_i H(JX,e_i,Je_i)\mp\tfrac{1}{|V|^2}H(JX,V,JV)\\
        &=\tfrac{1}{2}\sum_id^c\omega(JX,e_i,Je_i)+\tfrac{1}{|V|^2}d^c\omega(JX,V,JV)\\
        &=-\tfrac{1}{2}\sum_id\omega(-X,Je_i,-e_i)+\tfrac{1}{|V|^2}d\omega(X,V,JV)\\
        &=\tfrac{1}{2}\tr_{\omega}d\omega(X).
    \end{align*}

\begin{prop}\label{phi(theta)BHE} Fix a compact BHE manifold $(M^{2n},g,J,H,f)$ such that $e_\mu=AV+BJV$ generates an $S^1$ action and $a,b,A,B\in \R$ are such that $A=\frac{a}{a^2+b^2},\ B=\frac{-b}{a^2+b^2}$. 
Then, for the T-dual pluriclosed soliton $(\tilde M^n,\tilde g,\tilde J,\tilde H,\tilde f)$ taken with respect to $e_\mu$, we have
\begin{enumerate}
    \item $\phi(\theta)=\ttheta+4bg_0\nu+2a(g_0e_{\tmu}^{\mp})$,
    \item {the symmetry for the T-dual} is $ e_{\tmu}=\pm\tfrac{1}{g_0}(A\tilde V-B\tilde J\tilde V)$, and 
    \item $4b=\tr_{\omega^T}F$ and $-4a= \tr_{\omega^T}d\nu.$
\end{enumerate}
\end{prop}
\begin{proof}
We now have that $V=ae_\mu+be_\nu$, where
 and
$|V|^2
=(a^2+b^2)g_0.$
For the corresponding one-form we have
$\eta=\frac{a}{a^2+b^2}\mu+\frac{b}{a^2+b^2}\nu=A\mu-B\nu,$
and similarly
$J\eta=\frac{a}{a^2+b^2}\nu-\frac{b}{a^2+b^2}\mu=B\mu+A\nu.$
Solving for $\mu$ and $\nu$,
\begin{align*}
    \mu&=\frac{1}{A^2+B^2}(A\eta+BJ\eta)=a\eta-bJ\eta,\ 
    \nu=aJ\eta+b\eta.
\end{align*}

With respect to the decomposition 
$\theta=\theta^T+\theta_V\eta+\theta_{JV}J\eta
$,
if $\theta=2|V|^2\eta+df$  \eqref{etaDefn}, then by Proposition
\ref{BHEtraces} $\theta^T=df,\ \theta_V=-\tfrac{|V|^2}{2}\tr_{\omega^T}F_{JV}=2|V|^2,$ and $ \theta_{JV}=\tfrac{|V|^2}{2}\tr_{\omega^T}F_{V}=0$. Thus
\begin{align}
    \theta&=\theta^T+2|V|^2\eta=df-2B|V|^2\nu+2A|V|^2\mu=df+2bg_0\nu+2ag_0\mu,
\end{align}
and 
\begin{align}
    \begin{split}
        \phi(\theta)
        =df+2bg_0\nu+2ag_0e_{\tmu}.
    \end{split}
\end{align}
    We now compute $\ttheta=\tfrac{1}{2}\tr_{\tilde \omega}d\tilde\omega.$
    First notice that as $\omega=|V|^2\eta\wedge J\eta+\omega^T$
    \begin{align*}
    \begin{split}
        H= \mp d^c\omega
        &=\pm(|V|^2F_V\wedge\eta+ |V|^2F_{JV}\wedge J\eta-d^c\omega^T)
    \end{split}
    \end{align*}
    since $F_V$ and $F_{JV}$ are type $(1,1)$ (\cite{RigResultsNonKaCYGeoOn3Fs} Lemma 2.7). Substituting $\eta$ and $J\eta$ for the appropriate linear combination of $\mu$ and $\nu$,
    \begin{align*}
        \begin{split}
        H
        &=\pm g_0(aF_V-bF_{JV})\wedge\mu
        \pm g_0(bF_{V}+aF_{JV})\wedge\nu\mp d^c\omega^T.
    \end{split}
    \end{align*}
    Since 
    $aF_V-bF_{JV}
    =F$ and $bF_V+aF_{JV}
    =d\nu,$
we have
    \begin{align}
        H&=\pm g_0 F\wedge\mu\pm g_0d\nu\wedge\nu\mp d^c\omega^T.
    \end{align}
   By T-duality, $-\tilde F=\pm g_0 F$, so it follows that
$\tilde H= -F\wedge\tmu\pm g_0d\nu\wedge\nu\mp d^c\omega^T=\pm \tilde J^*d\tilde\omega.$ 
Since $(\tilde {J^2})^*d\tilde\omega=-d\tilde\omega$,
    \begin{align*}
        \mp d\tilde\omega&=-\tilde J^*F\wedge \tilde J^*\tmu\pm g_0 \tilde J^*d\nu\wedge\tilde J^*\nu\pm (\tilde JJ)^*d\omega^T.
        \end{align*}
        Since $F$ is $\{V,JV\}$-basic, it is $\{e_\mu,e_\nu\}$-basic. Thus $F$ is $J$-invariant, and similarly for $d\nu$.
        Since $d\omega^T$ is also $\{e_\mu,e_\nu\}$-basic,   $(\tilde J J)^*d\tilde\omega
        =-d\omega^T$. Thus
        \begin{align}
        \mp d\tilde \omega
        =F\wedge\tnu\pm g_0 d\nu\wedge\tilde J^*(\pm\tfrac{1}{g_0}\tnu)\mp d\omega^T=\pm g_0 F\wedge\nu+d\nu\wedge\tmu\mp d\omega^T.
    \end{align}

    So we compute
    \begin{align}
    \begin{split}
        \ttheta=\tfrac{1}{2}\tr_{\tilde\omega}d\tilde\omega
        &=-\tfrac{1}{2}g_0\tr_{\omega^T}(F)\nu\mp\tfrac{1}{2}\tr_{\omega^T} (d\nu)\tmu+\tfrac{1}{2}\tr_{\tilde\omega}d\omega^T\\
        &=\tfrac{b}{2}g_0\tr_{\omega^T}(F_{JV})\nu\mp\tfrac{a}{2}\tr_{\omega^T}(F_{JV})\tmu+\tfrac{1}{2}\tr_{\omega^T}d\omega^T\\
        &=-2bg_0\nu\pm 2a\tmu+df.
         \end{split}
        \end{align}
    In particular
    \begin{align}
    \begin{split}
        \ttheta\mp 2a\tmu+2bg_0\nu&=\phi(\theta)-2ag_0e_{\tmu}-2bg_0\nu.
    \end{split}
    \end{align}
For the canonical vector field $\tilde V$,
    \begin{align}
    \begin{split}
        2\tilde V&=(\ttheta^\sharp-\tilde \nabla\tilde f)=\tilde\nabla f-2be_\nu\pm 2ag_0e_{\tmu}-\tilde \nabla\tilde f=-2be_\nu\pm 2ag_0e_{\tmu}+\tilde\nabla\log g_0=-2be_\nu\pm 2ag_0e_{\tmu},
        \end{split}
    \end{align}
    from which it follows that 
    $$\pm g_0 e_{\tmu}=A\tilde V-B\tilde J\tilde V.$$
    Using Corollary \ref{LeeFormComponents}, we have that 
    \begin{align}
        \theta_j=\nabla_j f=\tfrac{1}{2}\tr_{\omega^T}d^c\omega^T(Je_j)-F(Je_j,e_\nu).
    \end{align}
    Lastly, using Proposition \ref{BHEtraces} and that 
    $aF_V-bF_{JV}=F$ and $bF_V+aF_{JV} =d\nu$, we have
    \begin{align}
        &4b=\tr_{\omega^T}F
        &&-4a= \tr_{\omega^T}d\nu.  
    \end{align}

\end{proof}
So in the above setting, according to the dilaton shift (Proposition \ref{dilatonShift}), the modification of the dual divergence is
\begin{align}
    \begin{split}
        \tilde e= \phi(2\theta)-2d\log g_0
        &=2\ttheta+8bg_0\nu+4a(g_0e_{\tmu}^\mp).
    \end{split}
\end{align}
Taking the projection of $\tilde e$ to $\tilde V_{\pm}$, we have
\begin{align}
    \tilde e_{\pm}&=(2\ttheta+8bg_0\nu+4a(g_0e_{\tmu}^\mp))_{\pm}
    =(\ttheta\pm \ttheta^\sharp +4bg_0\nu\pm 4be_\nu)
    =\pm(\ttheta^\sharp+4be_\nu)^\pm. 
\end{align}
In the BHE setting, $df$ is  transverse (the same argument in \eqref{fIs_Invariant} applies for $e_\nu$-invariance here). 
\begin{thm}\label{TdualBHEisBHE}Let $(M^{2n},g,H,J,f)$ be a compact BHE manifold with $S^1$ symmetry generated by $e_\mu=AV+BJV$ through which we consider the T-dual of $M$. Then the T-dual pluriclosed soliton $(\tilde M^{2n},\tilde g,\tilde H,\tilde J, \tilde f)$ is also a BHE manifold, with potential satisfying $d\tilde f=df$. 
\end{thm}
\begin{proof} We have from Lemma \ref{TdualofSKT} that the T-dual of an SKT structure is SKT. Since $M$ is a pluriclosed soliton with $\rho_B=0$, we have by Lemma \ref{NablaTheta} that $\nabla^B(\theta-df)(X,Y)=0.$ Since $(g,H,J,f)$ satisfy the gradient steady soliton equation and the nongradient steady soliton equation, we have that both 
$$\mc Rc^{\pm}(\G,2\theta)=0,\ \mc Rc^{\pm}(\G,2df)=0,$$
where $J$ is of $\pm$ chirality.
We now T-dualize the above two vanishing identities using the dilaton shift and the T-duality of generalized Ricci tensors (see  Proposition \ref{TdualityOfGenRic}).
We have by the previous Proposition \ref{phi(theta)BHE} that
\begin{align*}
    \phi(2\theta)-2d\log g_0&=\phi(2\theta)=2\ttheta+8bg_0\nu+4ag_0e_{\tmu}^\mp,
\end{align*}
as $g_0$ is constant.
Therefore
\begin{align}\label{genRic1}
    \tilde{\mc R}c^\pm(\tilde \G, 2\ttheta+8bg_0\nu+4ag_0e_{\tmu}^\mp)=0.
\end{align}
Next we have
\begin{align*}
    \phi(2df)-2d\log g_0=2d\tilde f=2df,
\end{align*}
since $df$ is also basic. Therefore
\begin{align}\label{genRic2}
    \tilde{\mc R}c^\pm (\tilde \G, 2d\tilde f)=\tilde{\mc R}c^{\pm}(\tilde \G, 2d f)=0.
\end{align}
Now, let
\begin{align*}
    \tilde \lambda^1_\pm&=\tilde g(\pi (2\ttheta+8bg_0\nu+4ag_0e_{\tmu}^\mp)_{\pm},\cdot)=\tilde g(\pi (\ttheta\pm \ttheta^\sharp+4bg_0\nu\pm 4bg_0\nu^\sharp),\cdot)=\pm (\ttheta+4bg_0\nu)
\end{align*}
and 
\begin{align*}
    \tilde\lambda^2_\pm&=\tilde g(\pi (2df)_\pm,\cdot)=\tilde g(\pi (df\pm \tilde \nabla f),\cdot)=\pm df.
\end{align*}
Thus, by Proposition \ref{GenRicEqn}, we have that lines \eqref{genRic1} and \eqref{genRic2} are exactly
\begin{align}
    \begin{split}
        0&=\tilde \Ric^{B}+\tilde \nabla^{B}(\ttheta+4bg_0\nu),\ \text{and}\\
        0&=\tilde \Ric^{B}+\tilde \nabla^{B}df,
    \end{split}
\end{align}
respectively. Subtracting the above two equations
it follows that $\ttheta+4bg_0\nu-df$ is Bismut-parallel. Notice that $\nu$ itself is $\tilde \nabla^B$-parallel, by Lemma \ref{TdualOfBParallelIsBParallel}. Therefore $\tilde \nabla^{B}(\ttheta-df)=0.$
Since
\begin{align*}
    \tilde \rho_B(\cdot,J\cdot)&=\tilde\nabla^{B} (\ttheta-d\tilde f)=\tilde\nabla^{B} (\ttheta-d f)
\end{align*}
(Proposition \ref{NablaTheta}), this gives the result.
\end{proof}
\begin{rmk}\label{3SymmetriesBHE} In the above theorem, it was useful that we were taking the T-dual with respect to a symmetry which was in the span of the canonical symmetries $V$ and $JV$, which are Bismut-parallel and of constant norm. 
Consider the case of a BHE manifold where $e_\mu,e_\nu\notin\l V,\ JV\r$, namely $M$ has a $T^3$ symmetry generated by $\{V,JV,e_\mu\}$. Then
we have
    \begin{align*}
        \tilde \nabla^B(\ttheta-d\tilde f)&=\tilde\nabla^B[\ttheta_jE^j+\ttheta_{\tmu}\tmu+\ttheta_\nu \nu-df+d\log g_0]\\
        &=\tilde\nabla^B[(\theta_j-\nabla_j(\log g_0))E^j\pm\tfrac{1}{g_0}\theta_\mu\tmu+(-\theta_\nu+\tfrac{1}{2}\tr_{\omega^T}(L_{e_\nu}\omega^T))\nu-df+d\log g_0]\\
        &=\tilde\nabla^B[\theta_jE^j\pm\tfrac{1}{g_0}\theta_\mu\tmu+(-\theta_\nu+\tfrac{1}{2}\tr_{\omega^T}(L_{e_\nu}\omega^T))\nu-df+(\nabla_\nu\log g_0)\nu]\\
        &=\begin{cases}
            \tilde\nabla^B[\theta_jE^j+\tfrac{1}{g_0}\theta_\mu\tmu+ \theta_\nu \nu+ (-2\theta_\nu+\tfrac{1}{2}\tr_{\omega^T}(L_{e_\nu}\omega^T)+(\nabla_\nu\log g_0))\nu-df]&\ +\textbf{ chirality}\\
           \tilde\nabla^B[-\theta_j E^j-\tfrac{1}{g_0}\theta_\mu\tmu-\theta_\nu\nu+ 2\theta_jE^j+(\tfrac{1}{2}\tr_{\omega^T}(L_{e_\nu}\omega^T)+(\nabla_\nu\log g_0))\nu-df] &\ -\textbf{ chirality}
        \end{cases}
    \end{align*}
    On the other hand, if $V$ is orthogonal to $e_\mu$ ($g_0$ not necessarily a constant), $\theta$ is basic, so by Lemma \ref{TdualOfBParallelIsBParallel}, we also have
    \begin{align}\label{parallelOnDual}
        0=\tilde\nabla^B \phi(\theta-df) =\tilde\nabla^B (\theta-df).
    \end{align}
    Taking the T-dual of the vanishing generalized Ricci identities as in the proof of Theorem \ref{TdualBHEisBHE} give the same as \eqref{parallelOnDual}, since $\theta$ and $df$ are basic.
Then we have
\begin{align}\label{whenVorthog}
        \tilde \nabla^B(\ttheta-d\tilde f) &=\begin{cases}
        \tilde\nabla^B[\theta_jE^j+ \theta_\nu \nu+ (-2\theta_\nu+\tfrac{1}{2}\tr_{\omega^T}(L_{e_\nu}\omega^T)+(\nabla_\nu\log g_0))\nu-df]\\
           \tilde\nabla^B[-\theta_j E^j-\theta_\nu\nu+ 2\theta_jE^j+(\tfrac{1}{2}\tr_{\omega^T}(L_{e_\nu}\omega^T)+(\nabla_\nu\log g_0))\nu-df]
        \end{cases}\\
        &=\begin{cases}
        \tilde\nabla^B[(-2\theta_\nu+\tfrac{1}{2}\tr_{\omega^T}(L_{e_\nu}\omega^T)+(\nabla_\nu\log g_0))\nu]\\
           \tilde\nabla^B[ 2\theta_jE^j+(\tfrac{1}{2}\tr_{\omega^T}(L_{e_\nu}\omega^T)+(\nabla_\nu\log g_0))\nu-2df]\end{cases}\nonumber\\
        &=\begin{cases}
        \tilde\nabla^B[(-g_0\tr_{\omega^T}F-\tfrac{1}{2}\tr_{\omega^T}(L_{e_\nu}\omega^T)+(\nabla_\nu\log g_0))\nu]\nonumber\\
           \tilde\nabla^B[2\theta_j E^j+(\tfrac{1}{2}\tr_{\omega^T}(L_{e_\nu}\omega^T)+(\nabla_\nu\log g_0))\nu-2df].\end{cases} \nonumber
    \end{align}
With the positive chirality case of the above computation, set $u:=\tfrac{1}{2}\tr_{\omega^T}(L_{e_\nu}\omega^T)+g_0\tr_{\omega^T}F-\nabla_\nu \log g_0$. Then $V$, which is Bismut-parallel on $\tilde M$ by Lemma \ref{TdualOfBParallelIsBParallel}, is such that
\begin{align}
    V-\tfrac{u}{2g_0}e_\nu=\tilde V.
\end{align}
    We see that $\tfrac{u}{2g_0}e_\nu$ must be Bismut-parallel for $\tilde M$ to be BHE. It also follows that 
    \begin{align*}
        \tilde \nabla^B\tr_{\omega^T}(g_0F+L_{e_\nu}\omega^T)\nu=2\tilde\nabla^B(\nabla_j f-\theta_j)E^j.
    \end{align*}

    Finally, if $V$ is orthogonal to both $e_\mu$ and $e_\nu$, namely is transverse, then
\begin{align}\label{whenVtransv}
\begin{split}
        \tilde \nabla^B(\ttheta-d\tilde f) &= \tilde\nabla^B[\theta_jE^j+ (\tfrac{1}{2}\tr_{\omega^T}(L_{e_\nu}\omega^T)+(\nabla_\nu\log g_0))\nu-df]=\tilde\nabla^B(\tfrac{1}{2}\tr_{\omega^T}(L_{e_\nu}\omega^T)+(\nabla_\nu\log g_0))\nu.
\end{split}
    \end{align} 
\end{rmk}
Using the above remark, we now consider a couple examples of T-dualities where the symmetry is not canonical.
{\begin{ex}\label{NotTdualBHE}
    Consider the diagonal BHE Hopf surface $\simeq S^3\times S^1$ with respect to a rotation on the $S^3$,
    which fixes a great circle on the $S^3$ factor. We perform T-duality on $S^3\times S^1$ with the fixed locus removed.

    We use the setup of the Lie group $SU(2)$, for which the standard metric is isometric to the standard round metric on $S^3$. We have the standard Pauli matrices,
    \begin{align*}
        u_1=\begin{pmatrix}
            0&1\\-1&0
        \end{pmatrix},\ u_2=\begin{pmatrix}
            0&\i\\\i&0
        \end{pmatrix} ,\ 
        u_3=\begin{pmatrix}
            \i&0\\0&-\i
        \end{pmatrix},
    \end{align*}
    which generates the Lie algebra $\mf{su}(2).$ We consider these matrices as the action of $i,j,k$, respectively on a point $p\in SU(2)\simeq S^3$. Namely, at any point $p=x_0+x_1i+x_2j+x_3k\in SU(2)$  where $x_0^2+x_1^2+x_2^2+x_3^2=1$, we have the right invariant frame $\{e_j\}$, and left invariant frame $\{w_j\}$ given by
    \begin{align*}
        &(e_1)_p=i\cdot p=-x_1+x_0 i-x_3 j+ x_2 k
        &&(w_1)_p=p\cdot i=-x_1+x_0 i+x_3 j- x_2 k\\ 
        &(e_2)_p=j\cdot p=-x_2+x_3i+x_0j-x_1k
        &&(w_2)_p=p\cdot j=-x_2-x_3 i+x_0 j+x_1 k\\
        &(e_3)_p=k\cdot p=-x_3-x_2 i+x_1 j+x_0 k,
        &&(w_3)_p=p\cdot k=-x_3+x_2 i-x_1 j+x_0 k
    \end{align*}
    (these expressions for the left/right-invariant frames also provide their decompositions in terms of the standard coordinate basis $\{\tfrac{\del}{\del x_j}\}$ on $\R^4$). 
     Then the following vector field
    $$(e_\mu)_p:=\tfrac{1}{2}(k\cdot p+p\cdot k)=\tfrac{1}{2}((e_3)_p+(w_3)_p),$$
    generates a rotation action vanishing along the great circle $x_1^2+x_2^2=1$. This will be the symmetry through which we perform T-duality. From now on we suppress the point-wise notation. 
    In terms of the left-invariant frame, we may write 
    $$e_3=a_1w_1+a_2w_2+a_3w_3,$$
    where
    \begin{align}\label{aiFunctions}
        a_1=\l e_3,w_1\r=2(x_1x_3-x_0x_2),\ a_2=\l e_3,w_2\r=2(x_0x_1+x_2x_3),\ a_3=\l e_3,w_3\r=x_0^2+x_3^2-x_1^2-x_2^2.
    \end{align}
    Notice that $a_1^2+a_2^2+a_3^2=1.$
    We also record that, for $W^k$ the metric duals to $w_k$,
    \begin{align}\label{SU2StructEqns}
        &[w_1,w_2]=2w_3
        &&[w_1,w_3]=-2w_2
        &&&[w_2,w_3]=2w_1\nonumber\\
        & dW^1=-2 W^2\wedge W^3
        && dW^2=2 W^1\wedge W^3
        &&& dW^3=-2W^1\wedge W^2\nonumber\\
        & w_1(a_1)=0 && w_1(a_2)=2a_3 &&& w_1(a_3)=-2a_2\\
        &w_2(a_1)=-2a_3 && w_2(a_2)=0 &&& w_2(a_3)=2a_1\nonumber\\
        &w_3(a_1)=2a_2 && w_3(a_2)= -2a_1 &&& w_3(a_3)=0.\nonumber
    \end{align}
    To consider the T-dual of the Hopf surface with respect to this action generated by $e_\mu$, we need the data
    \begin{align*}
        &e_\mu=\tfrac{1}{2}(a_1w_1+a_2w_2+(1+a_3)w_3)
        &&g=g_{S^3}\oplus g_{S^1}=W^1\odot W^1+W^2\odot W^2+W^3\odot W^3+\eta\odot\eta\\
        &\mu
        =\tfrac{a_1}{2h}W^1+\tfrac{a_2}{2h}W^2+W^3
        &&h:=g(e_\mu,e_\mu)=\tfrac{1}{4}(a_1^2+a_2^2+(1+a_3)^2)=\tfrac{(1+a_3)}{2}\\ 
        &H=- 2dV_{g_S^3}=-2W^1\wedge W^2\wedge W^3,
    \end{align*}
    where we take $V$ to be the generator of the trivial $S^1$ fiber with metric dual $\eta$ (notice $d\eta=0$).
    We record also that
    \begin{align*}
        d\mu 
        &=d[\tfrac{a_1}{2h}]\wedge W^1+\tfrac{a_1}{2h}dW^1+d[\tfrac{a_2}{2h}]\wedge W^2+\tfrac{a_2}{2h}dW^2+dW^3=0,\\
    i_{e_\mu }H&=-a_1W^2\wedge W^3+a_2W^1\wedge W^3-2hW^1\wedge W^2=-\tilde F,\\
        i_{e_\mu}H\wedge\mu&=-(\tfrac{a_1^2}{2h}+\tfrac{a_2^2}{2h}+2h)W^1\wedge W^2\wedge W^3=-2W^1\wedge W^2\wedge W^3,
    \end{align*}
    and so
    $\hat H=H-ie_\mu H\wedge\mu=0.$
    It follows that 
        $$\tilde H=-d\mu\wedge\tmu=0.$$
    The Hopf surface $M$ is Bismut-Ricci flat, with
    \begin{align*}
        \Ric^B=0.
    \end{align*}
    For the standard BHE structure $J$ on $M$ defined by 
    $Jw_1=w_2,\ Jw_3=V$, we have that
  $V=-\tfrac{1}{2}\theta^\sharp$ is a canonical Bismut-parallel vector field on $M$. Notice that $L_{e_\mu}J=0$, so by Proposition \ref{TdualofSKT}, $\tilde J$ is SKT.
  
    We note that $M$ is self dual when the T-dual is taken along any Hopf fibration, as $S^3$ is T-dual to itself along any Hopf symmetry, see \cite{GCGandTDual} Example 2.3). However, taking the T-dual of the above vanishing equation with respect to $e_\mu$ gives us the corresponding vanishing equation on $\tilde M$:
     \begin{align*}
         \tilde {\mc Rc}^+=0\iff \tilde \Ric-\tfrac{1}{4}\tilde H^2-\tfrac{1}{2}d^*\tilde H-\tilde \nabla^{B,+}d\log h=
          \tilde \Ric-\tilde \nabla^{B,+}d\log h&=0,
     \end{align*}
     so the T-dual is not Bismut-Ricci flat. As $V$ is orthogonal in this case to $e_\mu$, we check whether the T-dual remains BHE by testing if the vector field $\tfrac{u}{2h}e_\nu$
    is Bismut-parallel on $\tilde M$, as per the discussion in Remark \ref{3SymmetriesBHE} (line \eqref{whenVorthog}). Here we have that
    \begin{align*}
        e_\nu=Je_\mu&
        =\tfrac{a_1}{2}w_2-\tfrac{a_2}{2}w_1+\tfrac{(1+a_3)}{2}V,\qquad  
        \nu
        =\tfrac{a_1}{2h}W^2-\tfrac{a_2}{2h}W^1+\eta,
    \end{align*} 
    and
    $u=\tfrac{1}{2}\tr_{\omega^T}(L_{e_\nu}\omega^T)+h\tr_{\omega^T}F-\nabla_\nu \log h$. For $\omega=W^1\wedge W^2+W^3\wedge \eta$ we have
    \begin{align}\label{trLieDerivTerm}
        \tfrac{1}{2}\tr_{\omega^T}(L_{e_\nu}\omega^T)=\tfrac{1}{2}\tr_{\omega}L_{e_\nu}\omega-\tfrac{1}{2}\tr_{\omega}L_{e_\nu}(h\mu\wedge\nu)-\tfrac{1}{h}L_{e_\nu}\omega(e_\mu,e_\nu)+\tfrac{1}{h}L_{e_\nu}(h\mu\wedge\nu)(e_\mu,e_\nu).
    \end{align}
    To compute the above we use
    \begin{align*}
        &[e_\nu,w_1]=-a_1w_3+a_3w_1+a_2V &&[e_\nu,w_2]=a_3w_2-a_2w_3-a_1V
        &&&[e_\nu,w_3]= [e_\nu,V]=0,
    \end{align*}  
    which gives
\begin{align}\label{LieDerivmuWedgenu}
        &L_{e_\nu}(W^1\wedge W^2)
        =-2a_3 W^1\wedge W^2
        &&{L_{e_\nu}(W^3\wedge\eta)}= a_2 W^1\wedge W^3-a_1 W^2\wedge W^3+a_1W^1\wedge\eta+a_2W^2\wedge \eta\nonumber\\
        &L_{e_\nu}(W^1\wedge\eta)=a_1 W^1\wedge W^2-a_3
        W^1\wedge\eta
        &&L_{e_\nu}(W^2\wedge\eta)=a_2W^1\wedge W^2
        -a_3W^2\wedge\eta\nonumber\\
        &L_{e_\nu}(W^2\wedge W^3)=-a_1W^1\wedge W^2-a_3 W^2\wedge W^3
        &&L_{e_\nu}(W^1\wedge W^3)=a_2 W^1\wedge W^2-a_3 W^1\wedge W^3.\nonumber
    \end{align}
    It then follows that $ \tfrac{1}{2}\tr_{\omega}L_{e_\nu}\omega=-2a_3$ and
    \begin{align*}
        L_{e_\nu}\omega(e_\mu,e_\nu)&=[-2a_3 W^1\wedge W^2+a_2 W^1\wedge W^3-a_1W^2\wedge W^3+a_1W^1\wedge\eta+a_2W^2\wedge\eta](e_\mu,e_\nu)\\
        &=-2a_3(\tfrac{1-a_3^2}{4})+a_2(\tfrac{(1+a_3)a_2}{4})-a_1(-\tfrac{(1+a_3)a_1}{4})+a_1(\tfrac{a_1(1+a_3)}{4})+a_2(\tfrac{a_2(1+a_3)}{4})\\
    &=h-a_3h.
    \end{align*}
    Additionally, since
    $
        \mu\wedge\nu=\tfrac{1-a_3^2}{4h^2}W^1\wedge W^2+\tfrac{a_1}{2h}W^1\wedge\eta+\tfrac{a_2}{2h}W^2\wedge\eta-\tfrac{a_1}{2h}W^2\wedge W^3+\tfrac{a_2}{2h}W^1\wedge W^3+W^3\wedge\eta,
    $
    we have
    \begin{align*}
       \tfrac{1}{2} \tr_{\omega}L_{e_\nu}(h\mu\wedge\nu)
       &= \tfrac{1}{2} \tr_{\omega}L_{e_\nu}[\tfrac{1-a_3}{2}W^1\wedge W^2+\tfrac{a_1}{2}W^1\wedge\eta+\tfrac{a_2}{2}W^2\wedge\eta-\tfrac{a_1}{2}W^2\wedge W^3+\tfrac{a_2}{2}W^1\wedge W^3+(\tfrac{1+a_3}{2})W^3\wedge\eta]\\
        &= \tfrac{1}{2} \tr_{\omega}[e_\nu(\tfrac{1-a_3}{2})W^1\wedge W^2+(\tfrac{1-a_3}{2})(-2a_3W^1\wedge W^2)]\\
        &\ \ \ + \tfrac{1}{2} \tr_{\omega}[\tfrac{a_1}{2}(a_1 W^1\wedge W^2)+\tfrac{a_2}{2}(a_2W^1\wedge W^2)-\tfrac{a_1}{2}(-a_1 W^1\wedge W^2)+\tfrac{a_2}{2}(a_2 W^1\wedge W^2)]\\
        &\ \ \ +\tfrac{1}{2}\tr_{\omega}[e_\nu(\tfrac{1+a_3}{2})W^3\wedge\eta]\\
        &=
        -2a_3(\tfrac{1-a_3}{2})
        +\tfrac{a_1^2}{2}
        +\tfrac{a_2^2}{2}
        +\tfrac{a_1^2}{2}
        +\tfrac{a_2^2}{2}\\
        &=1-a_3,
    \end{align*}
    and 
    \begin{align*}
        \tfrac{1}{h}L_{e_\nu}(h\mu\wedge\nu)(e_\mu,e_\nu)
        &=\tfrac{1}{h}[e_\nu(\tfrac{1-a_3}{2})W^1\wedge W^2+\tfrac{1-a_3}{2}(-2a_3 W^1\wedge W^2)](e_\mu,e_\nu)\\
        &\ \ \ +\tfrac{1}{h}[e_\nu(\tfrac{a_1}{2})W^1\wedge\eta+\tfrac{a_1}{2}(a_1 W^1\wedge W^2-a_3
        W^1\wedge\eta)](e_\mu,e_\nu)\\
        &\ \ \ +\tfrac{1}{h}[e_\nu(\tfrac{a_2}{2})W^2\wedge\eta+\tfrac{a_2}{2}(a_2W^1\wedge W^2
        -a_3W^2\wedge\eta)](e_\mu,e_\nu)\\
        &\ \ \ -\tfrac{1}{h}[e_\nu(\tfrac{a_1}{2})W^2\wedge W^3+\tfrac{a_1}{2}(-a_1W^1\wedge W^2-a_3 W^2\wedge W^3)](e_\mu,e_\nu)\\
        &\ \ \ + \tfrac{1}{h}[e_\nu(\tfrac{a_2}{2})W^1\wedge W^3+\tfrac{a_2}{2}(a_2 W^1\wedge W^2-a_3 W^1\wedge W^3)](e_\mu,e_\nu)\\
        &\ \ \ +\tfrac{1}{h}[e_\nu(\tfrac{1+a_3}{2})W^3\wedge\eta+ h(a_2 W^1\wedge W^3-a_1 W^2\wedge W^3+a_1W^1\wedge\eta+a_2W^2\wedge \eta)](e_\mu,e_\nu)\\
        &=\tfrac{1}{h}[e_\nu(\tfrac{1-a_3}{2})+1-a_3]W^1\wedge W^2(e_\mu,e_\nu)
        +\tfrac{1}{h}[e_\nu(\tfrac{a_2}{2})+\tfrac{a_2}{2}]W^1\wedge W^3(e_\mu,e_\nu)\\
        &\ \ \ +\tfrac{1}{h}[-e_\nu(\tfrac{a_1}{2})-\tfrac{a_1}{2}]W^2\wedge W^3(e_\mu,e_\nu)
       +\tfrac{1}{h}[e_\nu(\tfrac{a_1}{2})+\tfrac{a_1}{2}]W^1\wedge \eta(e_\mu,e_\nu)\\
        &\ \ \ + \tfrac{1}{h}[e_\nu(\tfrac{1+a_3}{2})]W^3\wedge\eta(e_\mu,e_\nu)
    +\tfrac{1}{h}[e_\nu(\tfrac{a_2}{2})+\tfrac{a_2}{2}]W^2\wedge\eta(e_\mu,e_\nu)\\
    &=\tfrac{1}{h}[e_\nu(\tfrac{1-a_3}{2})+1-a_3](\tfrac{1-a_3^2}{4})
        +\tfrac{1}{h}[e_\nu(\tfrac{a_2}{2})+\tfrac{a_2}{2}](\tfrac{(1+a_3)a_2}{4})\\
        &\ \ \ +\tfrac{1}{h}[-e_\nu(\tfrac{a_1}{2})-\tfrac{a_1}{2}](-\tfrac{(1+a_3)a_1}{4})
       +\tfrac{1}{h}[e_\nu(\tfrac{a_1}{2})+\tfrac{a_1}{2}](\tfrac{a_1(1+a_3)}{4})\\
        &\ \ \ + \tfrac{1}{h}[e_\nu(\tfrac{1+a_3}{2})](\tfrac{(1+a_3)^2}{4})
    +\tfrac{1}{h}[e_\nu(\tfrac{a_2}{2})+\tfrac{a_2}{2}](\tfrac{a_2(1+a_3)}{4}).
        \end{align*}
    Since $(1-a_3)^2+2a_2^2+2a_1^2+(1+a_3)^2=4$, we can further simplify this to
        \begin{align}
        \tfrac{1}{h}&L_{e_\nu}(h\mu\wedge\nu)(e_\mu,e_\nu)=\tfrac{1}{4}[2(1-a_3)^2+2a_1^2+2a_2^2]=1-a_3.
        \end{align}
    It follows, using expression \eqref{trLieDerivTerm}, that
    \begin{align}
    \begin{split}
        \tfrac{1}{2}\tr_{\omega^T}L_{e_\nu}\omega^T
        &=-2a_3-1+a_3-1+a_3+1-a_3=-(1+a_3).
    \end{split}
    \end{align}
    Lastly we have 
    \begin{align*}
        \tr_{\omega^T}F&=0,\ 
        \nabla_{\nu}\log h
        =\tfrac{1}{4h}((a_1w_2-a_2w_1+(1+a_3)V)(a_3)
        =\tfrac{1-a_3^2}{(1+a_3)}=1-a_3,
    \end{align*}
        so 
    \begin{align*}
        u&=\tfrac{1}{2}\tr_{\omega^T}(L_{e_\nu}\omega^T)+h\tr_{\omega^T}F-\nabla_\nu \log h=-1-a_3+0-1+a_3=-2.
    \end{align*}
As $\tfrac{u}{2h}e_\nu=-\tfrac{2}{(1+a_3)}e_\nu$ is not Bismut-parallel on $M$, it is not Bismut-parallel on $\tilde M$, by Lemma \ref{TdualOfBParallelIsBParallel}. So $\tilde M$ is not BHE.
\end{ex}
}

{\begin{ex}\label{RInvTdualBHE}
    We consider the T-dual of 
    the diagonal Hopf surface $\simeq S^3\times S^1$ with respect to a right invariant action on the $S^3$ factor,
    which has no fixed points. We take right invariant frame $\{e_i\}$ and left invariant frame $\{w_i\}$ as in the previous example.
     We take the following vector field
    $$(e_\mu)_p:=(e_1)_p$$
     to be the symmetry through which we perform T-duality. For the same standard BHE structure as in the previous example, we note that $L_{e_1}J=0$, so the T-dual $\tilde J$ is also SKT by Proposition \ref{TdualofSKT}. From now on we suppress the point-wise notation. 
    In terms of the left-invariant frame, we may write 
    \begin{align*}
e_1=a_1w_1+a_2w_2+a_3w_3,
    \end{align*}
    where the $a_i$ defined similarly as in \eqref{aiFunctions}.
    The structure equations are also presented in the previous example, see \eqref{SU2StructEqns}.
    We consider the T-dual of this Hopf surface with respect to the action generated by $e_\mu$ and the data
    \begin{align*}
        &e_\mu=a_1w_1+a_2w_2+a_3w_3
        &&g=g_{S^3}\oplus g_{S^1}=W^1\odot W^1+W^2\odot W^2+W^3\odot W^3+\eta\odot\eta\\
        &\mu=a_1W^1+a_2W^2+a_3W^3
        &&h:=g(e_\mu,e_\mu)=1\\
        &H= -2dV_{g_S^3}=-2W^1\wedge W^2\wedge W^3.
    \end{align*}
    Here $V$ is the generator of the trivial $S^1$ fiber with metric dual $\eta$, and $d\eta=0$.
    We record also that,
    \begin{align*}
        d\mu 
        &=2a_3 W^1\wedge W^2-2a_2 W^1\wedge W^3+2a_1 W^2\wedge W^3\\
    i_{e_\mu }H&=-\tilde F=-d\tmu=-2a_3 W^1\wedge W^2+2a_2 W^1\wedge W^3-2a_1 W^2\wedge W^3=-F\\
    d\mu\wedge \mu
&=2W^1\wedge W^2\wedge W^3
    \end{align*}
    and so
    $\hat H=H-i_{e_\mu} H\wedge\mu=H+d\mu\wedge\mu=0.$
    It then follows that 
    \begin{align*}
        \tilde H=-d\mu\wedge\tmu,\ H
        =-d\mu\wedge\mu
    \end{align*}
    Notice that $M$ is self dual when the T-dual is taken along any Hopf fibration ( Similarly $S^3$ is T-dual to itself along this symmetry, see \cite{GCGandTDual} Example 2.3). Taking the T-dual of the Bismut Ricci flat equation $\Ric^B=0$ on $M$ gives the corresponding vanishing equation on $\tilde M$:
     \begin{align*}
         \tilde {\mc Rc}^+=0\iff \tilde \Ric-\tfrac{1}{4}\tilde H^2=0.
     \end{align*}
    To check whether the T-dual remains BHE, we must check whether the vector field
    $\tilde V=V-\tfrac{u}{2}e_\nu$
    is Bismut-parallel on $\tilde M$, as per the discussion in Remark \ref{3SymmetriesBHE}. Here we have that
    \begin{align*}
        e_\nu=Je_\mu
        =a_1w_2-a_2w_1+a_3V,\qquad \nu=a_1W^2-a_2W^1+a_3\eta
    \end{align*}
    Recall that
    $u=\tfrac{1}{2}\tr_{\omega^T}(L_{e_\nu}\omega^T)+h\tr_{\omega^T}F-\nabla_\nu \log h$,
    where for $\omega=W^1\wedge W^2+W^3\wedge \eta$,
    \begin{align*}
        \tfrac{1}{2}\tr_{\omega^T}(L_{e_\nu}\omega^T)=\tfrac{1}{2}\tr_{\omega}L_{e_\nu}\omega-\tfrac{1}{2}\tr_{\omega}L_{e_\nu}(\mu\wedge\nu)-L_{e_\nu}\omega(e_\mu,e_\nu)+L_{e_\nu}(\mu\wedge\nu)(e_\mu,e_\nu).
    \end{align*}
    To compute the above we use
    \begin{align*}
        &[e_\nu,w_1]=-2a_1w_3+2a_3w_1+2a_2V
        &&[e_\nu,w_2]=2a_3w_2-2a_2w_3-2a_1V
        &&&[e_\nu,w_3]=[e_\nu,V]=0
    \end{align*}  
    which gives
\begin{align*}\label{LieDerivmuWedgenu}
        &L_{e_\nu}(W^1\wedge W^2)
        =-4a_3 W^1\wedge W^2
        &&{L_{e_\nu}(W^3\wedge\eta)}= 2a_2 W^1\wedge W^3-2a_1 W^2\wedge W^3+2a_1W^1\wedge\eta+2a_2W^2\wedge \eta\nonumber\\
        &L_{e_\nu}(W^1\wedge\eta)=2a_1 W^1\wedge W^2-2a_3
        W^1\wedge\eta
        &&{L_{e_\nu}(W^2\wedge\eta)}=2a_2W^1\wedge W^2
        -2a_3W^2\wedge\eta\\
        &L_{e_\nu}(W^2\wedge W^3)=-2a_1W^1\wedge W^2-2a_3 W^2\wedge W^3
        &&L_{e_\nu}(W^1\wedge W^3)=2a_2 W^1\wedge W^2-2a_3W^1\wedge W^3.\nonumber
    \end{align*}
    Sparing the computational details for this example, it then follows that
    \begin{align}
    \begin{split}
        \tfrac{1}{2}\tr_{\omega}L_{e_\nu}\omega&=-4a_3,\ 
        L_{e_\nu}\omega(e_\mu,e_\nu)
        =0.
        \end{split}
    \end{align}
    Additionally, since
    \begin{align*}
        \mu\wedge\nu&=(a_1^2+a_2^2)W^1\wedge W^2+a_1a_3W^1\wedge\eta
        +{a_2a_3}W^2\wedge\eta
        -{a_1a_3}W^2\wedge W^3
        +{a_2a_3}W^1\wedge W^3
        +{a_3^2}W^3\wedge\eta,
    \end{align*}
    we have
    \begin{align}
    \begin{split}
       \tfrac{1}{2} \tr_{\omega}L_{e_\nu}(\mu\wedge\nu)
        &=0,\ 
        L_{e_\nu}(\mu\wedge\nu)(e_\mu,e_\nu)
        =0.
        \end{split}
        \end{align}
    Thus,
    \begin{align}
        \tfrac{1}{2}\tr_{\omega^T}L_{e_\nu}\omega^T&=
        \tfrac{1}{2}\tr_{\omega}L_{e_\nu}\omega
        -\tfrac{1}{2}\tr_{\omega}L_{e_\nu}(\mu\wedge\nu)
        -L_{e_\nu}\omega(e_\mu,e_\nu)
        +L_{e_\nu}(\mu\wedge\nu)(e_\mu,e_\nu)=-4a_3.
    \end{align}
    Lastly we have 
    \begin{align*}
        \tr_{\omega^T}F&=2F(w_1,w_2)
    =2[2a_3 W^1\wedge W^2-2a_2 W^1\wedge W^3+2a_1 W^2\wedge W^3](w_1,w_2)=4a_3,
    \end{align*}
{and since the length of the fiber $h\equiv 1,$ in total we have from Remark \ref{3SymmetriesBHE} (line \eqref{whenVorthog}) that}
    \begin{align*}
        \tilde\nabla^B\ttheta&=\tilde\nabla^B(-\tr_{\omega^T}F-\tfrac{1}{2}\tr_{\omega^T}(L_{e_\nu}\omega^T))\nu
        =\tilde\nabla^B(-4a_3+4a_3)\nu=0,
    \end{align*}
    so $(\tilde M,\tilde g,\tilde J)$ is BHE.
\end{ex}}

\subsection{Strong hyper\Ka manifolds with torsion}
A manifold which is \textbf{strong hyper-\Ka with torsion (strong HKT)} is a manifold $(M^{4n},I,J,K,g)$ satisfying all of the following
    \begin{enumerate}
        \item\label{SHKTcompat} The complex structures $I,J,K$ are complex structures all compatible with $g$, satisfying a quaternionic relationship between the three complex structures:
        \begin{align}\label{HHermit}
            IJ=K=-JI.
        \end{align}
        This is called the \textbf{hyper-Hermitian} condition.
        \item\label{SHKThypherm} The complex structures $I,J,K$ all have the same, totally skew, Bismut torsion $H=-d^c_L\omega_L$ which satisfies $\nabla^B_I=\nabla^B_J=\nabla^B_K=:\nabla^B$, and $\nabla^BL=0$ for $L=I,J,K$.
        This plus the hyper-Hermitian condition is called the \textbf{hyper-\Ka with torsion} condition.
        \item\label{SHKTpc} The `strong' means that the shared Bismut torsion $H=-d^c_L\omega_L$ is closed. This is the \textbf{pluriclosed condition}.
    \end{enumerate}  
It is shown in \cite{FusiGentili} that the Lee forms for each of the complex structures all agree for compact strong HKT structures. It is also shown in \cite{StructOfCpctStrongHKT} that for each $L=I,J,K$, the $V_L=\tfrac{1}{2}(\theta^\sharp-\nabla f_L)$ all agree, so we set $V:=V_L$. As the complex structures are parallel, the canonical symmetries are $\{V,IV,JV,KV\}$, where $V=\tfrac{1}{2}(\theta^\sharp-\nabla f)$. A strong HKT structure is known as $(4,1)/(1,4)$ Hermitian geometry, which coincides with the $(4,1)/(1,4)$ supersymmetric sigma model. In particular, $I,J,K$ are SKT structures which are either all  positive chirality, or all negative chirality. {For a strong HKT manifold, the parallelism of the three complex structures implies the holonomy is contained in the symplectic group $\text{Sp}(n)\subset SU(2n)$ (\cite{Wakakuwa1958, HowePapadopoulos}). In particular, each $I,J,K$, paired with $g$ is also BHE.}

Notice that in Example \ref{RInvTdualBHE}, $e_1$ is tri-holomorphic for the standard strong HKT structure which extends from the BHE structure $J$ ($Iw_1=V,\ Iw_2=w_3,\ Kw_3=w_1,\ Kw_2=V, JI=K$). We now show rigorously the observation made in \cite{Opfermann}, that strong HKT geometry is preserved through a symmetry which preserves each of the complex structures.
\begin{thm}\label{TdualOfsHKTissHKT}
        Let $(M^{4n},g,H,I,J,K)$ be an invariant strong HKT manifold with $S^1$ symmetry generated by a triholomorphic Killing field. Then the T-dual $(\tilde M^{4n},\tilde g,\tilde H,\tilde I,\tilde J,\tilde K)$ is also invariant strong HKT.
\end{thm}
\begin{proof}
By Proposition \ref{TdualofSKT}, for each $L=I,J,K,$ $(\tilde M^{4n},\tilde g,\tilde H, \tilde L)$ is also SKT, with torsion $H_{\tilde L}=\mp d^c_{\tilde L} \omega_{\tilde L}$. In particular, each $\tilde L$ is parallel with respect to the Bismut connection corresponding to torsion $\mp d^c_{\tilde L}\omega_{\tilde L}$: $\nabla_{\tilde L}^B\tilde L=0.$ Since $\mp d^c_I\omega_I=\mp d^c_J\omega_J=\mp d^c_K\omega_K=H$ is the torsion for the connection which preserves the $I,J,K$, then the T-dual data is such that $H_{\tilde I}=H_{\tilde J}=H_{\tilde K}=:\tilde H$. This gives the torsion for the connection which preserves each of the $\tilde I,\tilde J, \tilde K$.
       We can also confirm the quaternionic relation using the map $\psi_{\pm}$ defined in Remark \ref{psiDef}: for each $L=I,J,K,$
    \begin{align*}
        \tilde L&=\psi_{\pm}L\psi_\pm^{-1}.
    \end{align*}
    Therefore, 
    \begin{align*}
        \tilde I\tilde J
        =\psi_\pm IJ\psi_\pm^{-1}
        =\psi_\pm K\psi_\pm^{-1}
        =\tilde K,
    \end{align*}
    and similarly $-\tilde J\tilde I=\tilde K$.
\end{proof}
\section{T-duality of strong torsion $SU(3),\ G_2,$ and $\Spin(7)$ structures}\label{SecGRSBllGeneral}
In light of the previous sections we make the following observations. We first remark that a GRS $(M^n,g,H)$ with Bismut-parallel vector field $e_\mu$ of constant norm $g_0$ for the Bismut connection $\nabla^B=\nabla+\tfrac{1}{2}g^{-1}H$ is so that $H=g_0CS(\mu)+\hat H$ for some basic $\hat H$ \cite{KennonStreets}, where $CS(\mu)=F\wedge\mu$ is the Chern-Simons three form. By T-duality, we additionally have $\tilde F=-g_0 F$. From Lemma \ref{fundVectsBParallel}, we see that $e_{\tmu}$ is also Bismut-parallel for connection with torsion $\tilde H=\tfrac{1}{g_0}CS(\tmu)+\hat H$. So we immediately have the following:
\begin{thm}
Let $(M^n,g,H)$ be a GRS with Bismut-parallel vector field $e_\mu$ generating an $S^1$ action, with constant norm $g_0\equiv 1$. then $M$ is self T-dual along the symmetry $e_\mu$.    
\end{thm}
If we allow for non-parallel symmetries and for $g_0$ to be nonconstant, we still have that special structures are preserved via a T-duality transformation along {an $S^1$} symmetry for dimensions $6,7,$ and $8$, which we show in the next three subsections. For relevant background on strong torsion $SU(3)$ structures, strong torsion $G_2$ structures, and strong torsion $\Spin(7)$ structures, see \cite{KennonStreets, FinoFowdar}.
We now remark on a couple of technical identities which will be used in this section
\begin{rmk}\label{TechnicalIdentitiesForSect7}
    Let $(M,g,H)$ be a smooth manifold with $S^1$ action. 
    \begin{enumerate}
        \item\label{ConnectionsTduality} Letting $\Phi$ be the Courant isomorphism, we have for invariant $X,Y,Z,W$ that \cite{genRicFlow,GCGandTDual},
    \begin{align*}
        g(\nabla^B_XY,Z)=\l[X^-,Y^+]_H,Z^+\r=\l \Phi[X^-,Y^+]_{H},\Phi(Z^+)\r&=\l [\Phi(X^-),\Phi(Y^+)]_{\tilde H},\Phi(Z^+)\r\\
        &=\l [\psi_-(X)^-,\psi_+(Y)^+]_{\tilde H},\psi_+(Z)^+\r\\
        &=\tilde g(\tilde \nabla^B_{(\psi_-(X))}(\psi_+Y),\psi_+ Z),
    \end{align*}
    where $\psi_\pm$ are as defined in Remark \ref{psiDef}.
    On the other hand
    \begin{align*}
        g(\nabla^B_XY,Z)=\l (\nabla^B_XY)^+,(Z)^+\r=\l \Phi(\nabla^B_XY)^+,\Phi(Z)^+\r=\l (\psi_+(\nabla^B_XY))^+,(\psi_+Z)^+\r=\tilde g(\psi_+(\nabla^B_XY),\psi_+Z).
    \end{align*}
  \item  For invariant $\alpha\in \wedge^k$, breaking into $\mu$ and basic components,  we can check that
  \begin{align}\label{starsTausAndActions1}
      *((e_{\tmu}^+)\cdot\tau(\alpha))=(e_{\tmu}^+)\cdot\tau(*\alpha).
  \end{align}
  Next, we note also that for invariant $\beta\in \wedge^l(T^*)$,
  \begin{align*}
      (e_{\tmu}^+)\cdot\tau(\alpha\wedge\beta)=((e_{\tmu}^+)\cdot\tau(\alpha))\wedge((e_{\tmu}^+)\cdot\tau(\beta)).
  \end{align*}
  thus, for $\beta\in \wedge^l$,
  \begin{align}\label{starsTausAndActions2}
      *((e_{\tmu}^+)\cdot\tau(\alpha))\wedge((e_{\tmu}^+)\cdot\tau(\beta))
      &=(e_{\tmu}^+)\cdot\tau(*\alpha)\wedge(e_{\tmu}^+)\cdot\tau(\beta)=(e_{\tmu}^+)\cdot\tau(*\alpha\wedge\beta).
  \end{align}
  \end{enumerate}
\end{rmk}
\subsection{Strong torsion $SU(3)$ structures}\label{STSU3}
An $SU(3)$ structure on $M^6$ is a pair $(\omega,\Omega^+)$, $\omega\in \wedge^2$, $\Omega^+\in \wedge^3$ which can be pointwise identified with the following forms on $\R^6$:
\begin{align}\label{SU3Structs}
    &\omega_0=e^{12}+e^{34}+e^{56},\ &&\Omega^+=e^{135}-e^{146}-e^{236}-e^{245}.
\end{align}
Induced from this structure is the Riemannian metric $g_\omega$ defined by 
\begin{align}
   \tfrac{1}{6} g_{\omega}(X,Y)\omega^3=-\tfrac{1}{2}(i_{X}\omega)\wedge (i_Y\Omega^+)\wedge\Omega^+,
\end{align}
and an almost complex structure $J_\omega.$  When $(g,J_\omega)$ has a skew-symmetric torsion preserving it,
such torsion 3-form is unique and of the form
\begin{align*}
    H_\omega=-d^c\omega+N,
\end{align*}
where $N=N_{J_\omega}$ is the totally skew Nijenhuis tensor of the almost complex stucture $J_\omega$ \cite{FriedrichIvanov}. We assume further in this section that the Bismut connection with torsion $H_\omega$ preserves $\Omega^\pm$. Equivalent conditions for these requirements is given in \cite{IvanovIvanov}. Such an $SU(3)$ structure has strong torsion if $dH_\omega=0.$ A compact strong torsion $SU(3)$ structure satisfies the following non-gradient GRS equation:
\begin{align}
    \Ric^B+\nabla^B\theta_\omega=0
\end{align}
(\cite{IvanovStanchev2}).
For a strong torsion $SU(3)$ structure, we have torsion forms $\sigma_i,\nu_i,\pi_i$ where (\cite{ChiossiSalamon})
\begin{align}\label{torsionFormsSU3}
    \begin{split}
        d\omega&=-\tfrac{3}{2}\sigma_0\Omega^++\tfrac{3}{2}\pi_0\Omega^-+\nu_1\wedge\omega+\nu_3\\
        d\Omega^+&=\pi_0\omega^2+\pi_1\Omega^+-\pi_2\wedge\omega\\
        d\Omega^-&=\sigma_0\omega^2+(J\pi_1)\wedge\Omega^+-\sigma_2\wedge\omega.
    \end{split}
\end{align}
Here we have $*=*_{g_\omega}$, and $\Omega^-=*\Omega^+$.  In this case, the Lee form is $\theta_\omega=2\nu_1$. For the remainder of this subsection we consider strong torsion $SU(3)$ structures with $S^1$ symmetry generated by $e_\mu$, and also set $e_\nu=J_\omega e_\mu$. We express $\omega$ and $\Omega^+$ pointwise in terms of the  directions $e_\mu$ and $e_\nu$ via
\begin{align}\label{SU3InTermsOfSym}
    &\omega=g_0\mu\wedge\nu+ e^{34}+e^{56}=g_0\mu\wedge\nu+ \omega^T,\ &&\Omega^+=\sqrt{g_0}\mu\wedge(e^{35}-e^{46})-\sqrt{g_0}\nu\wedge({e^{36}+e^{45}}),
\end{align}
where we identify $\tfrac{1}{\sqrt{g_0}}e_\mu$ with $e_1$ and $\tfrac{1}{\sqrt{g_0}}e_\nu$ with $e_2$, and $e_2,\cdots, e_6$ is an orthonormal basis for $\hat g_{\omega}$.

{
\begin{thm}\label{STSU3Thm}
     Let $(M^6,\omega,\Omega^+)$ be a strong torsion $SU(3)$ structure inducing the metric, almost complex structure, and three form $(g_\omega, J_\omega, H_\omega)$ which has $S^1$ symmetry such that $L_{e_\mu}\Omega^+=L_{e_\mu}\omega=0$. Let  $(\tilde M,\tilde g_\omega, \tilde H_\omega)$ be the T-dual of $M$ with respect to $e_\mu$, which we equip with a two form $\tilde \omega$ and three form $\tilde \Omega^+$ defined by
     \begin{align*}
         \tilde \omega&:=(e_{\tmu}^+)\cdot\tau(\omega),\qquad \tilde\Omega^+:=(e_{\tmu}^+)\cdot\tau(\Omega^+),
     \end{align*}
     where $(e_{\tmu}^+)\cdot\rho=ie_{\tmu}\rho+\tilde g(e_{\tmu})\wedge\rho$ is the natural action of the lift $e_{\tmu}^+\in \tilde T\oplus \tilde T^*$ on $\wedge^{\bullet} \tilde T^*$. We then have the following:
     \begin{enumerate}
         \item The pair $(\tilde \omega,\tilde\Omega^+)$ defines a strong torsion $SU(3)$ structure on $\tilde M$ compatible with the Buscher T-dual data $(\tilde g_\omega,\tilde J_\omega,\tilde H_\omega)$.
        \item When $M$ is compact and $e_\mu=\tfrac{1}{2}(\theta^\sharp_\omega-\nabla f)$ is the canonical symmetry, then $e_{\tmu}=\tfrac{1}{2g_0}(\theta_{\tilde\omega}^\sharp-\nabla f)$, namely the canonicaly symmetries are preserved through T-duality.
     \end{enumerate} 
\end{thm}
\begin{rmk}
    In the case that $M$ is compact with $e_\mu=\tfrac{1}{2}({\theta_\omega}^\sharp-\nabla f)$ which is also nontrivial, this implies that $J_\omega$ is integrable, hence the strong torsion $SU(3)$ structure is BHE (\cite{KennonStreets} Theorem 6.7). In this setting, the T-dual $(\tilde g_\omega,\tilde J_\omega)$ is also BHE by Theorem \ref{TdualBHEisBHE}.
\end{rmk}
\begin{proof}
\begin{enumerate}
    \item We may express $g_\omega$ by
$g_\omega=g_0\mu\odot\mu+\hat g_\omega.$ Let $\alpha,\beta$ be defined by 
\begin{align*}
    \alpha=e^{35}-e^{46},\qquad \beta = {e^{36}+e^{45}}
\end{align*}
Then we have $\omega=g(J_\omega,\cdot)$, and can express $\omega,\ \Omega^+$ pointwise by
\begin{align*}
    &\omega=g_0\mu\wedge\nu+ e^{34}+e^{56}=g_0\mu\wedge\nu+ \omega^T,\ &&\Omega^+=\sqrt{g_0}\mu\wedge\alpha-\sqrt{g_0}\nu\wedge\beta\\
    &\ &&\Omega^-=\sqrt{g_0}\mu\wedge\beta+\sqrt{g_0}\nu\wedge\alpha
\end{align*}
as in \eqref{SU3InTermsOfSym}.

Let $\tilde g_\omega$ be the metric on $\tilde M$ obtained by the Buscher rules and take $\tilde J_\omega=\psi_+ J_\omega\psi_+^{-1}$, where $\psi_+$ is defined in Remark \ref{psiDef}.
That the data $(\tilde g_\omega,\tilde J_\omega, \tilde H_\omega)$ on the T-dual is an almost Hermitian structure is addressed in Subsection \ref{ACSandNijForms}. 
    Next we compute
     \begin{align}\label{tauOnOmega}
        \begin{split}
            \tau(\omega)
            =\int_{S^1}(e^{\mu\wedge\tmu})\wedge\omega&=\int_{S^1}\omega+\mu\wedge\tmu\wedge\omega=\int_{S^1}(g_0\mu\wedge\nu+\omega^T)+\mu\wedge\tmu\wedge(g_0\mu\wedge\nu+\omega^T)=g_0\nu+ \tmu\wedge\omega^T,
        \end{split}
    \end{align}
and
\begin{align*}
        \tau(\Omega^+)=\int_{S^1} (e^{\mu\wedge\tmu})\wedge\Omega^+
        &=\sqrt{g_0}\alpha-\sqrt{g_0}\tmu\wedge\nu\wedge\beta,
    \end{align*}
   and set 
   \begin{align*}
      &\tilde \omega:=(e_{\tmu}^+)\cdot\tau(\omega)=\tmu\wedge\nu+ \omega^T, && \tilde\Omega^+:=(e_{\tmu}^+)\cdot\tau(\Omega^+)=\tfrac{1}{\sqrt{g_0}}\tmu\wedge\alpha-\sqrt{g_0}\nu\wedge\beta\\
     &\  &&\tilde\Omega^-=*\tilde \Omega^+=(e_{\tmu}^+)\cdot\tau(\Omega^-)=\tfrac{1}{\sqrt{g_0}}\tmu\wedge\beta+{\sqrt{g_0}}\nu\wedge\alpha
   \end{align*}
   where we use line \eqref{starsTausAndActions1}. 
    That $(\tilde\omega,\tilde\Omega^+)$ is an $SU(3)$ structure follows from the local description of $SU(3)$ structures \eqref{SU3Structs}. Notice also that $\tilde \omega=\tilde g_{\omega}(\tilde J_\omega\cdot,\cdot)$. The pair $(\tilde\omega,\tilde\Omega^+)$ itself induces a metric $g_{\tilde\omega}$ and  complex structure $J_{\tilde\omega}$. We now confirm this $(g_{\tilde \omega}, J_{\tilde\omega})$ agrees with the Buscher data $(\tilde g_\omega,\tilde J_{\omega})$. 
    Notice that $\{ \sqrt{g_0}{e_{\tmu}},\tfrac{1}{\sqrt{g_0}}e_\nu,e_3,\cdots,e_6\}$ is an orthonormal basis for $\tilde g_\omega$. We first note that
    \begin{align*}
        \tfrac{1}{6}\tilde g_{\omega}(e_i,e_j)\tilde\omega^3
        =\tilde g_{\omega}(e_i,e_j)e^{123456}
    \end{align*}
    for $e_i,e_j\in \{ \sqrt{g_0}{e_{\tmu}},\tfrac{1}{\sqrt{g_0}}e_\nu,e_3,\cdots,e_6\}$. On the other hand, we have by definition
    \begin{align*}
       \tfrac{1}{6}g_{\tilde\omega}(e_i,e_j)\tilde\omega^3= -\tfrac{1}{2}(i_{e_i}\tilde\omega)\wedge (i_{e_j}\tilde\Omega^+)\wedge\tilde\Omega^+=\delta_{ij}e^{123456}.
    \end{align*}
    As $\{e_i\}$ is an orthonormal basis for $\tilde g_\omega$ it then follows that $\tilde g_{\omega}=g_{\tilde\omega}$. 
    Since $\tilde\omega=\tilde g_{\omega}(\tilde J_\omega\cdot,\cdot)=g_{\tilde \omega}( J_{\tilde \omega}\cdot,\cdot)$ it then follows that $\tilde J_\omega=J_{\tilde \omega}$. 
    By Lemma \ref{Nij3FonDual},  $(\tilde g_\omega,\tilde J_\omega,\tilde H_\omega)$ is a strong torsion almost Hermitian structure, namely  $\tilde\nabla^B\tilde g_\omega=\tilde\nabla^B\tilde J_\omega=0$. It now remains to show that for $\tilde\nabla^B=\tilde \nabla+\tfrac{1}{2}\tilde g_{\omega}^{-1}\tilde H_{\omega}$, $\tilde \nabla^B\tilde \Omega^+=0$. From uniqueness it would then follow that $H_{\tilde\omega}=\tilde H_{\omega}$ \cite{FriedrichIvanov}. Indeed, using the first item of Remark \ref{TechnicalIdentitiesForSect7},
   \begin{align}\label{OmegaFormIsParallel}
\begin{split}
    (\tilde \nabla^B_X\tilde \Omega^+)(Y,Z,W)&=X(\tilde \Omega^+(Y,Z,W))-\tilde\Omega^+(\tilde \nabla^B_X Y,Z,W)-\tilde\Omega^+(Y,\tilde \nabla^B_X Z,W)-\tilde\Omega^+(Y,Z,\tilde \nabla^B_X W)\\
    &=X^h(\Omega^+(\psi_+^{-1}Y,\psi_+^{-1}Z,\psi_+^{-1}W))-\Omega^+(\psi_{+}^{-1}\tilde \nabla^B_X Y,\psi_{+}^{-1}Z,\psi_{+}^{-1}W)\\
    &\ \ \
    -\Omega^+(\psi_{+}^{-1}Y, \nabla^B_{(\psi_{-}^{-1}X)} (\psi_{+}^{-1}Z),\psi_{+}^{-1}W)
    -\Omega^+(\psi_{+}^{-1}Y,\psi_{+}^{-1}Z,\nabla^B_{(\psi_{-}^{-1}X)} (\psi_{+}^{-1}W))\\
    &=(\psi_{-}^{-1}X^h)(\Omega^+(\psi_+^{-1}Y,\psi_+^{-1}Z,\psi_+^{-1}W))-\Omega^+(\nabla^B_{(\psi_{-}^{-1}X)} (\psi_{+}^{-1}Y),\psi_{+}^{-1}Z,\psi_{+}^{-1}W)\\
    &\ \ \ -\Omega^+(\psi_{+}^{-1}Y, \nabla^B_{(\psi_{-}^{-1}X)} \psi_{+}^{-1}Z,\psi_{+}^{-1}W)-\Omega^+(\psi_{+}^{-1}Y,\psi_{+}^{-1}Z, \nabla^B_{(\psi_{-}^{-1}X)} \psi_{+}^{-1}W)\\
    &=(\nabla^B_{(\psi_{-}^{-1}X)}\Omega^+)(\psi_{+}^{-1}Y,\psi_{+}^{-1}Z,\psi_{+}^{-1}W)=0.
\end{split}
\end{align}
\item Now let $M$ be compact with  $e_{\mu}=\tfrac{1}{2}(\theta_\omega^\sharp-\nabla f)$ the canonical symmetry. We consider $d\omega$ in terms of its torsion forms \eqref{torsionFormsSU3} and its T-duality through the map $\tau$. Namely we have both
\begin{align}\label{domegaTorsionForms}
    d\omega&=-\tfrac{3}{2}\sigma_0\Omega^++\tfrac{3}{2}\pi_0\Omega^-+\nu_1\wedge\omega+\nu_3
\end{align}
(where $\theta=2\nu_1$) and
\begin{align}\label{domega}
    d\omega=d(g_0\mu\wedge\nu+\omega^T)=g_0F\wedge\nu-g_0\mu\wedge d\nu+d\omega^T.
\end{align}
Notice that $F$, $d\nu$, and $d\omega^T$ are basic. Applying $\tau$ to \eqref{domega} we have
\begin{align*}
    \tau(d\omega)
    &=-g_0d\nu+g_0\tmu\wedge F\wedge\nu+\tmu\wedge d\omega^T,
\end{align*}
so that $(e_{\tmu})^+\cdot \tau(d\omega)=g_0 F\wedge\nu+d\omega^T-\tmu\wedge d\nu$. By \cite{IvanovStanchev2}, $F$ is so that $F\wedge\omega\wedge\omega=0$. In particular, 
$$2g_0 F\wedge\mu\wedge\nu\wedge\omega^T+F\wedge\omega^T\wedge\omega^T=0.$$
Contracting the above with $e_\mu$ gives $F\wedge\nu\wedge\omega^T=0$ and $F\wedge\omega^T\wedge\omega^T=0$. On the other hand $d\tilde\omega=\tilde F\wedge\nu-\tmu\wedge d\nu +d\omega^T$. It then follows that 
\begin{align*}
    (e_{\tmu})^+\cdot \tau(d\omega)\wedge\tilde \omega&=d\tilde\omega\wedge\tilde \omega.
\end{align*}
\end{enumerate}
Now applying $\tau$ to \eqref{domegaTorsionForms}, we have
\begin{align*}
    \tau(d\omega)
    &=-\tfrac{3}{2}\sigma_0\tau(\Omega^+)+\tfrac{3}{2}\pi_0\tau(\Omega^-)+\tau(\nu_3)+\int (g_0\mu+\tfrac{1}{2}df)\wedge(g_0\mu\wedge\nu+\omega^T)+\mu\wedge\tmu\wedge((g_0\mu+\tfrac{1}{2}df)\wedge(g_0\mu\wedge\nu+\omega^T))\\
    &=-\tfrac{3}{2}\sigma_0\tau(\Omega^+)+\tfrac{3}{2}\pi_0\tau(\Omega^-)+\tau(\nu_3)+g_0\omega^T-\tfrac{g_0}{2}df\wedge\nu+\tfrac{1}{2}\tmu\wedge df\wedge\omega^T.
\end{align*}
One can show using the $\tau$ map that since $\nu_3\wedge\omega=0$ \cite{ChiossiSalamon}, $((e_{\tmu})^+\cdot\tau(\nu_3))\wedge\tilde\omega=0$ as well. It follows that
\begin{align*}
   (e_{\tmu})^+\cdot\tau(d\omega)&=-\tfrac{3}{2}\sigma_0\tilde\Omega^++\tfrac{3}{2}\pi_0\tilde\Omega^-+(e_{\tmu}^+)\cdot\tau(\nu_3)+\tmu\wedge\omega^T-\tfrac{1}{2}\tmu\wedge df\wedge\nu+\tfrac{1}{2}df\wedge\omega^T,\\
   (e_{\tmu})^+\cdot\tau(d\omega)\wedge\tilde \omega&=\tilde\mu\wedge\omega^T\wedge \omega^T-\tfrac{1}{2}\tmu\wedge df\wedge\nu\wedge\omega^T+(e_{\tmu}^+)\cdot\tau(\nu_3)\wedge\tilde \omega+\tfrac{1}{2}df\wedge\omega^T\wedge\tilde\omega\\
   &=(\tilde\mu+\tfrac{1}{2}df)\wedge\tilde\omega\wedge \omega^T+\tfrac{1}{2}df\wedge\tmu\wedge\nu\wedge\omega^T+(e_{\tmu}^+)\cdot\tau(\nu_3)\wedge\tilde \omega\\
   &=(\tmu+\tfrac{1}{2}df)\wedge\omega^T\wedge\omega^T+(2\tmu+df)\wedge\tmu\wedge\nu\wedge\omega^T\\
    &=(\tmu+\tfrac{1}{2}df)\tilde\omega\wedge\tilde\omega.
\end{align*}
On the other hand, by definition we have torsion forms $\tilde\sigma_i,\ \tilde\pi_i$ so that
\begin{align*}
    d\tilde\omega=-\tfrac{3}{2}\tilde\sigma_0\tilde\Omega^++\tfrac{3}{2}\tilde\pi_0\tilde\Omega^-+\tilde\nu_1\wedge\tilde\omega+\tilde \nu_3,\qquad
    d\tilde\omega\wedge\tilde \omega=\tilde\nu_1\wedge\tilde\omega\wedge\tilde \omega.
\end{align*}
Using \cite{HaskinsFoscoloNordstrom} (Lemma 2.4), it follows that $\ttheta=2\tilde\nu_1=2\tmu+df$, hence $e_{\tmu}=\tfrac{1}{2g_0}(\ttheta^\sharp-\nabla f)$. 
\end{proof}}
\subsection{Strong torsion $G_2$ structures}
A $G_2$ structure on $M^7$ is a three form $\phi$ which can be identified pointwise with 
 \begin{align}\label{pwDefOfG2}
        \phi_0&= e^{127}+e^{135}-e^{146}-e^{236}-e^{245}+e^{347}+e^{567}
    \end{align}
    on $\R^7$. It induces a metric $g_\phi$ via
    \begin{align*}
        g_\phi(X,Y) dV=\tfrac{1}{6}(i_X\phi)\wedge (i_Y\phi)\wedge\phi.
    \end{align*}
     We also have torsion forms $\tau_i$ given by 
\begin{align}\label{G2TorsionForms}
    d\phi&=\tau_0(*\phi)+3\tau_1\wedge\phi+*\tau_3,\qquad
    d(*\phi)=4\tau_1\wedge(*\phi)+\tau_2\wedge\phi
\end{align}
(\cite{FernandezGray}). The structure $(M,g_\phi, \phi)$ is \textbf{skew torsion} if there exists a totally skew three form $H_\phi$ such that the connection $\nabla^B=\nabla+\tfrac{1}{2}g_{\phi}^{-1}H_\phi$ preserves $g_\phi$ and $\phi$. By \cite{FriedrichIvanov}, this connection exists if and only if $\tau_2=0$, and is unique and of the form
\begin{align*}
    H_\phi=-*d\phi+*(\theta_\phi\wedge\phi)+\tfrac{1}{6}\l d\phi, *\phi\r\phi.
\end{align*}
The structure $(M,\phi, g_\phi, H_\phi)$ is of \textbf{strong torsion} if additionally $dH_\phi=0$.

For compact strong torsion $G_2$ structures, $\tau_0$ is a constant (\cite{IvanovStanchev} Theorem 7.1), and
\begin{align*}
    \Ric^B+\nabla^B\theta_\phi=0
\end{align*}
(\cite{IvanovStanchev}), namely compact strong torsion $G_2$  manifolds are generalized Ricci solitons with a Bismut-parallel vector field $e_\mu=\tfrac{1}{2}(\theta_\phi^\sharp-\nabla f)$. We let $e_7$ indicate the $e_\mu$ direction, so that
 \begin{align*}
    \phi&= e^{135}-e^{146}-e^{236}-e^{245}+(e^{12}+e^{34}+e^{56})\wedge(\sqrt{g_0}\mu).
\end{align*}
 We also have skew torsion $SU(3)$ data on the base $B$ given by $(\omega,\Omega^+, H_\omega)$   (\cite{KennonStreets} Lemma 7.7). In particular, we have
        \begin{align*}
            &g_\phi=g_0 \mu\odot\mu+ g_\omega 
            &\phi=\sqrt{g_0}\mu\wedge\omega+\Omega^+
            &&H_\phi=-*d\phi+*(\theta_\phi\wedge\phi)+\tfrac{1}{6}\l d\phi, *\phi\r\phi
        \end{align*}
{
\begin{thm}\label{STG2Thm}
    Let $(M^7,g_\phi, H_\phi)$ be a strong torsion $G_2$ manifold with nonvanishing $S^1$ symmetry $e_\mu$ so that $L_{e_\mu}\phi=0$. 
    Then on the T-dual $S^1$ bundle $(\tilde M,\tilde g_\phi,\tilde H)$, we have the following
    \begin{enumerate}
        \item The form given by 
    $$\tilde \phi =(e_{\tmu})^+\cdot\tau(\phi)$$
    gives a strong torsion $G_2$ structure compatible with the Buscher data $(\tilde g_\phi, \tilde H_\phi).$ 
    \item When $M$ is compact and $e_\mu=\tfrac{1}{2}(\theta^\sharp-\nabla f)$ is the canonical symmetry, then we have $e_{\tmu}=\tfrac{1}{2g_0}(\ttheta^\sharp-\nabla f)$ is the canonical symmetry on the compact strong torsion $G_2$ manifold $\tilde M$. Namely the canonical symmetries are preserved through T-duality.
    \end{enumerate}
\end{thm}
\begin{proof}\begin{enumerate}
 \item On the base we have an $SU(3)$ structure $(\omega,\Omega^+)$, and may write 
     $$\phi=\sqrt{g_0}\mu\wedge\omega+\Omega^+,\qquad g_\phi=g_0 \mu\odot\mu+ g_\omega$$
 (see for example, \cite{KennonStreets} Lemma 7.7). 
     So using the definition for $\tau$ \eqref{tauMap} and setting $A=\mu\wedge\tmu$,
\begin{align}\label{tauOnG2Spinor}
        \begin{split}
            \tau(\phi)=\int_{S^1}[e^{\mu\wedge\tmu}]\wedge\phi&=\int_{S^1}\phi+\mu\wedge\tmu\wedge\phi=\sqrt{g_0}\omega+\tmu\wedge\Omega^+,
        \end{split}
    \end{align}
    which follows similarly to the computaton \eqref{tauOnOmega}.
    We then set 
        \begin{align*}
          \tilde \phi:=(e_{\tmu}^+)\cdot\tau(\phi)&=\tfrac{1}{g_0}(\sqrt{g_0}\omega+\tmu\wedge\Omega^+)\cdot \tmu=\tfrac{1}{g_0}(\sqrt{g_0}\omega\wedge\tmu+i_{g_0e_{\tmu}}(\tmu\wedge\Omega^+))=\tfrac{1}{\sqrt{g_0}}\tmu\wedge\omega+\Omega^+,
        \end{align*}
    which represents a $G_2$ structure by the pointwise definition \eqref{pwDefOfG2}. This $\tilde \phi$ induces a metric $g_{\tilde \phi}$ and  torsion $H_{\tilde\phi}$ given by
         \begin{align*}
        &g_{\tilde \phi}(X,Y)dV=\tfrac{1}{6}i_X\tilde \phi\wedge i_Y\tilde \phi\wedge\tilde \phi 
        && H_{\tilde \phi}=-*d{\tilde \phi}+*(\theta_{\tilde \phi}\wedge{\tilde \phi})+\tfrac{1}{6}\l d{\tilde \phi}, *{\tilde \phi}\r{\tilde \phi}.
         \end{align*}
         On the other hand, the Buscher T-dual data is $(\tilde g_{\phi},\tilde H_\phi)$, defined by
        \begin{align*}
            &\tilde g_\phi =\tfrac{1}{g_0}\tmu\odot\tmu+g_\omega && \tilde H_\phi =-F\wedge\tmu+\hat H.
        \end{align*}   
First we show that $g_{\tilde\phi}$ agrees with the Buscher metric $\tilde g_\phi$. Let $\{\{e_j\},e_{\tmu}\}$ be a basis of $\tilde T$ so that $\{ e_j\}$ are orthonormal for the metric $g_\omega$, and recall that 
    $\tmu=\tfrac{\tilde g_{\phi}(e_{\tmu},\cdot)}{\tilde g_{\phi}(e_{\tmu},e_{\tmu})}$. We first have
        \begin{align*}
              g_{\tilde \phi}(e_{\tmu},e_{\tmu})dV&= \tfrac{1}{6}(i_{e_{\tmu}}\tilde \phi)\wedge (i_{e_{\tmu}}\tilde \phi)\wedge(\tilde \phi)
              =\tfrac{1}{g_0}(\tfrac{1}{6}\omega^3)\wedge(\tfrac{1}{\sqrt{g_0}}\tmu)
              =\tilde g_{\phi}(e_{\tmu},e_{\tmu})dV.
        \end{align*}
        Next, since $\omega\wedge\Omega^+=0$ and $\omega\wedge\omega\wedge(i_{e_j}\Omega^+)=0$ for all $e_j$,
        \begin{align*}
            g_{\tilde\phi}(e_{\tmu},e_j)dV&=\tfrac{1}{6}(i_{e_{\tmu}}\tilde \phi)\wedge (i_{e_{j}}\tilde \phi)\wedge(\tilde \phi)
            =\tfrac{1}{6}(-\tfrac{1}{{g_0}}\omega\wedge\tmu\wedge(i_{e_j}\omega)+\tfrac{1}{\sqrt{g_0}}\omega\wedge (i_{e_j}\Omega^+))\wedge(\tfrac{1}{\sqrt{g_0}}\tmu\wedge\omega+\Omega^+)
            =0=\tilde g_{\phi}(e_{\tmu},e_j)dV.
        \end{align*}
    Lastly we check
    \begin{align*}
        g_{\tilde\phi}(e_i,e_j)dV&=\tfrac{1}{6}(i_{e_i}\tilde\phi)\wedge(i_{e_j}\tilde\phi)\wedge\tilde\phi\\
        &=\tfrac{1}{6}(-\tfrac{1}{\sqrt{g_0}}\tmu\wedge(i_{e_i}\omega)+i_{e_i}\Omega^+)\wedge(-\tfrac{1}{\sqrt{g_0}}\tmu\wedge(i_{e_j}\omega)+i_{e_j}\Omega^+)\wedge(\tfrac{1}{\sqrt{g_0}}\tmu\wedge\omega+\Omega^+)\\
        &=\tfrac{1}{6}(-\tfrac{1}{\sqrt{g_0}}\tmu\wedge(i_{e_i}\omega)\wedge(i_{e_j}\Omega^+)\wedge\Omega^+-\tfrac{1}{\sqrt{g_0}}(i_{e_i}\Omega^+)\wedge\tmu\wedge(i_{e_j}\omega)\wedge\Omega^+\\
        &\ \ \ +(i_{e_i}\Omega^+)\wedge(i_{e_j}\Omega^+)\wedge\tfrac{1}{\sqrt{g_0}}\tmu\wedge\omega+(i_{e_i}\Omega^+)\wedge(i_{e_j}\Omega^+)\wedge\Omega^+).
    \end{align*}
    Notice that $ (i_{e_i}\omega)\wedge(i_{e_j}\Omega^+)\wedge\Omega^+=-2\delta_{ij}dV_{\omega}$, $(i_{e_i}\Omega^+)\wedge(i_{e_j}\Omega^+)\wedge\Omega^+=0$, and $(i_{e_j}\Omega^+)\wedge\omega\wedge (i_{e_i}\Omega^+)=2\delta_{ij}dV_\omega.$ It follows that
    \begin{align*}
        g_{\tilde\phi}(e_i,e_j)dV&=\tfrac{1}{6}(-\tfrac{2}{\sqrt{g_0}}\tmu\wedge(i_{e_i}\omega)\wedge(i_{e_j}\Omega^+)\wedge\Omega^++\tfrac{1}{\sqrt{g_0}}\tmu\wedge(i_{e_i}\Omega^+)\wedge(i_{e_j}\Omega^+)\wedge\omega)\\
        &=\tfrac{1}{6}(\tfrac{6\delta_{ij}}{\sqrt{g_0}}\tmu\wedge dV_{\omega})
        =\delta_{ij}dV
        =\tilde g_{\phi}(e_i,e_j)dV,
    \end{align*}
    So we conclude that $\tilde g_{\phi}=g_{\tilde \phi}$.

 That $\tilde H_\phi=H_{\tilde \phi}$ follows from  \cite{FriedrichIvanov} as one can show that the connection $\tilde \nabla^B=\tilde \nabla+\tfrac{1}{2}\tilde g_{\phi}^{-1}\tilde H_\phi$ preserves $\tilde \phi$, by performing a computation essentially identical to \eqref{OmegaFormIsParallel}.
\item Now for the compact  case with $e_\mu=\tfrac{1}{2}(\theta^\sharp-\nabla f)$. 
To find $\ttheta$, we compute directly
 \begin{align}\label{*phiWithTorsionForm}
     d(*\tilde \phi)=4\tilde \tau_1\wedge(*\tilde \phi)
 \end{align}
 ($\tau_2$ and $\tilde \tau_2$ vanish in this integrable setting). Indeed,
 \begin{align*}
     d(*\tilde \phi)
     =\tfrac{1}{\sqrt{g_0}}d\Omega^-\wedge\tmu-\tfrac{1}{\sqrt{g_0}}\Omega^-\wedge \tilde F+d\omega\wedge\omega&=\tfrac{1}{\sqrt{g_0}}d\Omega^-\wedge\tmu+{\sqrt{g_0}}\Omega^-\wedge F+d\omega\wedge\omega\\
     &=\tfrac{1}{\sqrt{g_0}}d\Omega^-\wedge\tmu+d\omega\wedge\omega.
 \end{align*}
 This follows from the identity $F\wedge(*\phi)=0$, which gives $\sqrt{g_0}F\wedge\Omega^-\wedge\mu=-\tfrac{1}{2}F\wedge\omega\wedge\omega$. Contracting both sides with $e_\mu$ yields $F\wedge\Omega^-=0$.
On the other hand, we have
 \begin{align*}
    d(* \phi)&=d({\sqrt{g_0}}\Omega^-\wedge\mu+\tfrac{1}{2}\omega\wedge\omega)=\sqrt{g_0}d\Omega^-\wedge\mu+d\omega\wedge\omega.
 \end{align*}
 Notice that $d\omega$ and 
$d\Omega^-$ are basic. Thus,
 \begin{align*}
     \tau(d(*\phi))
     &=\sqrt{g_0}d\Omega^-+\tmu\wedge d\omega\wedge\omega,\\
     (e_{\tmu})^+\cdot \tau(d(*\phi))
     &=d\omega\wedge\omega+\tfrac{1}{\sqrt{g_0}}d\Omega^-\wedge\tmu=d(*\tilde\phi).
 \end{align*}
 We now compute $(e_{\tmu})^+\cdot \tau(d(*\phi))$ using the alternative description of $d(*\phi)=4 \tau_1\wedge(* \phi)$. Using that $g_0\mu=\tfrac{1}{2}(4\tau_1-df)$,
 \begin{align*}
     \tau(d(*\phi))&=\int 4 \tau_1\wedge(* \phi)+4 \mu\wedge\tmu\wedge \tau_1\wedge(*\phi)\\
     &=\int (2g_0\mu+df)\wedge(\sqrt{g_0}\Omega^-\wedge\mu+\tfrac{1}{2}\omega\wedge\omega)+\mu\wedge\tmu\wedge(2g_0\mu+df)\wedge(\tfrac{1}{2}\omega\wedge\omega)\\
     &=g_0\omega\wedge\omega+\sqrt{g_0}df\wedge\Omega^-+\tfrac{1}{2}\tmu\wedge df\wedge\omega\wedge\omega.
 \end{align*}
Thus,
 \begin{align*}
     d(*\tilde\phi)&=(e_{\tmu}^+)\cdot(g_0\omega\wedge\omega+\sqrt{g_0}df\wedge\Omega^-+\tfrac{1}{2}\tmu\wedge df\wedge\omega\wedge\omega)\\
     &=\tfrac{1}{2}df\wedge\omega\wedge\omega+\tmu\wedge\omega\wedge\omega+\tfrac{1}{\sqrt{g_0}}\tmu\wedge df\wedge\Omega^-\\
     &=(df+2\tmu)\wedge(\tfrac{1}{2}\omega\wedge\omega)+(df+2\tmu)\wedge(\tfrac{1}{\sqrt{g_0}}\Omega^-\wedge\tmu)\\
     &=(df+2\tmu)\wedge(*\tilde \phi).
 \end{align*}
 Using \cite{Karigiannis} (Proposition 2.2.1) we conclude that $4\tilde\tau_1=\ttheta=df+2\tmu$, namely $\tmu=\tfrac{1}{2}(\ttheta-df)$ and $e_{\tmu}=\tfrac{1}{2 g_0}(\ttheta^\sharp-\nabla f)$.
 \end{enumerate}
\end{proof}}
\begin{rmk}\label{G2TdualOtherWay}
    In \cite{coupledG2Instantons} (Theorem 4.9) it is shown that any strong torsion $G_2$ manifold is a solution to the Killing spinor equations, by setting $K=\{ 1\}$. This and the fact that solutions to the KSE are preserved by T-duality \cite{MGarciaFernandez} provides an alternative route to show the preservation of strong torsion $G_2$ structures through T-duality. We thank Mario Garcia-Fernandez for pointing this out to us.
\end{rmk}
\subsection{Strong torsion $\Spin(7)$ structures}
The four-form $\Psi$ defines a $\Spin(7)$ structure if it pointwise can be expressed in the form
\begin{align}\label{Spin7DefPw}
\begin{split}
    \Psi_0&=-e^{1278}-e^{1358}+e^{1468}+e^{2368}+e^{2458}-e^{3478}-e^{5678}\\
    &\ \ \ +e^{1234}+e^{1256}+e^{1367}+e^{1457}+e^{2357}-e^{2467}+e^{3456}
\end{split}
\end{align}
on $\R^8$. This in turn induces a Riemannian metric $g_\Psi$ where, for $v^1\neq 0$,
\begin{align*}
    g_{\Psi}(v,v)^2&=\tfrac{7^3}{6^{7/3}}\tfrac{(\det(i_{e_i}i_v\Psi)\wedge(i_{e_j}i_v\Psi)\wedge(i_v\Psi)(e_2,\dots,e_8))^{1/3}}{((i_v\Psi)\wedge\Psi(e_2,\dots,e_8))^3}
\end{align*}
(\cite{Karigiannis} Theorem 4.3.3). Any $\Spin(7)$ structure always has a unique skew symmetric torsion $H_\Psi$ for which the corresponding connection preserves the structure, which is defined by
\begin{align*}
    H_\Psi=-*d\Psi+\tfrac{7}{6}*(\theta_\Psi\wedge\Psi)
\end{align*}
(\cite{Ivanov} Theorem 1.1). Here $*:=*_\Psi$ is the Hodge star with respect to the metric $g_\Psi.$

A \textbf{strong torsion $\Spin(7)$ structure} is one such that $dH_{\Psi}=0$. Compact strong torsion $\Spin(7)$ structures are immediately generalized Ricci solitons satisfying the following non-gradient soliton equation (\cite{IvanovPetkov})
\begin{align}
    \Ric^B+\tfrac{7}{6}\nabla^B\theta_{\Psi}=0,
\end{align}
where 
\begin{align*}
    \theta_{\Psi}&=-\tfrac{1}{7}*(*d\Psi\wedge\Psi).
\end{align*}
This also implies the existence of a Bismut-parallel vector field $e_\mu=\tfrac{1}{2}(\tfrac{7}{6}\theta^\sharp-\nabla f)$ preserving $\Psi$ and therefore also $(g_\Psi, H_\Psi)$ (\cite{IvanovPetkov}). 

{\begin{thm}\label{STSpin7Thm}
    Let $(M^8,g_\Psi, H_\Psi)$ be a strong torsion $\Spin(7)$ manifold with nonvanishing $S^1$ symmetry $e_\mu$ so that $L_{e_\mu}\Psi=0$. Then on the T-dual $S^1$ bundle $(\tilde M,\tilde g_\Psi,\tilde H_\Psi)$ we have the following:
    \begin{enumerate}
        \item the form given by 
    $$\tilde \Psi =(e_{\tmu})^+\cdot\tau(\Psi)$$
    gives a strong torsion $\Spin(7)$ structure compatible with the Buscher data $(\tilde g_\Psi, \tilde H_\Psi).$
    \item When $M$ is compact and $e_\mu=\tfrac{1}{2}(\tfrac{7}{6}\theta_{\Psi}^\sharp-\nabla f)$ is the canonical symmetry, then we have $e_{\tmu}=\tfrac{1}{2g_0}(\tfrac{7}{6}\theta_{\tilde \Psi}^\sharp-\nabla f)$ is the canonical symmetry on the compact strong torsion $\Spin(7)$ manifold $(\tilde M,\tilde g_\Psi,\tilde H_\Psi)$. Namely the canonical symmetries are preserved through T-duality.
    \end{enumerate}
\end{thm}
\begin{proof}
\begin{enumerate}
    \item On the base $B$ we have $G_2$ data $(\phi,g_\phi, H_\phi)$ for which we can write the strong torsion $\Spin(7)$ structure as 
$$\Psi=\sqrt{g_0}\mu\wedge\phi+*_\phi\phi,\qquad g_{\Psi}=g_0\mu\odot\mu+g_\phi$$
(setting $e_8=\tfrac{1}{\sqrt{g_0}}e_\mu$ in \eqref{Spin7DefPw}).
So, similarly to \eqref{tauOnOmega} and \eqref{tauOnG2Spinor} we compute
        \begin{align*}
        \tau(\Psi)
        &=\sqrt{g_0}\phi+\tmu\wedge(*_\phi\phi).
    \end{align*}        
Set $\tilde \Psi:=(e_{\tmu}^+)\cdot\tau(\Psi)=\tfrac{1}{\sqrt{g_0}}\tmu\wedge\phi+*_\phi\phi.$ That $\tilde \Psi$ defines a $\Spin(7)$ structure follows from the pointwise definition \eqref{Spin7DefPw}. It induces its own metric and three form $(g_{\tilde \Psi}, H_{\tilde \Psi}).$

We now confirm that $\tilde g_{\Psi}=g_{\tilde \Psi}.$ Let $\{ e_j\}_1^7$ be a basis which is orthonormal for $g_{\phi}$, and let $e_8=\tfrac{1}{\sqrt{g_0}}e_{\mu}$ again for the sake of indexing. Setting the positive volume form on $M$ to be $dV_\Psi=\sqrt{g_0} e^{1234567}\wedge\mu,$ we first record that
\begin{align*}
    g_{\Psi}(e_1,e_1)^2&=\tfrac{7^3}{6^{7/3}}\tfrac{(\det\left[(i_{e_i}i_{e_1}\Psi)\wedge(i_{e_j}i_{e_1}\Psi)\wedge(i_{e_1}\Psi)(e_2,\dots,e_8)\right])^{1/3}}{((i_{e_1}\Psi)\wedge\Psi(e_2,\dots,e_8))^3}
    =\tfrac{7^3}{6^{7/3}}\tfrac{(-\det[6\delta_{ij}])^{1/3}}{(-7)^3}=1,
\end{align*}
and similarly for $g_{\Psi}(e_j,e_j)$, $2\leq j\leq 7$. We also have
\begin{align*}
    g_{\Psi}(e_\mu,e_\mu)^2&=\tfrac{7^3}{6^{7/3}}\tfrac{(\det\left[(i_{e_i}i_{e_\mu}\Psi)\wedge(i_{e_j}i_{e_\mu}\Psi)\wedge(i_{e_\mu}\Psi)(e_1,\dots,e_7)\right])^{1/3}}{((i_{e_\mu}\Psi)\wedge\Psi(e_1,\dots,e_7))^3}\\
    &=\tfrac{7^3}{6^{7/3}}\tfrac{(\det\left[(\sqrt{g_0}i_{e_i}\phi)\wedge(\sqrt{g_0}i_{e_j}\phi)\wedge(\sqrt{g_0}\phi)(e_1,\dots,e_7)\right])^{1/3}}{((\sqrt{g_0}\phi)\wedge\Psi(e_1,\dots,e_7))^3}\\
    &=\tfrac{7^3}{6^{7/3}}\tfrac{(\det\left[(6{g_0}^{3/2}g_{\phi}dV_\phi)(e_1,\dots,e_7)\right])^{1/3}}{((\sqrt{g_0}\phi)\wedge\Psi(e_1,\dots,e_7))^3}
    =\tfrac{7^3}{6^{7/3}}\tfrac{6^{7/3}g_0^{7/2}}{g_0^{3/2}(\phi\wedge(*_{\phi}\phi)(e_1,\dots,e_7))^3}=g_0^2.
\end{align*}
It then follows from the Buscher rules that
\begin{align*}
   \tilde g_{\Psi}({e_1},{e_1})^2&=\tfrac{7^3}{6^{7/3}}\tfrac{(\det(i_{e_i}i_{e_1}\Psi)\wedge(i_{e_j}i_{e_1}\Psi)\wedge(i_{e_1}\Psi)(e_2,\dots,e_8))^{1/3}}{((i_{e_1}\Psi)\wedge\Psi(e_2,\dots,e_8))^3}=1
\end{align*}
and 
\begin{align*}
   \tilde g_{\Psi}(e_{\tmu},e_{\tmu})^2&=\tfrac{1}{g_0^4}\tfrac{7^3}{6^{7/3}}\tfrac{(\det(i_{e_i}i_{e_{\mu}}\Psi)\wedge(i_{e_j}i_{e_\mu}\Psi)\wedge(i_{e_\mu}\Psi)(e_1,\dots,e_7))^{1/3}}{((i_{e_{\mu}}\Psi)\wedge\Psi(e_1,\dots,e_7))^3}=\tfrac{1}{g_0^2}.
\end{align*}
On the other hand, 
\begin{align*}
    g_{\tilde \Psi}(e_{\tmu},e_{\tmu})^2
    =\tfrac{7^3}{6^{7/3}}\tfrac{(\det(i_{e_i}i_{e_{\tmu}}\tilde \Psi)
    \wedge(i_{e_j}i_{e_{\tmu}}\tilde \Psi)
    \wedge(i_{e_{\tmu}}\tilde \Psi)(e_1,\dots,e_7))^{1/3}}{((i_{e_{\tmu}}\tilde \Psi)\wedge\tilde \Psi(e_1,\dots,e_7))^3}
    &=\tfrac{7^3}{6^{7/3}}\tfrac{\left(\det\left[\tfrac{1}{\sqrt{g_0}}(i_{e_i}\phi)\wedge\tfrac{1}{\sqrt{g_0}}(i_{e_j}\phi)\wedge\tfrac{1}{\sqrt{g_0}}\phi(e_1,\dots,e_7)\right]\right)^{1/3}}{\left(\tfrac{1}{ \sqrt{g_0}}\phi\right)\wedge\tilde \Psi(e_1,\dots,e_7))^3}\\
    &=\tfrac{7^3}{6^{7/3}}\tfrac{6^{7/3}{g_0^{-7/2}}}{\left(\tfrac{1}{ \sqrt{g_0}}\phi\right)\wedge (*_\phi\phi)(e_1,\dots,e_7))^3}
    =\tfrac{7^3}{6^{7/3}}\tfrac{6^{7/3}{g_0^{-7/2}}}{7^3{{g_0}^{-3/2}}}=\tfrac{1}{g_0^2}.
\end{align*}
For $e_8=\sqrt{g_0}e_{\tmu}$, we have 
\begin{align*}
    g_{\tilde \Psi}(e_1,e_1)^2&=\tfrac{7^3}{6^{7/3}}\tfrac{(\det(i_{e_i}i_{e_1}\tilde \Psi)\wedge(i_{e_j}i_{e_1}\tilde \Psi)\wedge(i_{e_{1}}\tilde \Psi)(e_2,\dots,e_8))^{1/3}}{((i_{e_1}\tilde \Psi)\wedge\tilde \Psi(e_2,\dots,e_8))^3}=1,
\end{align*}
Checking $g_{\tilde\Psi}(e_j,e_j)$ for the remaining values of $j$ follow similarly. One can also check that, for $k\neq l$, $1\leq k,l\leq 7$, $g_{\tilde \Psi}(e_k+e_l,e_k+e_l)=2$ and $g_{\tilde \Psi}(e_k+e_{\tmu},e_k+e_{\tmu})=1+\tfrac{1}{g_0}$,  which we refrain from computing here.
After polarizing, we conclude that the data $g_{\tilde \Psi}=\tilde g_{\Psi}$. That $\tilde H_\Psi=H_{\tilde \Psi}$ follows with a similar computation as in \eqref{OmegaFormIsParallel}.
\item 
Now to the compact case with $e_\mu=\tfrac{1}{2}(\tfrac{7}{6}\theta_{\Psi}^\sharp-\nabla f)$, 
where 
\begin{align}\label{dPsiTorsionForms}
 \begin{split}
     d\Psi=\theta_\Psi\wedge\Psi+\zeta_5
     &=[\tfrac{12}{7}g_0\mu+\tfrac{6}{7}df]\wedge[\sqrt{g_0}\mu\wedge\phi+*_\phi\phi]+\zeta_5\\
     &=\tfrac{12}{7}g_0\mu\wedge(*_\phi\phi)+\tfrac{6}{7}\sqrt{g_0}df\wedge\mu\wedge\phi+\tfrac{6}{7}df\wedge(*_\phi\phi)+\zeta_5
      \end{split}
 \end{align}
(\cite{MarisaFernandez}).
On the other hand, we have
 \begin{align}\label{dPsiDirect}
     d\Psi&= d(\sqrt{g_0}\mu\wedge\phi+*_\phi\phi)={\sqrt{g_0}F\wedge\phi}-\sqrt{g_0}\mu\wedge d\phi+d(*_\phi\phi).
 \end{align}
 Similarly, 
 \begin{align*}
     d\tilde\Psi=\tfrac{1}{\sqrt{g_0}}\tilde F\wedge\phi-\tfrac{1}{\sqrt{g_0}}\tmu\wedge d\phi+ d(*_\phi \phi)=\ttheta\wedge\tilde\Psi+\tilde \zeta_5
 \end{align*}
 Next we apply $\tau$ to both \eqref{dPsiTorsionForms} and \eqref{dPsiDirect} to get 
 \begin{align*}
 \tau(d\Psi)&=\tfrac{12g_0}{7}(*_\phi\phi)-\tfrac{6\sqrt{g_0}}{7}df\wedge\phi+\tfrac{6}{7}\tmu\wedge df\wedge(*_\phi\phi)+\tau(\zeta_5),\\
     \tau(d\Psi)
     &=-\sqrt{g_0}d\phi+\tmu\wedge d(*_\phi\phi){+\sqrt{g_0}\tmu\wedge F\wedge\phi}.
 \end{align*}
 Having $e_{\tmu}^+$ act on them both yields
 \begin{align}\label{taudPsis}
 \begin{split}
     (e_{\tmu})^+\cdot\tau(d\Psi)&=\tfrac{12}{7}\tmu\wedge(*_\phi\phi)-\tfrac{6}{7\sqrt{g_0}}\tmu\wedge df\wedge\phi+\tfrac{6}{7}df\wedge(*_\phi\phi)+(e_{\tmu}^+)\cdot\tau(\zeta_5 ),\\(e_{\tmu})^+\cdot\tau(d\Psi)&=-\tfrac{1}{\sqrt{g_0}}\tmu\wedge d\phi+d(*_\phi\phi){+\sqrt{g_0}F\wedge\phi}.
      \end{split}
 \end{align}
 As $g_0F=-\tilde F$, it follows that 
 \begin{align}\label{taudPsitilde}
     (e_{\tmu})^+\cdot\tau(d\Psi)=d\tilde\Psi+2\sqrt{g_0}F\wedge\phi.
 \end{align}
 We now compare $\tilde \zeta_5$ with $(e_{\tmu}^+)\cdot\tau(\zeta_5).$ We have
 \begin{align*}
     \zeta_5&=d\Psi-\theta\wedge\Psi\\
     &=d(\sqrt{g_0}\mu\wedge\phi+(*_\phi\phi))-(\tfrac{12g_0}{7}\mu+\tfrac{6}{7}df)\wedge(\sqrt{g_0}\mu\wedge\phi+(*_\phi\phi))\\
     &=\sqrt{g_0}F\wedge\phi-\sqrt{g_0}\mu\wedge d\phi+d(*_\phi\phi)-\tfrac{12g_0}{7}\mu\wedge(*_\phi\phi)-\tfrac{6\sqrt{g_0}}{7}df\wedge\mu\wedge\phi-\tfrac{6}{7}df\wedge(*_\phi\phi),
 \end{align*}
 hence
 \begin{align*}
     \tau(\zeta_5)&=\sqrt{g_0}\tmu\wedge F\wedge\phi-\sqrt{g_0}d\phi+\tmu\wedge d(*_\phi\phi)-\tfrac{12g_0}{7}(*_\phi\phi)+\tfrac{6\sqrt{g_0}}{7}df\wedge\phi-\tfrac{6}{7}\tmu\wedge df\wedge(*_\phi\phi),\\
     (e_{\tmu}^+)\cdot\tau(\zeta_5)&=\sqrt{g_0}F\wedge\phi-\tfrac{1}{\sqrt{g_0}}\tmu\wedge d\phi+d(*_\phi\phi)-\tfrac{12}{7}\tmu\wedge(*_\phi\phi)+\tfrac{6}{7\sqrt{g_0}}\tmu\wedge df\wedge\phi-\tfrac{6}{7}df\wedge(*_\phi\phi)\\
     &=\sqrt{g_0}F\wedge\phi-\tfrac{1}{\sqrt{g_0}}\tmu\wedge d\phi+d(*_\phi\phi)-(\tfrac{12}{7}\tmu+\tfrac{6}{7}df)\wedge\tilde\Psi.
 \end{align*}
 Conversely we have
 \begin{align*}
     \tilde\zeta_5&=d\tilde\Psi-\ttheta\wedge\tilde\Psi=\tfrac{1}{\sqrt{g_0}}\tilde F\wedge\phi-\tfrac{1}{\sqrt{g_0}}\tmu\wedge d\phi+ d(*_\phi \phi)-\ttheta\wedge\tilde\Psi.
 \end{align*}
 We then see that
 \begin{align}
     (e_{\tmu}^+)\cdot\tau(\zeta_5)
     =\tilde \zeta_5+2\sqrt{g_0}F\wedge\phi+(\ttheta-\tfrac{12}{7}\tmu-\tfrac{6}{7}df)\wedge\tilde\Psi.
 \end{align}
 Now, setting $X=(\ttheta-\tfrac{12}{7}\tmu-\tfrac{6}{7}df)^\sharp,$ take
 \begin{align}\label{AlmostThereSpin7}
 \begin{split}
     *((e_{\tmu}^+)\cdot\tau(\zeta_5))\wedge\tilde\Psi
     &=*(\tilde \zeta_5+2\sqrt{g_0}F\wedge\phi+X^\flat\wedge\tilde\Psi)\wedge\tilde\Psi
\end{split}
 \end{align}
 Using the second item from Remark \ref{TechnicalIdentitiesForSect7}, the left hand side of \eqref{AlmostThereSpin7} evaluates to 
 \begin{align*}
     *((e_{\tmu}^+)\cdot\tau(\zeta_5))\wedge\tilde\Psi=((e_{\tmu}^+)\cdot\tau(*\zeta_5))\wedge((e_{\tmu}^+)\cdot\tau(\Psi))=(e_{\tmu}^+)\cdot\tau((*\zeta_5)\wedge\Psi)=0.
 \end{align*}
 For the right hand side, notice that $*\tilde\zeta_5\wedge\tilde\Psi=0$ and $$*(F\wedge\phi)\wedge\tilde\Psi=*((e_{\tmu})^+\cdot\tau(F\wedge\phi))\wedge((e_{\tmu})^+\cdot\tau(\Psi))=(e_{\tmu}^+)\cdot\tau(*(F\wedge\phi)\wedge\Psi)=0,$$
  since $*_\phi(F\wedge\phi)=-F$ and $F\wedge(*_\phi\phi)=0$ (\cite{KennonStreets}Theorem 8.7).
 In particular, $i_X dV_{\tilde \Psi}=0$,
 thus $\theta_{\tilde \Psi}=\tfrac{12}{7}\tmu+\tfrac{6}{7}df$ and $e_{\tmu}=\tfrac{1}{2g_0}(\tfrac{7}{6}\theta^\sharp_{\tilde \Psi}-\nabla f)$.
\end{enumerate}
\end{proof}
\begin{rmk}\label{Spin7TdualOtherWay}
    In \cite{coupledG2Instantons} (Remark 4.10), it is shown that any strong torsion $\Spin(7)$ manifold is a solution to the Killing spinor equations as well. This and the fact that solutions to the KSE are preserved by T-duality \cite{MGarciaFernandez} provides another way to show the preservation of strong torsion $\Spin(7)$ structures through T-duality. We thank Mario Garcia-Fernandez for informing us of these arguments.
\end{rmk}
\printbibliography
\end{document}